\documentclass[a4paper,11pt,final]{article} 

\usepackage{graphicx}
\usepackage{amssymb,amsmath,amsthm,mathrsfs,xfrac}
\usepackage[shortlabels]{enumitem}
\usepackage{a4wide}
\usepackage{hyperref}
\usepackage{array}
\usepackage{colonequals}
\usepackage{dsfont}
\usepackage{tikz}
\usepackage{longtable}
\usepackage{amsmath}

\numberwithin{equation}{section}
\numberwithin{figure}{section}
\numberwithin{table}{section}
\allowdisplaybreaks[4]

\newtheorem{proposition}{Proposition}[section]
\newtheorem{theorem}[proposition]{Theorem}

\newtheorem{lemma}[proposition]{Lemma}
\newtheorem{definition}[proposition]{Definition}
\newtheorem{corollary}[proposition]{Corollary}
\newtheorem{remark}[proposition]{Remark}

\theoremstyle{definition}

\newenvironment{proofof}[1]{\smallskip\noindent{\textbf{Proof~of~#1.}}%
  \hspace{1pt}}{\hspace{-5pt}{\nobreak\quad\nobreak\hfill\nobreak%
    $\square$\vspace{2pt}\par}\smallskip\goodbreak}

\DeclareFontFamily{U}{mathx}{\hyphenchar\font45}
\DeclareFontShape{U}{mathx}{m}{n}{
  <-6> mathx5 <6-7> mathx6 <7-8> mathx7
  <8-9> mathx8 <9-10> mathx9
  <10-12> mathx10 <12-> mathx12
}{}
\DeclareSymbolFont{mathx}{U}{mathx}{m}{n}
\DeclareMathAccent{\widecheck}{0}{mathx}{"71}

\newcommand{\C}[1]{\mathbf{C}^{#1}}

\newcommand{\BV}{\mathbf{BV}}

\newcommand{\Lloc}[1]{{\mathbf{L}_{\mathbf{loc}}^{#1}}}
\newcommand{\W}[2]{{\mathbf{W}^{#1,#2}}}

\newcommand{\modulo}[1]{{\left|#1\right|}}
\newcommand{\norma}[1]{{\left\|#1\right\|}}
\newcommand{\caratt}[1]{\mathop{{\chi_{\strut#1}}}}
\newcommand{\reali}{{\mathbb{R}}}
\newcommand{\naturali}{{\mathbb{N}}}
\newcommand{\interi}{{\mathbb{Z}}}

\newcommand{\tv}{\mathinner{\rm TV}}

\newcommand{\sgn}{\mathop{\rm sgn}}

\renewcommand{\L}[1]{{\mathbf{L}^#1}}

\renewcommand{\epsilon}{\varepsilon}
\renewcommand{\phi}{\varphi}
\renewcommand{\theta}{\vartheta}
\renewcommand{\O}{\mathcal{O}}
\renewcommand{\d}[1]{\mathinner{\mathrm{d}{#1}}}

\renewcommand{\div}{\mathinner{\mathop{{\rm div}}}}
\usepackage{mleftright}
\usepackage{mathtools}
\usepackage{cite}
\usepackage{algorithm}
\usepackage{algpseudocode}

\newcommand{\rhob}{\boldsymbol{\rho}}
\newcommand{\etab}{\boldsymbol{\eta}}

\newcommand{\deta}{{\Delta^{\!\eta}}}
\newcommand{\df}{{\Delta^{\! f}}}
\newcommand{\dt}{{\Delta^{\! t}}}
\newcommand{\raisen}{\raisebox{-0.5ex}{$\, \scriptstyle n$}}

\title{Multigrid Method for Nonlocal Conservation Laws}

\author{Anika Beckers$^1$ \and Rinaldo M.~Colombo$^2$}

\begin{document}

\maketitle

\footnotetext[1]{Institute for Geometry and Applied Mathematics, RWTH
  Aachen University, Im Süsterfeld 2, 52072 Aachen, Germany,
  \texttt{beckers@igpm.rwth-aachen.de}}

\footnotetext[2]{INdAM Unit \& Department of Information Engineering,
  University of Brescia, Via Branze 38, 25123 Brescia,
  Italy. \texttt{rinaldo.colombo@unibs.it}}

\begin{abstract}

  \noindent

  We introduce a multigrid method for nonlocal conservation laws that
  addresses the computational challenges arising from the
  approximation of convolution terms. This method exploits the
  regularity of the convolution operator by computing the nonlocal
  terms on a coarser grid while retaining a finer grid for the
  convective step of a finite volume scheme. We establish convergence
  of the resulting method and derive an $\L1$ error estimate showing
  that the error induced by the coarsening of the grid is of higher
  order than the leading discretization error. These error estimates,
  together with a careful analysis of computational complexity, ensure
  the performance improvement due to the proposed method. Numerical
  results in one and two space dimensions demonstrate that the
  proposed method substantially reduces computational time while only
  marginally compromising accuracy.

  \medskip

  \noindent\textit{2020~Mathematics Subject Classification:} 65M55,
    65M15, 35L65, 65M08

  \medskip


\end{abstract}


\section{Introduction}
\label{sec:Intro}

Nonlocal conservation laws, i.e., systems of partial differential
equations of the form
\begin{equation}
  \label{eq:1}
  \partial_t \rho^k + \div f^k (t,x,\rho^k, \eta*\rho)=0
  \qquad
  \begin{array}{rcl}
    \rho
    & \in
    & \reali^m
    \\
    t
    & \in
    & \reali_+
    \\
    x
    & \in
    & \reali^d
  \end{array}
  \qquad k \in \{1, \ldots, m\}
\end{equation}
are at the center of a variety of models. Their numerical integration
faces a computational bottleneck due to the convolution integrals, to
be computed at each time step. The multigrid method introduced here
effectively reduces the computational cost while only marginally
increasing the numerical error.

Among the most studied applications for systems of the
type~\eqref{eq:1} we recall those to vehicular traffic~\cite{GS16,
  CG18, CFG+20} and to crowd dynamics~\cite{ACG15, CR19, BGIV20,
  goatin2025pedestrians, GR24, CGL12}.  Moreover, these systems appear
in applications ranging from particle sedimentation~\cite{MR1704419,
  MR2772627}, to supply chains~\cite{MR2216725}, from the cutting of
steel with laser beams~\cite{MR3397337} to the dynamics of granular
materials~\cite{MR2754335} also on conveyor belts~\cite{RWGG20,
  GGZ25}.

With these motivations, the analytical theory for~\eqref{eq:1} has
flourished and now provides well posedness results in several
settings. We recall for instance the general results~\cite{MR3670045,
  MR3057143}. In particular, existence~\cite{ACG15, ACT15} and
uniqueness~\cite{beckers2026} results can be obtained.

At the same time, numerical methods for local conservation laws have
been adapted to take into account the nonlocality in~\eqref{eq:1}. In
addition to schemes for the scalar case ($m=1$) that are based on the
characteristics~\cite{KPS18} or semi-discrete Lagrangian-Eulerian
schemes~\cite{ABREU2025116325}, numerical approximations based on
finite volume schemes are examined.  Not only Lax-Friedrichs-type
numerical schemes
\cite{ACG15,ACT15,MR3447130,MR3397337,MR2772627,CG18,
  goatin2025pedestrians, CR19}, but also schemes of, for instance,
Upwind-type or Godunov-type have been studied
\cite{aggarwal2025error,friedrich2018godunov,RWGG20,CFG+20}.  A
generalization to schemes that are based on monotone schemes for
(local) conservation laws can be found in
\cite{FSS23,beckers2026,huang2024asymptotic}.  Error estimates on
numerical solutions obtained by such schemes were recently proven
in~\cite{aggarwal2025error, aggarwal2024well,beckers2026}.  Besides
these first-order methods, second-order schemes are considered
in~\cite{GKM23,SFR25,MGK26}. Moreover, in~\cite{CGV16,FK19,BGIV20,
  goatin2025pedestrians,BF26a} higher-order discontinuous Galerkin
(DG) and different (central) weighted essentially nonoscillatory
(WENO) schemes are examined.

A standard numerical integration of~\eqref{eq:1} consists, typically,
of one method dealing with the convective part suitably combined with
another method that computes the convolution integrals. The former one
often consists of a finite volume method, and the latter one may rely
on a quadrature formula.  Especially in higher spatial dimensions,
these are often computed by fast Fourier transforms.  Usually, both
steps are performed on the same mesh.  Nevertheless, the convolution
is highly regular while also being computationally expensive. Thus, in
this work we show that using different grids for the two methods may
significantly reduce the computational time or, equivalently, may
yield more precise solutions without increasing the computational
cost. We focus on general first-order finite volume schemes but,
nevertheless, we remark that the presented approach can also be applied
to higher-order methods.

Clearly, it is natural to expect that the benefit of this multigrid
method increases as the number $d$ of space dimensions
increases. Therefore, we detail the case $d=2$ as a prototype for the
general $d$-dimensional case. Moreover, we consider explicitly the
case $d=1$, which provides an accessible framework for introducing and
understanding the multigrid method, while also illustrating its
effectiveness in one spatial dimension.

For completeness, we recall that many of the applications, theorems
and numerical methods quoted above can be extended to the case of
balance laws, i.e., of~\eqref{eq:1} with a local or nonlocal term on
the right hand side. More precisely, if the source term contains
further convolution integrals, the use of the present multigrid method
is likely to be even more convenient.

The use of a hierarchy of computational grids is a classical tool in
numerical analysis. We refer to~\cite{Hac85, BHM00} for general
introductions to multigrid methods, and to~\cite{Spe87, WJ08}, for
results specific to hyperbolic conservation laws. Here, the term
multigrid refers to the use of separate spatial grids for the
convective step and for the evaluation of the nonlocal terms. It does
not employ the smoothing and coarse-grid correction cycles typically
associated with classical multigrid solvers.

\medskip

The multigrid method is detailed in Section~\ref{sec:multigrid-method}
including rigorous estimates on the numerical error and on the
computational complexity. Then, in Section~\ref{sec:numer-integr},
numerical experiments show the effectiveness of the multigrid method
in sample situations. All analytical proofs are deferred to
Section~\ref{sec:analytical-proofs}. We stress that, as motivated
above, each section considers the cases of dimension $d=1$ and,
separately, that of dimension $d=2$. Section~\ref{sec:conclusion}
concludes this work.

\section{The Multigrid Method}
\label{sec:multigrid-method}

A framework in which the Cauchy problem for~\eqref{eq:1} is well posed
consists of the following assumptions, see~\cite{CGL12, ACG15}, on
$f$, $\eta$, and on the initial datum $\rho^o$, which we assign at
time $t=0$.

\begin{enumerate}[label=\bf($\mathbf{f}$)]
\item \label{item:1}
  $f^k \in \C2 (\reali_+ \times\reali^d \times \reali \times \reali^h;
  \reali^d)$ for $k \in \{1, \ldots, m\}$. There exists a positive
  $\mathcal{M}$ such that for all $\rho \in \reali^m$, the $\W1\infty$
  norms of the derivatives of the map $(t,x,w) \mapsto f (t,x,\rho,w)$
  are all bounded by $\mathcal{M}\,\norma{\rho}$. $\nabla_\rho f^k$ is
  in
  $\W1\infty(\reali_+ \times\reali^d \times \reali \times \reali^h;
  \reali^{m\times d})$. For all
  $(t,x,w) \in \reali_+ \times \reali^d \times \reali^h$,
  $f (t,x,0,w) = 0$.

\end{enumerate}

\begin{enumerate}[label=\bf($\etab$)]
\item \label{item:2}
  $\eta \in (\C2 \cap \W2\infty \cap \L1) (\reali^d; \reali^{h \times
    m})$.
\end{enumerate}

\begin{enumerate}[label=\bf($\mathbf{\rhob^o}$)]
\item \label{item:3}
  $\rho^o \in (\L1 \cap \L\infty \cap \BV) (\reali^d; \reali^m_+)$.
\end{enumerate}

\noindent By $\norma{\cdot}$, we denote the Euclidean norm.  Recall
the definition of solution to the Cauchy problem for~\eqref{eq:1}, see
e.g.~\cite{CGL12, ACG15, beckers2026}, which is based on the usual
definition of {Kru\v zkov} solution~\cite[Definition~1]{Kruzkov}.

\begin{definition}
  \label{def:sol}
  By \emph{solution} to~\eqref{eq:1} with initial datum $\rho^o$
  assigned at time $t=0$, we mean a map
  $\rho \in \C0\left( \reali_+; \L1 (\reali^d; \reali^m) \right)$ such
  that, setting for $k \in \{1, \ldots, m\}$
  \begin{displaymath}
    \mathcal{F}^k (t,x,r)
    \coloneq
    f^k\left( t, x, r, \left(\eta * \rho (t)\right) (x)\right)
  \end{displaymath}
  the function $(t,x) \mapsto \rho^k (t,x)$ is a {Kru\v zkov} solution
  to
  \begin{displaymath}
    \left\{
      \begin{array}{l}
        \partial_t r + \div \mathcal{F}^k (t,x,r) =0
        \\
        r (0,x) = (\rho^o)^k (x) \,.
      \end{array}
    \right.
  \end{displaymath}
\end{definition}

As is well known, the condition $f (t,x,0,w) = 0$ in~\ref{item:1}
ensures that nonnegative initial data yield nonnegative solutions, see
e.g., \cite{Kruzkov} or~\cite[Theorem~2.3]{ACT15}.

\begin{remark}
  \label{rem:compact}
  \rm As it is customary, condition~\ref{item:1} is stated so as to
  impose global requirements. On the other hand, solutions
  to~\eqref{eq:1} are known to satisfy $\L\infty$ bounds preventing
  any blow up at any finite time. Hence, \ref{item:1} can be relaxed
  to hold uniformly for $\rho$ and $w$ varying in specific compact
  sets.
\end{remark}

Several results in the literature deal with the well posedness of
systems of the type~\eqref{eq:1}, see for
instance~\cite{aggarwal2024well, MR3447130, CGL12, MR3397337,
  MR3057143, GR24,RWGG20, MR3670045}. In particular, under
assumptions~\ref{item:1}, \ref{item:2} and~\ref{item:3},
\cite[Theorem~2.3]{ACG15} ensures existence of solutions
while~\cite[Theorem~4.2]{beckers2026} proves uniqueness. As it is
customary, most of the cited results assume $d = 2$, since the general
case is proved analogously.  Remark that as a consequence
of~\ref{item:1}, the flux can be written, for
$k \in \{1, \ldots, m\}$, as
$f^k (t,x,\rho^k,w) = \rho^k \, \tilde{f}^k (t,x,\rho^k,w)$ for a
suitable $\tilde{f}^k \in \C1$. Whenever $\tilde{f}^k$ is independent
of $\rho^k$, the requirement of a {Kru\v zkov} solution in
Definition~\ref{def:sol} can be relaxed to that of a merely
distributional solution.

To numerically integrate~\eqref{eq:1}, we adopt a time step of size
$\dt > 0$ and define the times $t^n \colonequals n \, \dt$ with
$n \in \naturali$. We also introduce a uniform Cartesian grid
$\mathcal{G}^f$ of size $\df > 0$ in $\reali^d$ defining the
$d$-dimensional cell
$C \coloneq [-\frac12 \, \df, \frac12 \, \df\mathclose[^d$ and the
points $x_i \colonequals i \, \df$, where $i \in \interi^d$.  The
extension to a mesh consisting of cells with different sizes along the
different axes is merely technical and here not of interest.
Introduce the piecewise constant approximation $\rho^o_\Delta$ of the
initial datum $\rho^o \in \L1 (\reali^d; \reali^m)$:
\begin{equation}
  \label{eq:34}
  \rho^o_\Delta (x) \colonequals \sum_{i \in \interi^d}
  \rho_i^o \; \caratt{x_i+C} (x)
  \quad \mbox{ where } \quad
  \rho_i^o \colonequals \frac{1}{(\df)^d} \int_{x_i + C}
  \rho^o (x) \d{x}
  \quad \mbox{ for } i \in \interi^d \,.
\end{equation}
At subsequent time steps, the approximate solution $\rho_\Delta$ is
computed iteratively by means of a first-order finite volume method
that provides the cell averages $\rho_i^n$ for $i \!\in\! \interi^d$
and $n \!\in\! \naturali$.  The approximate solution is then
\begin{equation}
  \label{eq:23}
  \rho_\Delta (t, x) \colonequals
  \sum_{n \in \naturali^{\vphantom{d}}} \sum_{i \in \interi^d}
  \rho_i^n \; \caratt{[t^n, t^{n+1}[ \times (x_i+C)} (t, x) \,.
\end{equation}
More precisely, a fixed numerical core is iterated to pass from the
approximation \mbox{$\rho_\Delta^n \coloneqq \rho_\Delta (t^n)$} at
time $t^n$ to $\rho_\Delta^{n+1}$ at the subsequent time
$t^{n+1}$. This core consists of the computation of convolution
integrals and of the convective part. The former enters the numerical
flux and can be computed by means of classical quadrature
{formnul\ae}. The latter relies on the application of the finite
volume method. A classical example is the Lax-Friedrichs
method~\cite[\S~4.6]{MR1925043} adapted to nonlocal fluxes, see e.g.\
\cite{ACG15, ACT15, MR3447130, beckers2026}.

To gain efficiency, we use the grid $\mathcal{G}^f$ for the convective
part and we introduce a new grid $\mathcal{G}^\eta$ with mesh size
$\deta$ to compute the convolutions.  For simplicity, we assume
throughout that either $\deta / \df$ or $\df / \deta$ is a positive
integer, denoted by $\kappa \in \naturali$. As a consequence, the core
computational block is split in the following steps.

\begin{center}
  \begin{minipage}{0.7\textwidth}
    \begin{enumerate}[label={\bf(Step~\arabic*)}]
    \item \label{item:11} the approximate solution is transferred from
      $\mathcal{G}^f$ to $\mathcal{G}^\eta$,
    \item \label{item:12} the convolution integral is computed on the
      grid $\mathcal{G}^\eta$,
    \item \label{item:13} the result of the convolution is transferred
      from $\mathcal{G}^\eta$ to $\mathcal{G}^f$,
    \item \label{item:14} the convective step is computed on the grid
      $\mathcal{G}^f$.
    \end{enumerate}
  \end{minipage}
\end{center}

\noindent Next, we detail each of the above steps, first for the
general $d$-dimensional case, and then particularized to the one- and
two-dimensional settings. As is to be expected, see Figure~\ref{fig:1}
and the discussion in Section~\ref{sec:numer-integr}, the choice
$\deta < \df$, i.e.~$\deta = \frac{1}{\kappa} \, \df$, leads to
unsatisfactory results. Therefore, in the forthcoming paragraphs, we
detail the case $\deta > \df$, \mbox{i.e.~$\deta = \kappa \, \df$}
with $\kappa \in \naturali\setminus \{0\}$. The case $\deta < \df$ is
considered only briefly for $d=1$ in~\eqref{eq:67}.

\paragraph{\ref{item:11}} The density $\rho_\Delta^n$ defined on
$\mathcal{G}^f$ is transferred to $\widecheck\rho_\Delta^n$ on
$\mathcal{G}^\eta$ so that the mass is locally preserved. Since
$\deta = \kappa \, \df$ for a $\kappa \in \naturali\setminus \{0\}$ ,
we use the arithmetic averages
\begin{equation}
  \label{eq:21}
  \widecheck{\rho}^n_i
  \colonequals
  \frac{1}{\kappa^d}
  \sum_{\kappa\,i \leq p < \kappa (i +\mathbf{1})}
  \rho^n_p
  \qquad\qquad i \in \interi^d,
\end{equation}
where $\mathbf{1} \in \interi^d$ denotes the vector with all entries
equal to $1$, i.e.\ $\mathbf{1} = [1 \cdots 1 \cdots 1]^\intercal$ and
we use the componentwise partial ordering defined by $a \leq b$ if and
only if $a_\ell \leq b_\ell$ for all $\ell \in \{ 1, \ldots, d\}$.

\paragraph{\ref{item:12}} The convolution integrals in~\eqref{eq:1}
are
\begin{equation}
  \label{eq:22}
  \left( \eta * \rho (t) \right)_\ell (x)
  \coloneq
  \int_{\reali^d} \sum_{k=1}^m
  \eta_\ell^k (y) \; \rho^k (t, x-y) \, \d{y}
  \qquad
  \ell \in \{1, \ldots, h\} \,.
\end{equation}
Their approximate values $\widecheck{w}_{i-\frac12 e_\ell}$, for
$i \in \interi^d$ and $\ell \in \{1, \ldots, d\}$, are computed on the
grid $\mathcal{G}^\eta$ by the composite midpoint rule. Here and
below, $e_\ell$ denotes the $\ell$-th canonical unit base vector.
Explicit choices for \eqref{eq:22} are in~\eqref{eq:9} for the case
$d = 1$ and in~\eqref{eq:9-2},\eqref{eq:16} for $d = 2$.

\paragraph{\ref{item:13}} The (vector) values $\widecheck{w}$ at the
cell interfaces of the coarse grid $\mathcal{G}^\eta$ are transferred,
through a linear interpolation, to the values $w$ at the cell
interfaces of the fine grid $\mathcal{G}^f$. When $\deta > \df$,
i.e.~$\deta = \kappa \, \df$, the general interpolation formula for
$i \!\in\! \interi^d$, $\nu \in\{0,\dots,\kappa-1\}^d$, and
$\ell\in\{1,\dots,d\}$ is
\begin{eqnarray}
  \label{eq:18}
  w_{\kappa\, i+ \nu-\frac12 e_\ell + \left\lfloor
  \frac{\kappa}{2} \right\rfloor (\mathbf{1}{-}e_\ell)}
  & \coloneq
  & \sum_{\varepsilon \in\{0,1\}^d}
    \widecheck{w}_{i-\frac12 e_\ell+\varepsilon}
    \prod_{r=1}^{d}
    \left(\theta_r^{(\ell)}\right)^{\varepsilon_r}
    \left(1-\theta_r^{(\ell)}\right)^{1-\varepsilon_r},
  \\
  \nonumber
  \text{where }
  \theta_r^{(\ell)}
  & \coloneq
  & \begin{cases}
    \dfrac{\nu_\ell}{\kappa},
    & r=\ell,\\[6pt]
    \dfrac{\widetilde{\nu}_r}{\kappa},
    & r\neq\ell,
  \end{cases}
    \quad
    \text{ with }
    \widetilde{\nu}_r
    \coloneq
    \begin{cases}
      \nu_r,
      & \kappa\mbox{ odd},\\[3pt]
      \nu_r+\dfrac12,
      & \kappa\mbox{ even}.
    \end{cases}
\end{eqnarray}
Explicit {formul\ae} specific to the $1d$ case are in~\eqref{eq:20}
while the $2d$ case is in~\eqref{eq:20-2}.  Note that, in general,
$\widecheck{w}_{i-\frac12 e_\ell}$ is not the point value at
$x=(i-\frac12 e_\ell)\deta$ for $i \!\in\! \interi^d$,
$\ell\in\{1,\dots,d\}$, due to the alignment of the two grids
$\mathcal{G}^f$ and $\mathcal{G}^\eta$, see Remark~\ref{rem:locGeta}.

We stress that the cost of the interpolations in~\ref{item:11}
and~\ref{item:13} above, although not essentially relevant, is always
considered in the numerical tests below. Moreover, since these two
steps are applied at a fixed time, we omit the $t$ --- or $n$ ---
dependence.

\paragraph{\ref{item:14}} Now, the approximate solution at the
subsequent time step $t^{n+1}$ can be computed. Typically, one
exploits a first-order finite volume scheme with a suitable numerical
flux.  This method can be written in the general $d$-dimensional case
as
\begin{equation}
  \label{eq:30}
  \rho^{n+1}_i
  {\coloneq}
  \rho^n_i
  {-}
  \dfrac{\dt}{\df}
  \sum_{\ell=1}^{d}
  \mleft( \!
  F_\ell \bigl(t^n, x_{i+\tfrac{1}{2}e_\ell},
  \rho^n_i, \rho^n_{i+e_\ell}, w_{i+\tfrac{1}{2} e_\ell}\bigr)
  {-}
  F_\ell \bigl(t^n, x_{i-\tfrac{1}{2}e_\ell},
  \rho^n_{i-e_\ell},\rho^n_i, w_{i-\tfrac{1}{2} e_\ell}\bigr) \!\!
  \mright).
\end{equation}
Here, $F_\ell$ is the $\ell$-th component of the numerical flux. In
the cases $d = 1$, respectively $d = 2$, the
expressions~\eqref{eq:13}, respectively~\eqref{eq:firstorderscheme2d},
\eqref{eq:35}, substitute~\eqref{eq:30}.  In particular, if $d=2$ we
adopt the usual dimensional splitting.

A classical example is the Lax-Friedrichs numerical flux,
see~\cite[\S~4.6]{MR1925043} or~\cite[Eq.~(2.3)]{ACG15}, where for
$\ell \in \{1, \ldots, d\}$, $k \in \{1, \ldots, m\}$,
\begin{equation}
  \label{eq:7}
  F_\ell^k (t,x,\rho_L^k,\rho_R^k,w)
  \colonequals
  \dfrac12
  \left(
    f_\ell^k (t,x,\rho_L^k,w) + f_\ell^k (t,x,\rho_R^k,w)
  \right)
  - \dfrac{\alpha}{2} \, (\rho_R^k-\rho_L^k),
\end{equation}
with
$\alpha \geq \norma{\partial_\rho f_\ell^k}_{\L\infty (\reali_+ \times
  \reali^d \times\reali \times \reali^h; \reali)}$. In many
applications of nonlocal conservation laws, for instance traffic
flow~\cite{MR3447130, GS16, CG18, CFG+20}, crowd
dynamics~\cite{ACG15,CR19,BGIV20,goatin2025pedestrians,GR24,CGL12} or
particle sedimentation~\cite{MR2772627}, the flux has the
multiplicative form
\begin{equation}
  \label{eq:multflux}
  f^k_\ell(t, x, \rho, \eta * \rho) = g^k(\rho) \, v^k_\ell(t,x,\eta*\rho)
\end{equation}
(where $g$ and $v$ satisfy suitable assumptions) and the numerical
flux can be chosen to take advantage of this structure, see~\cite[(i)
in Def.~3.2]{FSS23} and~\cite[Remark~3.4]{beckers2026}. A possible
choice is, see~\cite[Eq.~(9)]{beckers2026},
\begin{equation}
  \label{eq:32}
  F_\ell^k (t,x,\rho_L^k,\rho_R^k,w)
  \coloneq
  \dfrac12 \!
  \left( \!\! \left(
      g^k (\rho_L^k)
      +
      g^k (\rho_R^k)
    \right)
    \sgn v_\ell^k (t,x,w)
    -
    \alpha (\rho_R^k- \rho_L^k)
    \!\!\right) \!
  \modulo{v_\ell^k (t,x,w)} \,,
\end{equation}
with
$\alpha \geq \norma{\nabla_\rho g^k}_{\L\infty (\reali; \reali)}$.

In the sequel, we impose the following requirements on the numerical
flux $F$ in~\eqref{eq:30}\footnote{Here, $F \in \reali^{m\times d}$,
  where, for $k \in \{1, \ldots, m\}$ and $\ell \in \{1, \ldots, d\}$,
  $F^k_\ell$ depends on $\rho_L,\rho_R \in \reali^m$ only through
  $\rho_L^k,\rho_R^k \in \reali$, i.e.,
  $F^k_\ell= F^k_\ell (t,x, \rho_L^k, \rho_R^k,w)$.}  also relating it
to the flux $f$ in~\eqref{eq:1}: Similarly to what was done when
stating~\ref{item:1}, for simplicity we require the conditions below
globally, resorting to Remark~\ref{rem:compact} to relax boundedness
only on compact sets in $\rho$ and $w$.

\begin{enumerate}[label=\bf($\mathbf{F\arabic*}$)]
\item \label{item:4} Consistency: for all
  $(t,x,\rho,w) \in \reali_+ {\times} \reali^d {\times} \reali^m
  {\times} \reali^h$, $F (t,x,\rho,\rho,w) = f (t,x,\rho,w)$.

\item \label{item:6} Lipschitz Continuity: for all
  $(t,x,w) {\in} \reali_+ {\times} \reali^d {\times} \reali^h$, the
  map $(\rho_L,\rho_R) {\mapsto} F (t,x,\rho_L,\rho_R,w)$ is Lipschitz
  continuous uniformly in $(t,x)$ with Lipschitz constants
  $L_{\rho_L}, L_{\rho_R} >0 $.

\item \label{item:5} Monotonicity: for all
  $(t,x,\rho_L,\rho_R, w) \in \reali_+ {\times} \reali^d \times
  \reali^m \times \reali^m \times \reali^h$, the map
  $\rho \mapsto  F (t,x,\rho, \rho_R,w)$ is non decreasing and the
  map $\rho \mapsto F (t,x,\rho_L,\rho,w)$ is non increasing.

\item \label{item:10} Second Order Bound: there exists $L > 0$ such
  that for all $\ell,p \in \{1, \ldots, d\}$ with $\ell \neq p$, for
  all $t \in \reali_+$, $x_L,x_R \in \reali^d$ with
  $x_R = x_L + \df e_p$, $\rho_L, \rho_R \in \reali^m$ and
  $w_L, w_R \in \reali^h$
  \begin{gather*}
    \norma{
      F_\ell (t, x_L, \rho_L, \rho_R, w_L)
      -
      f_\ell (t, x_L, \rho_R, w_L)
      -
      F_\ell (t, x_R, \rho_L, \rho_R, w_R)
      +
      f_\ell (t, x_R, \rho_R, w_R)}
    \\
    +
    \norma{
      F_\ell (t, x_L, \rho_L, \rho_R, w_L)
      -
      f_\ell (t, x_L, \rho_L, w_L)
      -
      F_\ell (t, x_R, \rho_L, \rho_R, w_R)
      +
      f_\ell (t, x_R, \rho_L, w_R)}
    \\
    \leq
    L \left( \df + \norma{w_R - w_L} \right)
    \left(
      \norma{\rho_R - \rho_L}
      +
      \left( \norma{\rho_L} + \norma{\rho_R} \right)
      \left( \df + \norma{w_R - w_L} \right)
    \right).
  \end{gather*}
\end{enumerate}

\noindent The last condition~\ref{item:10} is void in the case $d=1$
since there are no distinct $\ell,p \in \{1, \ldots, d\}$.

Then, as is standard, a Courant - Friedrichs - Lewy condition is also
required.
\begin{enumerate}[label=\bf(CFL)]
\item\label{item:CFL} The mesh sizes $\dt$ and $\df$ satisfy the
  inequality
  $\dfrac{\dt}{\df} \leq \dfrac{1}{L_{\rho_L} + L_{\rho_R}}$.
\end{enumerate}

\noindent In the general $d$ dimensional case, when operator splitting
is not used, \ref{item:CFL} needs to be reinforced to
$\frac{\dt}{\df} \leq \frac{1}{d(L_{\rho_L} + L_{\rho_R})}$.  For
further discussion we refer to~\cite[Remark~3.6]{beckers2026}.  Note
that neither of the CFL conditions depends on the mesh size $\deta$.

The use of a numerical flux satisfying all
requirements~\ref{item:4}--\ref{item:10} yields, under~\ref{item:CFL},
approximate solutions that, up to a subsequence, converge in $\Lloc1$
to the solution of~\eqref{eq:1}, as proved
in~\cite[Theorem~3.5]{beckers2026} in the case $d = 2$. The case
$d = 1$ is clearly comprised.

\goodbreak

We now particularize the above description to the cases $d=1$ and
$d=2$.

\paragraph{The $1$d Case.}

When $d = 1$, the general {formul\ae} above admit the following
simpler form, where $n \in \naturali$ and $i \in \interi$:
\begin{align}
  \label{eq:19}
  \mbox{\ref{item:11}}
  &
  & \widecheck{\rho}^n_i
  & \colonequals
    \displaystyle\frac{1}{\kappa}
    \sum_{\nu=0}^{\kappa-1}
    \rho^n_{\kappa\,i+\nu} \,,
  \\
  \label{eq:9}
  \mbox{\ref{item:12}}
  &
  & \widecheck{w}_{i+\frac12}
  & \colonequals
    \displaystyle\sum_{p\in \interi}
    \eta \left( (p +\frac12) \, \deta\right) \,
    \widecheck{\rho}^n_{i-p}
    \;\deta \,,
  \\
  \label{eq:20}
  \mbox{\ref{item:13}}
  &
  & w_{\kappa i + \nu - \frac12}
  & \colonequals
    \left(1-\frac{\nu}{\kappa}\right) \, \widecheck{w}_{i-\frac12}
    +
    \frac{\nu}{\kappa} \, \widecheck{w}_{i+\frac12} \,,\!\!
  &
  & \nu \in \{0, \ldots, \kappa-1\} \,,\!\!
  \\
  \label{eq:13}
  \mbox{\ref{item:14}}
  &
  & \rho_i^{n+1}
  & \colonequals
    \displaystyle
    \rho^n_i
    -
    \dfrac{\dt}{\df}
    \left(
    F (t^n, x_{i+\frac12}, \rho^n_i, \rho^n_{i+1}, w_{i+\frac12})
    \right.
  \\
  \nonumber
  &
  &
  &  \qquad \qquad \qquad\left.
    -
    F (t^n, x_{i-\frac12}, \rho^n_{i-1}, \rho^n_i, w_{i-\frac12})
    \right) \,.\!\!\!
\end{align}

For completeness, we specify that in the case $\deta < \df$,
i.e.~$\deta = \frac{1}{\kappa} \, \df$ for a $\kappa \in \naturali$,
the interpolations have to be defined differently. Thus, \ref{item:11}
and~\ref{item:13} become
\begin{equation}
  \label{eq:67}
  \widecheck{\rho}^n_i
  \colonequals
  \rho^n_{\lfloor i/\kappa\rfloor}
  \quad \mbox{ and } \quad
  w_{i-\frac{1}{2}} \colonequals \widecheck{w}_{\kappa\, i - \frac{1}{2}}
\end{equation}
where, for $x \in \reali$,
$ \lfloor x \rfloor \coloneq \max\left\{ h \in \interi \colon h \leq x
\right\}$. Similarly, since each point value that has to be determined
is already computed in~\ref{item:12}.

As customary, the well posedness of~\eqref{eq:1} as well as the
convergence of any numerical algorithm in the $d = 1$ case can be seen
as a byproduct of the $d = 2$ case, which we present below.  Here we
only note that, in the one-dimensional case, convergence still holds
under assumptions weaker than~\ref{item:1}, \ref{item:2}
and~\ref{item:3} as, for instance, in traffic flow models with
\textit{look-ahead} dynamics, see~\cite[Assumption~2.1]{FSS23}.

\paragraph{The $2$d Case.}
We adopt the standard --- typically more efficient~--- implementation
of dimensional splitting~\cite[\S~19.5]{MR1925043}, which slightly
differs from the general presentation at the beginning of this
Section.  Indeed, Steps~1 to~4 have to be executed first along, say,
the $x_1$-direction and then along the $x_2$-direction. Thus, for
$n \in \naturali$ and $i,j \in \interi$ the multigrid method can be
stated as follows
\begin{align}
  \label{eq:19-2}
  x_1\mbox{-\ref{item:11}}
  &
  & \widecheck{\rho}^n_{i,j}
  & \colonequals
    \frac{1}{\kappa^2}
    \sum_{\nu_1,\nu_2=0}^{\kappa-1}
    \rho^n_{\kappa\,i+\nu_1, \kappa\,j+\nu_2} \,,
  \\[12pt]
  \label{eq:9-2}
  x_1\mbox{-\ref{item:12}}
  &
  & \widecheck{w}_{i+\frac{1}{2},j}
  & \colonequals
    \sum_{p,q\in \interi}
    \eta \bigl((p + \tfrac{1}{2}) \deta, q \deta\bigr) \,
    \widecheck{\rho}^n_{i-p, j-q}
    \;(\deta)^2 \,,
  \\[12pt]
  \nonumber
  x_1\mbox{-\ref{item:13}}
  &
  & w_{\kappa i + \nu_1 - \frac{1}{2}, \kappa j + \left\lfloor \frac{\kappa}{2} \right\rfloor + \nu_2}
  & \colonequals
    \Bigl(1-\frac{\nu_1}{\kappa}\Bigr)
    \Bigl(1-\frac{\widetilde{\nu}_2}{\kappa}\Bigr)
    \widecheck{w}_{i-\frac{1}{2},j}
    + \Bigl(1-\frac{\nu_1}{\kappa}\Bigr)
    \frac{\widetilde{\nu}_2}{\kappa}
    \widecheck{w}_{i-\frac{1}{2},j+1} \,,
  \\
  \label{eq:20-2}
  &
  &
  & \phantom{{}\colonequals{}}
    +\frac{\nu_1}{\kappa}
    \Bigl(1-\frac{\widetilde{\nu}_2}{\kappa}\Bigr)
    \widecheck{w}_{i+\frac{1}{2},j}
    + \frac{\nu_1}{\kappa}\frac{\widetilde{\nu}_2}{\kappa}
    \widecheck{w}_{i+\frac{1}{2},j+1} \,,
  \\
  \nonumber
  &
  & \omit\rlap{
    where $\nu_1,\nu_2 \in \{0, \dots, \kappa-1\}$
    and
    $\widetilde{\nu}_2
    \coloneq
    \left\{
    \begin{array}{ll}
      \nu_2
      & \kappa\mbox{ odd,}
      \\
      \nu_2 + \frac12
      & \kappa \mbox{ even,}
    \end{array}
    \right.
    $
    }
  \\[12pt]
  \nonumber
  x_1\mbox{-\ref{item:14}}
  &
  & \rho_{i,j}^{n+\frac12}
  & \colonequals
    \displaystyle
    \rho^n_{i,j}
    -
    \dfrac{\dt}{\df}
    \Bigl(
    F_1 (t^n, x_{i+\frac12,j}, \rho^n_{i,j}, \rho^n_{i+1,j}, w_{i+\frac12,j})
  \\
  \label{eq:firstorderscheme2d}
  &
  &
  & \qquad\qquad\qquad
    -
    F_1 (t^n, x_{i-\frac12,j}, \rho^n_{i-1,j}, \rho^n_{i,j}, w_{i-\frac12,j})
    \Bigr).
\end{align}
Along the $x_2$-direction we then iterate analogously, as follows:
\begin{align}
  \label{eq:19-2bis}
  x_2\mbox{-\ref{item:11}}
  &
  & \widecheck{\rho}^{n+\frac12}_{i,j}
  & \colonequals
    \frac{1}{\kappa^2}
    \sum_{\nu_1,\nu_2=0}^{\kappa-1}
    \rho^{n+\frac12}_{\kappa\,i+\nu_1, \kappa\, j+\nu_2} \,,
  \\[12pt]
  \label{eq:16}
  x_2\mbox{-\ref{item:12}}
  &
  & \widecheck{w}_{i,j+\frac{1}{2}}
  & \colonequals
    \sum_{p,q\in \interi}
    \eta \bigl(p \deta, (q+\tfrac{1}{2}) \deta\bigr) \,
    \widecheck{\rho}^{n+\frac12}_{i-p, j-q}
    \;(\deta)^2 \,,
  \\[12pt]
  \nonumber
  x_2\mbox{-\ref{item:13}}
  &
  & w_{\kappa i + \left\lfloor \frac{\kappa}{2} \right\rfloor + \nu_1, \kappa j + \nu_2 - \frac{1}{2}}
  & \colonequals
    \Bigl(1-\frac{\widetilde{\nu}_1}{\kappa}\Bigr)
    \Bigl(1-\frac{\nu_2}{\kappa}\Bigr)
    \widecheck{w}_{i,j-\frac{1}{2}}
    +
    \frac{\widetilde{\nu}_1}{\kappa}
    \Bigl(1-\frac{\nu_2}{\kappa}\Bigr)
    \widecheck{w}_{i+1,j-\frac{1}{2}} \,,
  \\
  \label{eq:33}
  &
  &
  & \phantom{{}\colonequals{}}
    + \Bigl(1-\frac{\widetilde{\nu}_1}{\kappa}\Bigr)
    \frac{\nu_2}{\kappa}
    \widecheck{w}_{i,j+\frac{1}{2}}
    + \frac{\widetilde{\nu}_1}{\kappa} \frac{\nu_2}{\kappa}
    \widecheck{w}_{i+1,j+\frac{1}{2}} \,,
  \\
  \nonumber
  &
  & \omit\rlap{
    where $\nu_1,\nu_2 \in \{0, \dots, \kappa-1\}$
    and
    $\widetilde{\nu}_1
    \coloneq
    \left\{
    \begin{array}{ll}
      \nu_1
      & \kappa\mbox{ odd,}
      \\
      \nu_1 + \frac12
      & \kappa \mbox{ even,}
    \end{array}
    \right.
    $
    }
  \\[12pt]
  \nonumber
  x_2\mbox{-\ref{item:14}}
  &
  & \rho_{i,j}^{n+1}
    \colonequals
    \displaystyle
    \rho^{n+\frac12}_{i,j}
    -
  &  \dfrac{\dt}{\df}
    \Bigl(
    F_2 (t^{n+\frac12}, x_{i,j+\frac12}, \rho^{n+\frac12}_{i,j}, \rho^{n+\frac12}_{i,j+1}, w_{i,j+\frac12})
  \\
  \label{eq:35}
  &
  &
  & \qquad
    -
    F_2 (t^{n+\frac12}, x_{i,j-\frac12}, \rho^{n+\frac12}_{i,j-1}, \rho^{n+\frac12}_{i,j}, w_{i,j-\frac12})
    \Bigr) \,.
\end{align}
\noindent The distinction between odd and even refinement factors
in~\ref{item:13} arises from the relative alignment of the coarse and
fine cell-centered grids.  For odd $\kappa$, the staggered fine-grid
$\mathcal{G}^f$ geometry yields an integer-valued offset, whereas for
even $\kappa$ the coarse-cell midpoint of the cell interface lies
midway between two fine-grid points. Hence, in the latter case, the
fine-grid index is represented as
$\widetilde\nu_\ell = \nu_\ell + \frac12$, for $\ell \in \{1,2\}$.

\begin{remark}[Location of the coarse-grid convolution values]
  \label{rem:locGeta}
  \rm On $\mathcal{G}^\eta$, the coarse-grid interface values
  $\widecheck{w}_{i-\frac12}$ and $\widecheck{w}_{i+\frac12}$ for
  $d=1$ are located at the fine-grid interface points
  $x_{\kappa i - \frac{1}{2}}$ and $x_{\kappa (i+1) - \frac{1}{2}}$,
  respectively, for $i \in \interi$, while the cell centers of the
  coarse grid $\mathcal{G}^\eta$ are located at
  $x_{\kappa i + \tfrac{\kappa-1}{2}}$.  For $d=2$ the points of the
  convolutions $\widecheck{w}_{i+\frac12,j}$, $i,j \in \interi$ are
  located at
  $x_{\kappa(i+1)-\frac{1}{2}, \kappa j + \frac{\kappa - 1}{2}}$.
  Note that for even $\kappa$ this does not coincide with a location
  of a determined fine-grid convolution point.
\end{remark}

\subsection{Convergence and Efficiency of the Method}
\label{sec:rigorous-estimates}

When evaluating the convergence of the multigrid method, particular
care is needed to control the nonlocal terms. Indeed, this is where
the grid change plays a key role. Once Lemma~\ref{lem:wdiff} provides
this control yielding estimates analogous to those
in~\cite[Lemma~A.2]{ACG15}, the convergence of the multigrid method
follows directly.

\begin{theorem}[Convergence of the multigrid method]
  \label{thm:convergence2d}
  Fix $d=2$ and $\kappa \in \naturali \setminus\{0\}$. Let
  ~\ref{item:1}, \ref{item:2} and~\ref{item:3} hold. Choose a
  numerical flux satisfying~\ref{item:4}, \ref{item:6}, \ref{item:5}
  and~\ref{item:10}. Then, the approximate solutions $\rho_\Delta$
  computed by the multigrid method detailed in~\ref{item:11},
  \ref{item:12}, \ref{item:13} and~\ref{item:14} with time step size
  $\dt$ and space meshes with sizes $\df$, $\deta = \kappa \, \df$
  satisfying~\ref{item:CFL}, converge as $\dt, \df \to 0$ in
  $\Lloc1(\reali^2; \reali^m)$ on every bounded interval $[0,T]$ to
  the unique weak entropy solution $\rho$ to~\eqref{eq:1}, with
  initial datum $\rho^o$, in the sense of
  Definition~\ref{def:sol}. Moreover, if for a $k \in \{1, \ldots, m\}$,
  \begin{displaymath}
    (\rho^o)^k \geq 0
    \implies
    \mbox{ for all } t \in \reali_+
    \quad
    (\rho_\Delta (t))^k \geq 0
    \quad \mbox{ and } \quad
    (\rho (t))^k \geq 0 \,.
  \end{displaymath}
  If, for a $k \in \{1, \ldots, m\}$, there exists
  $(\rho_*)^k \in \reali_+$ such that $f^k (t,x,\rho^k_*,w) =0$ for
  all $(t,x,w) \in \reali_+ \times \reali^d \times \reali^h$, then
  \begin{displaymath}
    (\rho^o)^k \leq (\rho_*)^k
    \implies
    \mbox{ for all } t \in \reali_+
    \quad
    (\rho_\Delta (t))^k \leq (\rho_*)^k
    \quad \mbox{ and } \quad
    (\rho (t))^k \leq (\rho_*)^k \,.
  \end{displaymath}
\end{theorem}

\noindent The proof of Theorem~\ref{thm:convergence2d} is outlined in
Section~\ref{sec:analytical-proofs}. It consists of blending the
estimates provided by Lemma~\ref{lem:wdiff} in the procedure used in
the proof of~\cite[Theorem~3.5]{beckers2026}.

\subsubsection{Numerical Error}

The numerical error due to a standard finite volume method to compute
solutions to~\eqref{eq:1} using the single grid $\mathcal{G}^f$ is
$\O (\sqrt{\df})$, see~\cite{aggarwal2024well, aggarwal2025error,
  beckers2026}. The introduction of the grid $\mathcal{G}^\eta$ with
mesh size $\deta = \kappa\, \df$ may increase this error as soon as
$\kappa > 1$. However, $\mathcal{G}^\eta$ is used exclusively in the
computations of the convolutions. Hence --- as we prove below --- the
increase in the error is only $\O((\kappa^2-1)\df)$, a sharp bound
that vanishes when $\kappa=1$, i.e., on a single grid.


We introduce the approximate solution $\widetilde\rho_\Delta$
to~\eqref{eq:1} constructed by means of the same numerical parameters
$\dt$, $\df$ and the same numerical flux $F$, but without the change
of mesh $\df \leftrightarrow \deta$, so that similarly
to~\eqref{eq:23}
\begin{equation}
  \label{eq:55}
  \widetilde\rho_\Delta (t,x)
  \colonequals
  \displaystyle
  \sum_{n \in \naturali}
  \sum_{i \in \interi}
  \widetilde\rho_{i}^{n} \; \caratt{[t^n, t^{n+1}[
    \times
    [x_{i-\frac12}, x_{i+\frac12}[}
  \mleft( t, x \mright)
  \qquad \qquad
  (t,x) \in [0 ,T] \times \reali,
\end{equation}
where, for $n \in \naturali$, $i \in \interi$ and with
$t^n = n \, \dt$, as in~\eqref{eq:9} and~\eqref{eq:13}
\begin{equation}
  \label{eq:14}
  \begin{array}{@{\!\!}r@{\,}c@{\,}l@{}}
    \widetilde{w}_{i+\frac12}
    & \colonequals
    & \displaystyle
      \sum_{\ell\in \interi}
      \eta \left( (\ell +\tfrac12) \, \df \right) \;
      \widetilde\rho^n_{i-\ell} \, \df \,,
    \\
    \widetilde\rho_i^{n+1}
    & \colonequals
    & \displaystyle
      \widetilde\rho^n_i
      -
      \dfrac{\dt}{\df} \,
      \left(
      F (t^n, x_{i+\frac12}, \widetilde\rho^n_i, \widetilde\rho^n_{i+1},  \widetilde{w}_{i+\frac12})
      -
      F (t^n, x_{i-\frac12}, \widetilde\rho^n_{i-1}, \widetilde\rho^n_i, \widetilde{w}_{i-\frac12})
      \right) \,
  \end{array}
\end{equation}
and with initial datum as in~\eqref{eq:34}.


To prove the subsequent statements, we ask for an additional condition
on the numerical flux function:

\begin{enumerate}[label=\bf($\mathbf{F\arabic*}$), start=5]
\item \label{F5} Another Second Order Bound: there exists a constant
  $L_{\text{F}5} > 0$ such that for all $t \in \reali_+$,
  $x_L,x_R \in \reali^d$, $\rho_L, \rho_M, \rho_R \in \reali^m$ and
  $w_L,w_R,\widetilde w_L,\widetilde w_R\in\reali^h$
  \begin{displaymath}
    \!\!\!
    \begin{aligned}
      &\bigl\|
        F(t,x_L,\rho_L,\rho_M,\widetilde w_L)
        {-}F(t,x_L,\rho_L,\rho_M,w_L)
        {-}F(t,x_R,\rho_M,\rho_R,\widetilde w_R)
        {+}F(t,x_R,\rho_M,\rho_R,w_R)
        \bigr\|
      \\
      &\leq
        L_{\text{F}5}
        \Big[
        \norma{
        (\widetilde w_L-w_L)
        -(\widetilde w_R-w_R)
        }
      \\
      &\quad \quad +
        \mleft(
        \norma{x_R-x_L}
        {+}\norma{\rho_M-\rho_L}
        {+}\norma{\rho_R-\rho_M}
        {+}\norma{w_R-w_L}
        \mright)
        \mleft(
        \norma{\widetilde w_L-w_L}
        {+}\norma{\widetilde w_R-w_R}
        \mright)
        \Big]\!.
    \end{aligned}
  \end{displaymath}
\end{enumerate}

\begin{proposition}
  \label{prop:LxFF5}
  The Lax-Friedrichs~\eqref{eq:7} and the modified
  Lax-Friedrichs~\eqref{eq:32} numerical flux both
  satisfy~\ref{item:4}--\ref{F5},
\end{proposition}

\noindent The proof is deferred to Section~\ref{sec:analytical-proofs}.

Our first error estimate refers to the error induced by the change of
the mesh. Remark that the obtained estimate is optimal in the sense it
vanishes whenever the solution is computed on a single grid, i.e.,
whenever $\kappa = 1$.

\begin{theorem}[Error induced by the grid change]
  \label{thm:errormult}
  Let $d \in \{1,2\}$.  Fix $\kappa \in \naturali \setminus \{0\}$ and
  $T>0$. Let~\ref{item:1}, \ref{item:2} and~\ref{item:3} hold.  If
  $d=1$ we assume $\eta \in \W21(\reali; \reali^{h \times m})$, while
  if $d=2$ we require $\eta \in \W31 (\reali^2;\reali^{h \times
    m})$. Introduce the time step $\dt$ and the Cartesian mesh sizes
  $\df$ and $\deta \coloneq \kappa \, \df$ meeting
  condition~\ref{item:CFL}. Choose a numerical flux $F$
  satisfying~\ref{item:4}, \ref{item:6},\ref{item:5},\ref{item:10}
  and~\ref{F5}. Call $\rho_\Delta$, as in~\eqref{eq:23}, the
  approximate solution constructed by means of the multigrid method
  and $\widetilde \rho_\Delta$ the approximate solution computed on a
  single mesh, i.e., with $\kappa=1$. Then, for all $t \in [0,T]$,
  \begin{equation}
    \label{eq:5}
    \norma{\widetilde\rho_\Delta(t)-\rho_\Delta(t)}_{\L1 (\reali^d; \reali^m)}
    \leq
    \mleft(\exp \mleft(C (t) \, \delta_\kappa t \mright) - 1 \mright)
    (\kappa^2-1)
    \df
  \end{equation}
  where $\delta_\kappa \coloneq 1 + \kappa^2 ( \df + (\df)^2)$ and $C$
  is a locally bounded function depending on norms of the initial
  datum and of the functions in~\eqref{eq:1}. $C$ is independent of
  $\deta, \df$ and $\kappa$.
\end{theorem}

Remark that~\eqref{eq:5} vanishes in both the cases $\kappa=1$ and
$t \to 0$.  In Section~\ref{sec:analytical-proofs}, the proof of
Theorem~\ref{thm:errormult} is detailed in the case $d = 1$ and
outlined in the case $d=2$. The proof of the following total error
estimate directly follows and is deferred to
Section~\ref{sec:analytical-proofs}.

\begin{corollary}[Total error]
  \label{thm:1}
  Call $\rho$ the exact solution to~\eqref{eq:1}. Under the same
  assumptions as in Theorem~\ref{thm:errormult}, for all
  $t \in [0,T]$,
  \begin{equation}
    \label{eq:8}
    \norma{\rho(t) - \rho_\Delta(t)}_{\L1 (\reali^d; \reali^m)}
    \leq
    A \, \sqrt{\df}
    +
    B \, (\kappa^2-1) \, \df  \,.
  \end{equation}
  Here, $A$ depends on $T$, norms of the initial datum and of the
  functions defining~\eqref{eq:1}, but is independent of $\deta, \df$
  and $\kappa$. With the notation in Theorem~\ref{thm:errormult},
  $B = \exp \left( C (T) \, \delta_w \, T\right)$.
\end{corollary}

\subsubsection{Computational Complexity}

We estimate the amount of algebraic operations required by the
multigrid method, comparing it with the single grid method. The
difference between the two costs arises from the convolution integrals
and the additional interpolations between the meshes
$\mathcal{G}^\eta$ and $\mathcal{G}^f$. A pseudocode highlighting
these differences between the initial time and the final time $T$ is
as follows.

\begin{footnotesize}
  \tt
  \begin{center}
    \begin{minipage}{0.55\textwidth}
      \begin{algorithmic}[]
        \While{$t < T$}
          \State \textbf{Step 1:}
          interpolate $\rho$: $\mathcal{G}^f \to \mathcal{G}^\eta$
          \State \textbf{Step 2:}
          convolution on the mesh $\mathcal{G}^\eta$
          \State \textbf{Step 3:}
          interpolate $w$: $\mathcal{G}^\eta \to \mathcal{G}^f$
          \State \textbf{Step 4:}
          finite volume time step
        \EndWhile
      \end{algorithmic}
    \end{minipage}%
    \begin{minipage}{0.45\textwidth}
      \begin{algorithmic}[]
        \While{$t < T$}
          \State
          \State
          convolution on the mesh $\mathcal{G}^f$
          \State
          \State
          finite volume time step
        \EndWhile
      \end{algorithmic}
    \end{minipage}
  \end{center}
\end{footnotesize}

\noindent In the forthcoming estimates, we denote by $N_f$,
respectively $N_\eta$, the number points along one axis in the grid
$\mathcal{G}^f$, respectively $\mathcal{G}^\eta$, so that the number
of cells in the two grids is ${N_f}^d$, respectively
${N_\eta}^d$. Clearly, $N_f = \O(1/\df)$ and $N_\eta = \O(1/\deta)$.

The interpolations between the two meshes $\mathcal{G}^f$ and
$\mathcal{G}^\eta$, i.e.~\ref{item:11} and~\ref{item:13}, are detailed
in~\eqref{eq:19} and~\eqref{eq:20} in case $d = 1$; in~\eqref{eq:19-2}
and~\eqref{eq:20-2} when $d=2$; in~\eqref{eq:21} and~\eqref{eq:18} in
the general case. The arithmetic complexity of each of the two
interpolations is $\O (\kappa^d{N_\eta}^d) = \O ({N_f}^d)$.  The
computational cost of the convolution in~\ref{item:12} depends on how
this operation is accomplished. We approximate the convolution
integrals by composite midpoint rules.  Especially in two or more
spatial dimensions, the Fast Fourier Transform (FFT) is a common
choice to compute these integrals due to its efficiency. Each of the
discrete convolutions of the two arrays is thus computed through the
equality
\begin{displaymath}
  \eta_\ell^k * \rho^k
  =
  \mathtt{FFT}^{-1} \left(
    \mathtt{FFT} (\eta_\ell^k) \odot \mathtt{FFT} (\rho^k)
  \right),
\end{displaymath}
where $\odot$ denotes the pointwise product. The computational cost on
the coarse grid $\mathcal{G}^\eta$ is
$\O\bigl({N_\eta}^d \, \ln ({N_\eta}^d)\bigr)$ and on the fine grid
$\mathcal{G}^f$ it is $\O\bigl({N_f}^d \, \ln ({N_f}^d)\bigr)$, see
e.g.~\cite[\S~2.1]{fukumbong}. The finite volume step
in~\ref{item:14} is identical in the two approaches with a cost of
$\O({N_f}^d)$.

The ratio $R$ between the computational costs of the multigrid method
($\kappa > 1$) and that of the single grid method ($\kappa=1$) is then
estimated as follows:
\begin{flalign}
  \label{eq:59R}
  R
  & =
    \O(1) \,
    \dfrac{{N_f}^d + {N_\eta}^d \, \ln({N_\eta}^d)}{{N_f}^d + {N_f}^d \, \ln({N_f}^d)}
  & [\mbox{From the above discussion}]
  \\
  \nonumber
  & =
    \O(1) \,
    \dfrac{1 + \frac{1}{\kappa^d} \, \left(
    \ln({N_f}^d) -\ln \kappa^d
    \right)}{1 + \ln({N_f}^d)}
  & [\mbox{Since } N_f = \kappa \, N_\eta]
  \\
  \nonumber
  & =
    \O \left(\dfrac{1}{\kappa^d}\right)
    +
    \O(1) \,
    \dfrac{\kappa^d - d\, \ln\kappa - 1}{\kappa^d (1 + d \, \ln {N_f})}
  & [\mbox{Standard computation}]
  \\
  \label{eq:60R}
  & \underset{N_f \to +\infty}{\longrightarrow}
    \O(\kappa^{-d}) \,.
\end{flalign}
We thus expect that the introduction of the coarse grid is beneficial
to reduce the arithmetic complexity, and hence the runtime, of the
numerical integration of~\eqref{eq:1}. In
Section~\ref{sec:numer-integr} the dependence of the computational
cost on $\kappa$ for constant $\df$ is examined in numerical examples,
see in particular \S~\ref{sec:example-times} for a more detailed
discussion of the FFT.

The latter estimate~\eqref{eq:60R} confirms the expected remark that
the gain in the computational cost due to the multigrid method
increases with the space dimension $d$. This remark is confirmed by
the numerical integrations in Section~\ref{sec:numer-integr}. Thus,
the case $d=1$ is confirmed to be the least favorable for the proposed
method, from the computational cost point of view. Nevertheless, the
introduction of this method is convenient also when
$d=1$. From~\eqref{eq:59R} we have that the computational cost
$\mathcal{T} (N_f, \kappa)$ for $\O (T/\dt)=\O (N_f)$ time steps of
the multigrid method applied with the (fine) space mesh
$\mathcal{G}^f$ and the ratio $\kappa$ in $d=1$ space dimension
behaves like
\begin{displaymath}
  \mathcal{T}(N_f, \kappa)
  =
  \O(1) \left(
    N_f + \dfrac{N_f}{\kappa} \ln \left( \dfrac{N_f}{\kappa} \right)
  \right) \, N_f \,.
\end{displaymath}
To have a comparable estimate of the error in the numerical
integration, set $N_f = \O(1/\df)$, assume $\kappa < N_f$ and from
Theorem~\ref{thm:errormult} and Corollary~\ref{thm:1} obtain the
qualitative estimate
\begin{displaymath}
  \mathcal{E} (N_f, \kappa)
  =
  \O(1)
  \left( \frac{1}{\sqrt{N_f}} + \frac{(\kappa^2-1)}{N_f}\right) \,.
\end{displaymath}
Thanks to the multigrid method, increasing the number of cells in the
mesh by a factor $r>1$ may allow to reduce both the computational cost
and the error. Indeed, it is sufficient to solve the system of
inequalities
\begin{displaymath}
  \left\{
    \begin{array}{rcl}
      \mathcal{T} (r \, N_f, \kappa)
      & \leq
      & \mathcal{T} (N_f, 1)
      \\
      \mathcal{E} (r\, N_f, \kappa)
      & \leq
      & \mathcal{E} (N_f, 1)
    \end{array}
  \right.
\end{displaymath}
where $\mathcal{T} (N_f, 1)$ and $\mathcal{E} (N_f, 1)$ are the cost
and the error without using the multigrid method ($\kappa=1$).
Straightforward computations show that, for $\kappa > r^2 >1$, the
above system is equivalent to
\begin{equation}
  \label{eq:6}
  \sqrt{N_f}
  \geq
  \dfrac{\kappa^2-1}{\sqrt{r} (\sqrt{r}-1)}
  \qquad \mbox{ and }\qquad
  \ln N_f
  \geq
  \dfrac{r^2 + \frac{r^2}{\kappa} \ln (r/\kappa) - 1}{1-\frac{r^2}{\kappa}}
\end{equation}
ensuring that for sufficiently large $N_f$ the proposed multigrid
method can effectively reduce both the computational time and the
numerical error.

Remark that the specific situation in Table~\ref{tab:2} corresponds to
$r=2$ and $\kappa= 5$, so that $\kappa > r^2$ is met, and shows that
the multigrid method reduces both the computational cost (by $9.4\%$)
and the error (by $52\%$), already with a number of points $N_f$ much
lower than the analytical bound estimated by~\eqref{eq:6}.

\section{Numerical Tests}
\label{sec:numer-integr}

In the numerical experiments below, we choose for simplicity the same
number $N^f$ of cells in each coordinate direction. It is of use to
restrict $\kappa$ to be a divisor of $N^f$. Indeed, as a consequence,
a function $\rho$ interpolated on $\mathcal{G}^f$ yields a vector in
$\reali^{(N^f)^d}$, while when interpolated on $\mathcal{G}^\eta$, it
gives a vector in $\reali^{(N^f/\kappa)^d}$. Moreover, the grid
$\mathcal{G}^\eta$ naturally respects the numerical boundary
established by $\mathcal{G}^f$.

Since in each numerical example the flux is in the multiplicative form
\eqref{eq:multflux}, we apply the modified Lax-Friedrichs numerical
flux~\eqref{eq:32} with time step
$\dt = \frac{\df}{2 \alpha \norma{v}_{\L\infty (\reali_+ \times
    \reali^d \times \reali^h; \reali^{m \times d})}}$.  The viscosity
coefficient $\alpha$ and
$ \norma{v}_{\L\infty (\reali_+ \times \reali^d \times \reali^h;
  \reali^{m \times d})}$ are specified in each example.

\subsection{A Smooth $1d$ Case}
\label{sec:example-1d-case-smooth}

We start with a particular case of~\eqref{eq:1} based on the
Lighthill - Whitham~\cite{LighthillWhitham} and
Richards~\cite{Richards} (LWR) model with a speed law which is a
nonlocal function of the density, see for instance~\cite{MR3447130}:
\begin{equation}
  \label{eq:2}
  \!\!\left\{
    \begin{array}{@{}l@{}}
      \partial_t \rho + \partial_x \left( \rho \, v (\eta*\rho) \right) = 0
      \\
      \rho(0,x) = \tfrac{1}{4} \bigl[(\sin(2\pi x)+1)\,\caratt{[-1/4,7/4]}(x)
      \\
      \qquad\qquad\quad+ (\sin(\pi x)+1)\,\caratt{[-1/2,3/2]}(x)\bigr]
    \end{array}
  \right.
  \mbox{ where }
  \begin{array}{rcl}
    v (w)
    & =
    & 1 - w
    \\
    \eta (x)
    & =
    & \frac{35}{32} (1 - x^2)^3 \, \caratt{[-1, 1]} (x) \,.
  \end{array}
\end{equation}
This model fits into~\eqref{eq:1} with $d = 1$ and $m = 1$. In view of
Remark~\ref{rem:compact}, conditions~\ref{item:1}, \ref{item:2}
and~\ref{item:3} are satisfied. We choose the numerical domain
$[-0.5,3]$ and the time interval $[0,1]$ with a time step size
$\dt = \df/2$ since $\alpha=1$ and
$\norma{v}_{\L\infty (\reali_+ \times \reali^d \times \reali^h;
  \reali^{m \times d})} = 1$.  As a reference solution, we
integrate~\eqref{eq:2} with a uniform mesh consisting of
$N^f=100800$ cells, i.e., of size $\df \approx 3.472 \times 10^{-5}$.
\begin{figure}[!h]
  \centering
  \includegraphics[width=0.4\linewidth, trim=20 20 20 20]{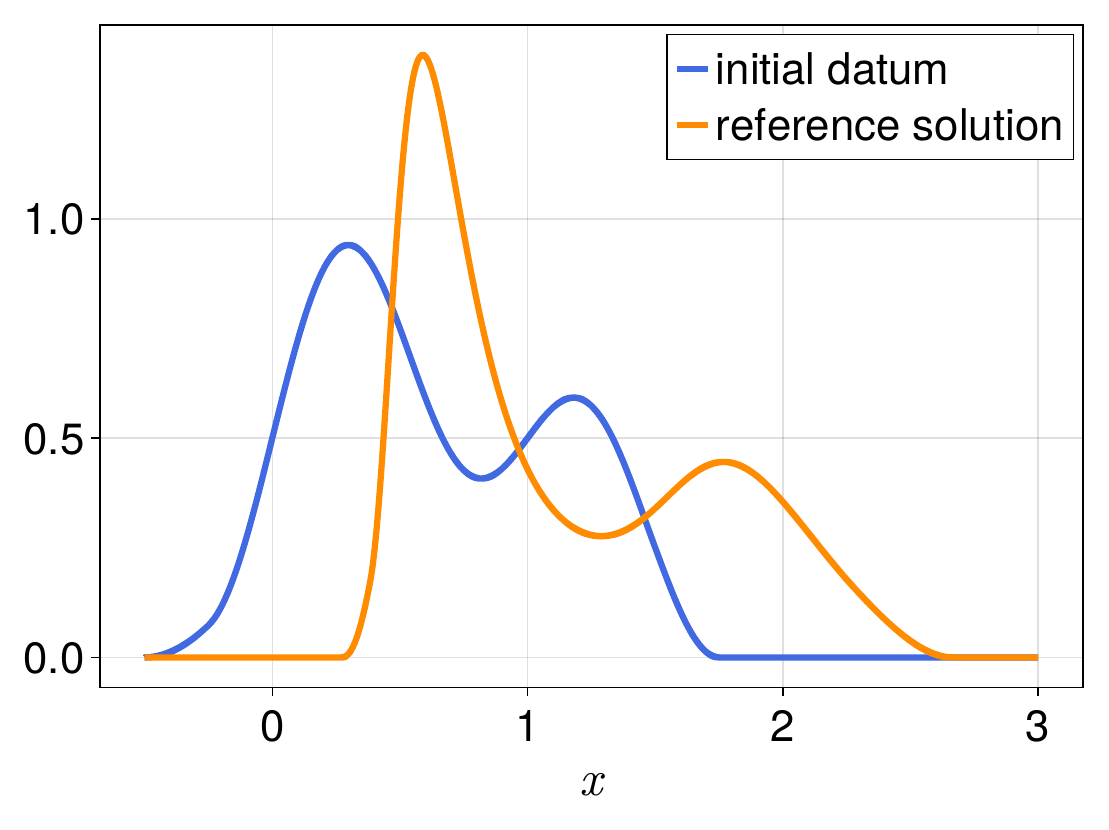}%
  \caption{Initial datum (blue) and reference solution (orange)
    of~\eqref{eq:2} at time $T=1$.}
  \label{fig:2}
\end{figure}
The initial datum and the reference solution are displayed in
Figure~\ref{fig:2}.

\begin{figure}[!h]
  \centering
  \includegraphics[width=0.5\linewidth]{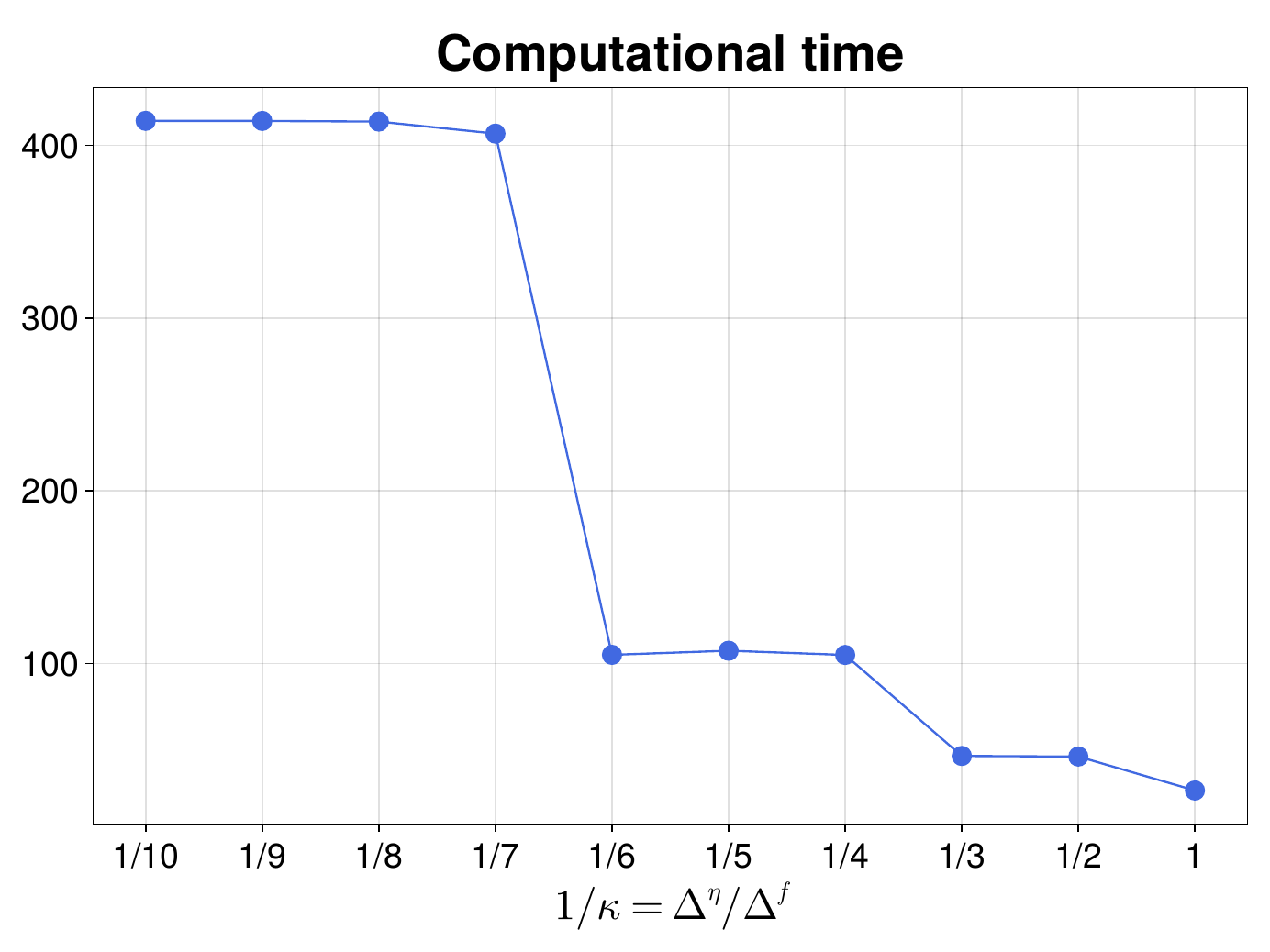}%
  \includegraphics[width=0.5\linewidth]{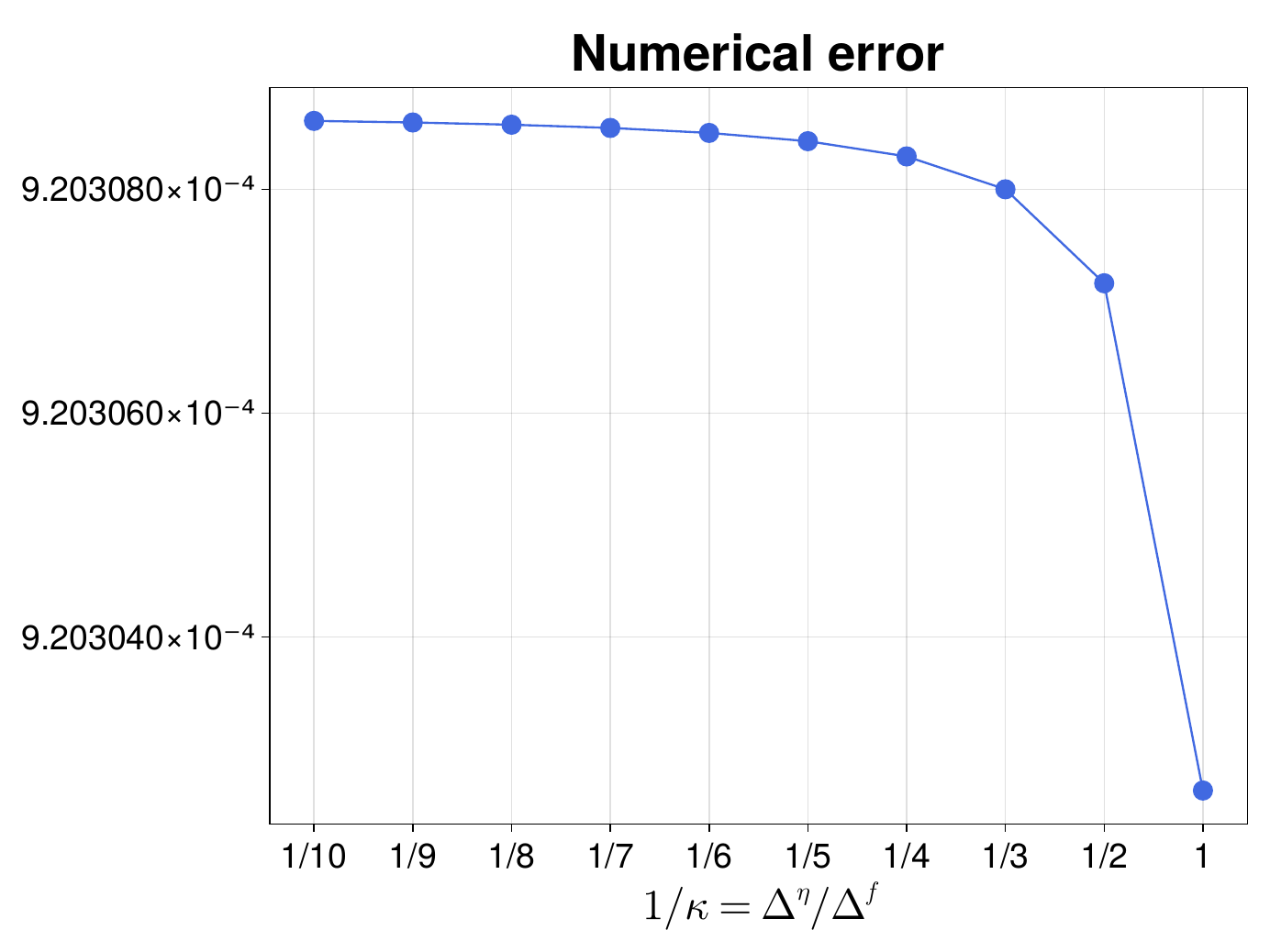}%
  \caption{Graphs related to the integration of~\eqref{eq:2} with
    meshes as in~\eqref{eq:3}. Left, the median computational time
    measured in seconds as a function of $1/\kappa = \deta /
    \df$. Right, the numerical error computed as the $\L1$ distance
    from the reference solution as a function of $1/\kappa$. Remark that
    this error is essentially constant, since the relative distance
    between the highest and lowest errors is
    $\approx -6.5 \times 10^{-4}\%$.}\label{fig:1}
\end{figure}

It is intuitive that the case $\deta < \df$ may increase the
computational time without any benefit to the precision.  To show this
and thereby justify why we do not elaborate on this case further, we
compute the solution to~\eqref{eq:2} with $N^f=12600$ intervals, i.e.,
\begin{equation}
  \label{eq:3}
  \df \approx 2.778 \times 10^{-4}
  \quad \mbox{ and } \quad
  \deta = \frac{\df}{\kappa}
  \quad \mbox{ with } \quad
  \frac1\kappa \in
  \left\{
    \dfrac{1}{10}, \dfrac{1}{9}, \dfrac{1}{8},
    \dfrac{1}{7}, \dfrac{1}{6}, \dfrac{1}{5}, \dfrac{1}{4}, \dfrac{1}{3},
    \dfrac{1}{2}, 1
  \right\} \,.
\end{equation}
In each of these cases we repeat the numerical integration 100
times. Then, we plot the median computational time and the
$\L1$ numerical error (with respect to the reference solution) against
the value of $\kappa$, see Figure~\ref{fig:1}.
As expected, having a finer mesh in the computation of the convolution
requires more computational time without improving the
quality of the result. Therefore, in what follows, we restrict our
attention to comparing cases with $\kappa > 1$ to the standard case
$\kappa = 1$.

\begin{figure}[!h]
  \centering
  \includegraphics[width=0.5\linewidth]{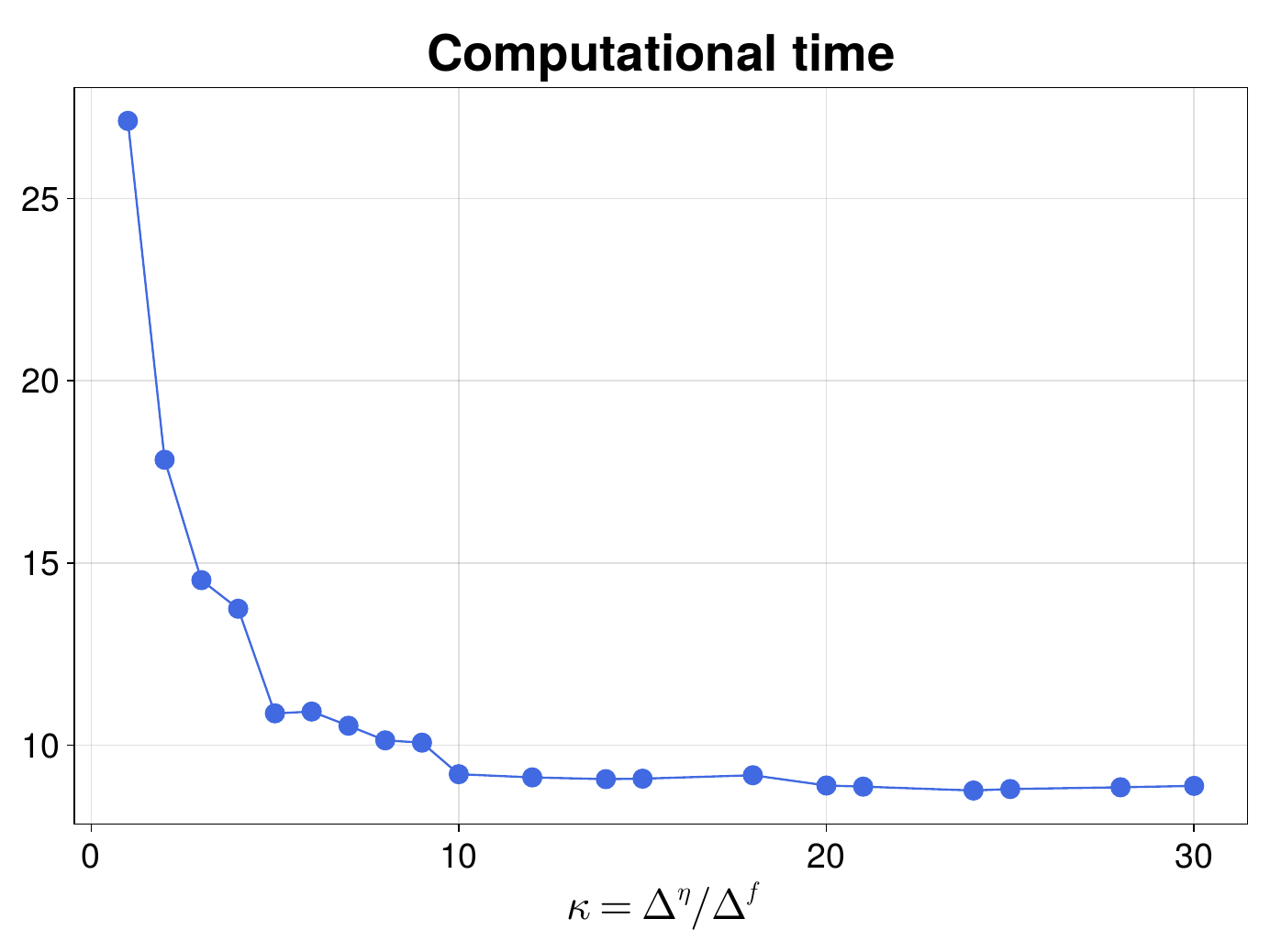}%
  \includegraphics[width=0.5\linewidth]{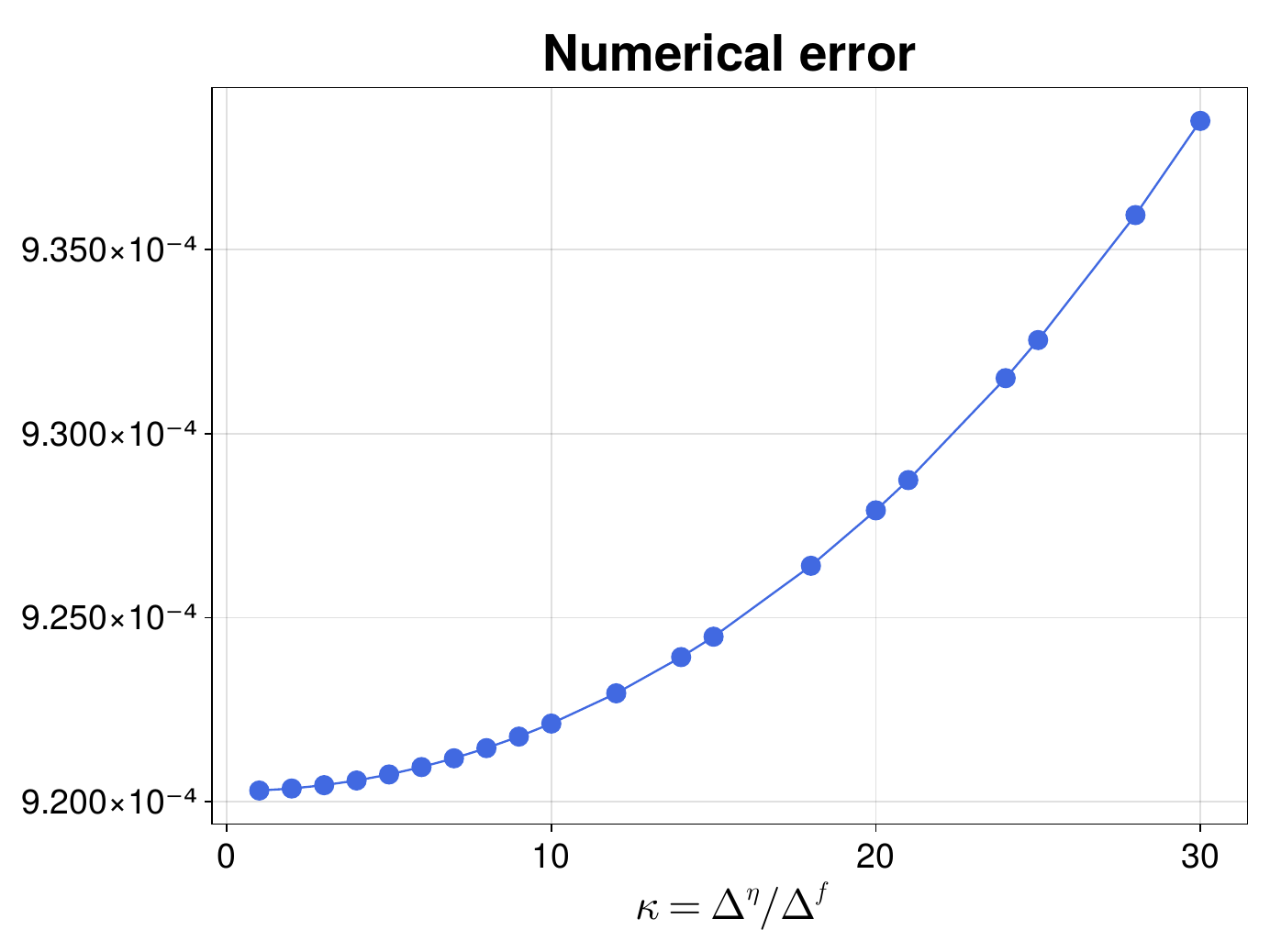}%
  \caption{Graphs related to the integration of~\eqref{eq:2} with
    meshes as in~\eqref{eq:4}. Left, the median computational time
    measured in seconds as a function of $\kappa$. Right, the
    $\L1$ error as a function of $\kappa$. Remark that in the error, the
    relative distance between the highest and lowest values is
    $\approx 2\%$ for $\kappa \in [1,30]$ and $\approx 0.2\%$ for
    $\kappa \in [1, 10]$.}\label{fig:3}
\end{figure}

To evaluate the effectiveness of passing to a coarser mesh in the
convolution integrals, i.e.~setting $\deta > \df$, we
integrate~\eqref{eq:2} with a mesh consisting of $N^f=12600$ cells so that
\begin{equation}
  \label{eq:4}
  \df \approx 2.778 \times 10^{-4}
  \quad \mbox{ and } \quad
  \deta = \kappa \, \df
  \quad \mbox{ with } \;
  \kappa \in \left\{
    \begin{gathered}
      1, 2, 3, 4, 5, 6, 7, 8, 9, 10, 12, 14,\\
      15, 18, 20, 21, 24, 25, 28, 30
    \end{gathered}
  \right\}
  \!.
\end{equation}
Note that we only consider factors $\kappa$ for which $N^f/\kappa$ is an
integer. For each $\kappa$ in~\eqref{eq:4}, we record the median
computational time of 200 samples and the $\L1$ error in Figure~\ref{fig:3}.
The result shows that as a function of the ratio $\kappa = \deta/\df$, the
computational time $\mathcal{T}$ decreases and the numerical error
$\mathcal{E}$ increases. As soon as suitable unit costs $\tau$ for
computational time and $\epsilon$ for numerical error are chosen,
a possible selection criterion is to balance the weighted quantities,
$\tau\,\mathcal{T}(\kappa)=\epsilon\,\mathcal{E}(\kappa)$.
If continuous interpolants of the measured data admit such
a balancing point, a nearby admissible integer factor can
be selected, subject to $N^f/\kappa\in\naturali$.

Without resorting to any arbitrary choice, we show that adopting
values of $\kappa$ strictly greater than $1$ does indeed result in
reducing the computational time. Figure~\ref{fig:3} indicates that
choosing $\kappa$ greater than, say, $10$ is apparently not
convenient, since the computational time does not significantly
decrease any further, while the error keeps increasing.  Thus, here
and in what follows, we restrict our considerations to factors
$\kappa \leq 10$.

Some specific values from Figure~\ref{fig:3} are listed in
Table~\ref{tab:1} to quantify the relative changes for these values of
$\kappa$.
\begin{table}[!h]
  \centering \small \renewcommand{\arraystretch}{1.0}
  \begin{tabular}{c|c|c|c|c|c}
    & $\kappa=1$
    & $\kappa=2$
    & $\kappa=3$
    & $\kappa=4$
    & $\kappa=5$
    \\[2pt] \hline &&&&&\\[-4pt]
    $\mathcal{T} (\kappa)$
    & $27.1292$
    & $17.8328$
    & $14.5311$
    & $13.7458$
    & $10.8761$
    \\[4pt]
    $\frac{\mathcal{T} (\kappa) - \mathcal{T} (1)}{\mathcal{T} (1)}$
    &
    & $-0.342671$
    & $-0.464373$
    & $-0.493320$
    & $-0.599098$
    \\[4pt] \hline &&&&&\\[-4pt]
    $\mathcal{E} (\kappa)$
    & $9.20302 {\times} 10^{-4}$
    & $9.20357 {\times} 10^{-4}$
    & $9.20448 {\times} 10^{-4}$
    & $9.20575 {\times} 10^{-4}$
    & $9.20739 {\times} 10^{-4}$
    \\[4pt]
    $\frac{\mathcal{E} (\kappa) - \mathcal{E} (1)}{\mathcal{E} (1)}$
    &
    & $5.91721{\times}10^{-5}$
    & $1.57787{\times}10^{-4}$
    & $2.96088{\times}10^{-4}$
    & $4.74094{\times}10^{-4}$
  \end{tabular}
  \caption{Choices of $\kappa$ greater than $1$ allow to significantly
    reduce the computational time (in seconds) while keeping
   a numerical error of similar magnitude.}
  \label{tab:1}
\end{table}
As illustrated, a substantial reduction in computational time
(approximately, from $34\%$ to $60\%$) is achieved at the cost of an
essentially negligible relative increase ($\approx 10^{-2}\%$) in the
numerical error.

Exploiting different choices of the mesh sizes $\df$ and $\deta$ can
also lead to significantly reduce the error while keeping the same
computational time, or even reducing it. To this aim, we consider the
runtime $\mathcal{T}$ and the $\L1$ error $\mathcal{E}$ as functions
of both $\kappa$ and $\df$. As Table~\ref{tab:2} shows, a careful
choice of $\df$ and $\kappa$ allows to reduce by $52\%$ the numerical
error and, at the same time, to slightly reduce the computational time
by $9\%$. This choice consists in passing from $N^f=5040$ cells with
$\kappa=1$ to $N^f=10080$ cells with $\kappa=5$.
\begin{table}[!h]
  \centering \renewcommand{\arraystretch}{1.2}
  \begin{tabular}{@{}c|c|c|c@{}}
    & $\kappa = 1$
    & $\kappa = 5$
    & Relative
    \\
    & $\df = 6.9444{\times}10^{-4}$
    & $\df = 3.4722{\times}10^{-4}$
    & Variation
    \\ \hline
    $\mathcal{T} (\kappa,\df)$
    & $10.220$
    & $9.2593$
    & $-9.3972 \%$
    \\ \hline
    $\mathcal{E} (\kappa,\df)$
    & $2.4788\times 10^{-3}$
    & $1.1814\times 10^{-3}$
    & $-52.340 \%$
  \end{tabular}
  \caption{Suitably selecting the values of $\kappa$ and $\df$ allows
    substantial improvements. Here, as shown in the third column, both the
    computational time and the error are reduced using a finer mesh
    but with $\kappa=5$.}
  \label{tab:2}
\end{table}

\subsection{Computational Cost for Each Step}
\label{sec:example-times}

We evaluate the runtimes of each step in the multigrid method using
example~\eqref{eq:2}. To obtain an accurate measurement we perform
20000 times only one time step and then refer to the median of these
times as a function of the ratio $\kappa$.

Among the four steps described in Section~\ref{sec:multigrid-method},
the computationally heaviest one is clearly the approximation of the
convolution terms by~\eqref{eq:9}, i.e., \ref{item:12}. We implement
this by means of FFT built-in methods.\footnote{More precisely, we use
  the function FFTW.rfft() in \textit{Julia}.}  As described
in~\cite[Section~2.3]{fftw3_manual} these methods are more efficient
for vector sizes that can be factorized into small prime numbers. In
this case, the FFT methods are usually based on the Cooley-Tukey
approach~\cite{CT65}. Thus, within our framework using Dirichlet
boundary conditions, we consider the following two approaches. In the
\textit{straightforward} approach, the density vector and the
convolution kernels are kept as short as possible\footnote{Unlike in
  the case of periodic boundary conditions, this length does not
  coincide with $N^f$. To avoid circular convolutions, the vector $\rho$
  is padded with $n_\eta{-}1$ zeros, where $n_\eta$ is the length of the
  unpadded kernel vector $\eta$. The latter is padded to the same size.}.
Alternatively, in the \emph{power-of-$2$} approach, these vectors are
padded with zeros until their lengths reach the next power of two.

\begin{figure}[!h]
  \centering
  \includegraphics[width=0.5\linewidth]{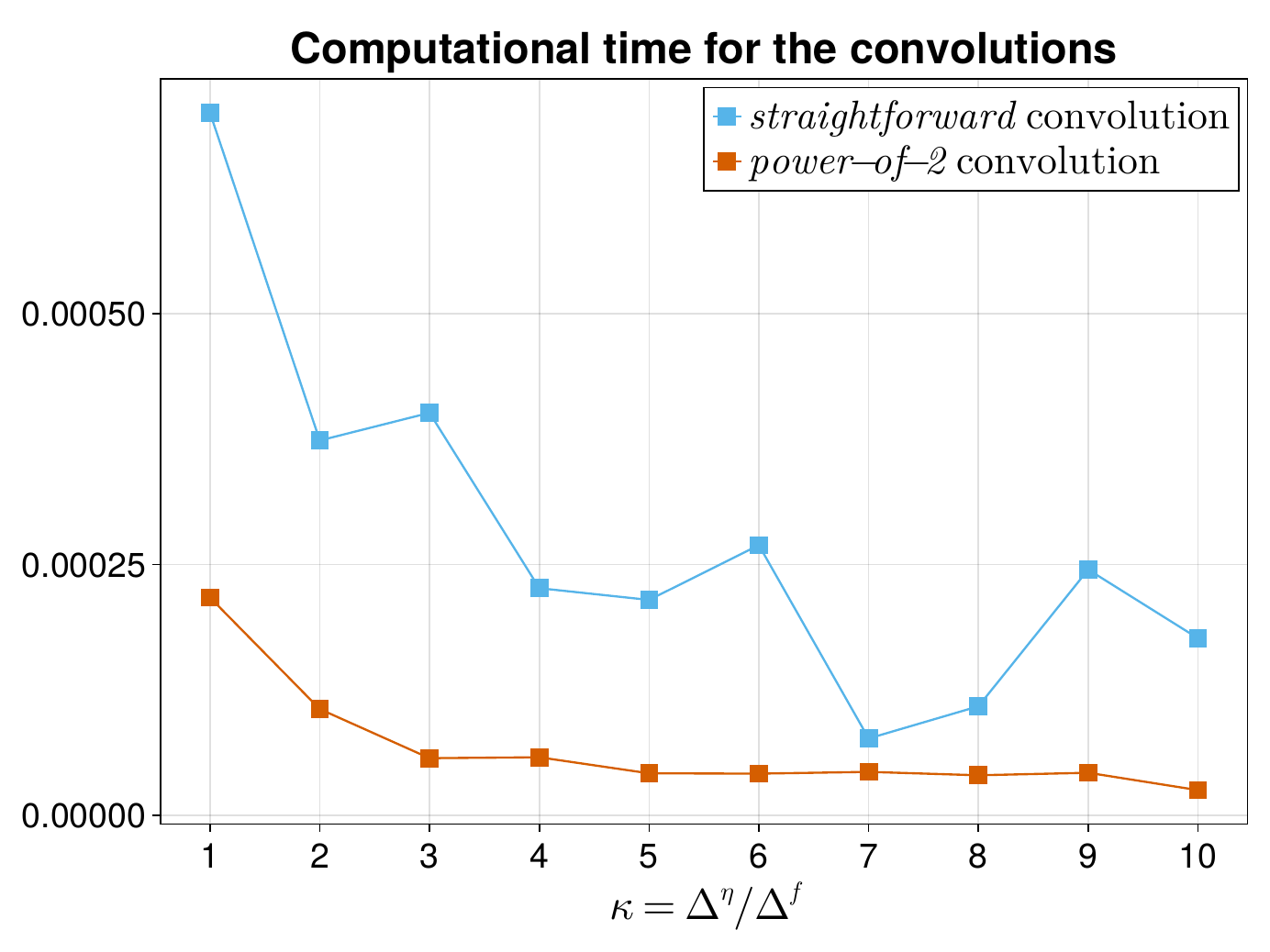}%
  \includegraphics[width=0.5\linewidth]{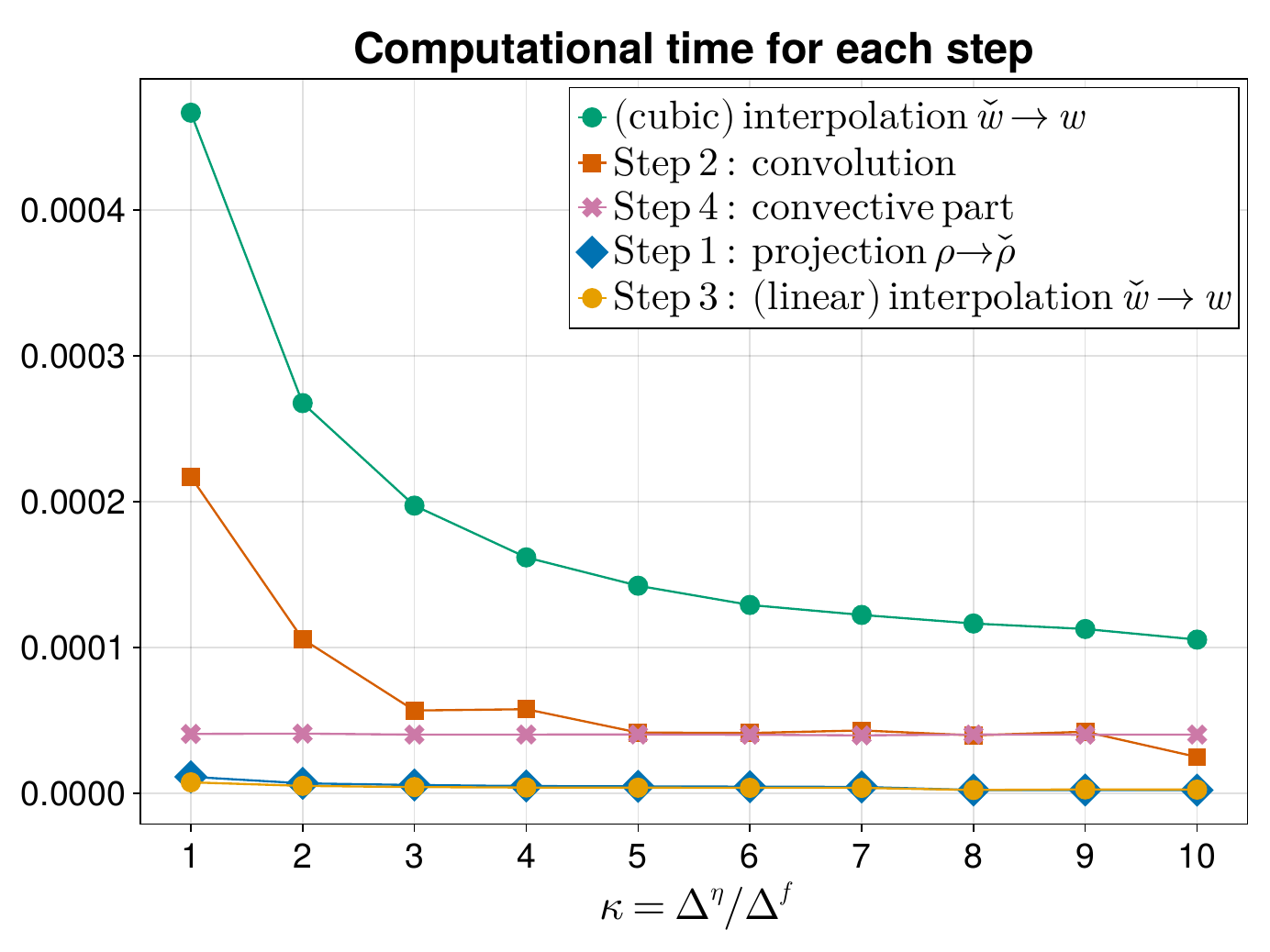}%
  \caption{Computational time as a function of $\kappa$ for the
    different steps of the multigrid method. Left, comparison of two
    approaches to compute the convolutions. Right, each of the steps
    in the multigrid method and, additionally, a cubic interpolation
    of $\widecheck w$.}\label{fig:4}
\end{figure}

As Figure~\ref{fig:4} shows, in the \emph{power-of-$2$} case, as it is
to be expected, we obtain runtimes (orange squares in
Figure~\ref{fig:4}) that decrease as $\kappa$ increases, coherently
with the grid $\mathcal{G}^\eta$ getting coarser. The
\textit{straightforward} approach (light-blue squares in
Figure~\ref{fig:4}) does not exhibit any monotonicity. Indeed, the
resulting runtimes depend on the prime factorization of the length of
the padded $\rho$ vectors. For instance, for $\kappa=2$, the padded
$\rho_{\kappa=2}$ has \mbox{$9899=19 \cdot 521$} entries, whereas for
$\kappa=3$ $\rho_{\kappa=3}$ counts $6599$ entries. Thus, even if
$\rho_{\kappa=3}$ is shorter than $\rho_{\kappa=2}$, the discrete
convolution requires more time in case $\kappa=3$ than in case
$\kappa=2$. We stress that in our test case, the
\textit{straightforward} approach takes longer than the
\emph{power-of-$2$} approach for each $\kappa$. Thus, in the sequel we
continue to use the \emph{power-of-$2$} approach, as in the first example.

Next, we address the remaining steps of the multigrid method. As shown
in Figure~\ref{fig:4}, right, the two interpolations in~\ref{item:11}
($\rho \to \widecheck\rho$ from $\mathcal{G}^f$ to $\mathcal{G}^\eta$,
(blue diamond)) and~\ref{item:13} ($\widecheck w \to w $ from
$\mathcal{G}^\eta$ to $\mathcal{G}^f$, (yellow circles)) are rather
fast. Indeed, their computational cost is negligible compared to that
for the convolution in~\ref{item:12} (orange squares).

For completeness, as a possible alternative to~\ref{item:13} cubic
interpolations might be considered. However, as Figure~\ref{fig:4}
(green circles in the right plot) shows, they are computationally more
expensive than the linear ones. In particular, for $\kappa \geq 2$,
the combined computational time for the cubic interpolation and the
convolution exceeds the time required for the convolution with
$\kappa=1$. Thus, cubic interpolation provides no advantage in
reducing the overall computational time. We therefore restrict to
linear interpolation.

Concerning~\ref{item:14}, i.e., the convective step, the grid change
has no effect, since it is performed exclusively on $\mathcal{G}^f$,
see Figure~\ref{fig:4} (pink crosses). Coherently, the overall runtime
as a function of $\kappa$ decays rapidly for small values of $\kappa$
but then gradually levels off, see Figure~\ref{fig:3}, left, since the
cost of~\ref{item:14} gets relevant and is independent of $\kappa$.

\subsection{A Nonsmooth $1d$ Case}
\label{sec:example-1d-case-non-smooth}

\begin{figure}[!h]
  \centering
  \includegraphics[width=0.4\linewidth, trim=20 20 20
  20]{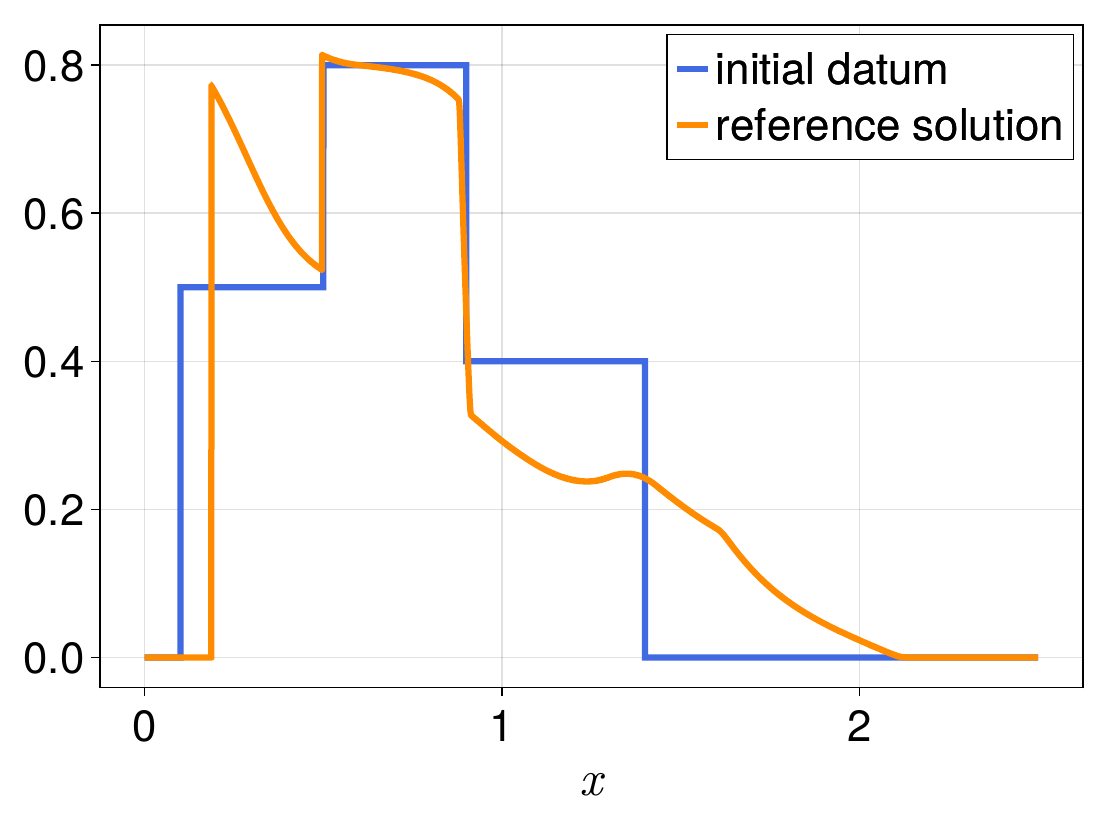}%
  \caption{Initial datum (blue) and reference solution (orange)
    of~\eqref{eq:example-1d-2} for $x \in[0,2.5]$.}
  \label{fig:init2}
\end{figure}

\begin{figure}[!h]
  \centering
  \includegraphics[width=0.5\linewidth]{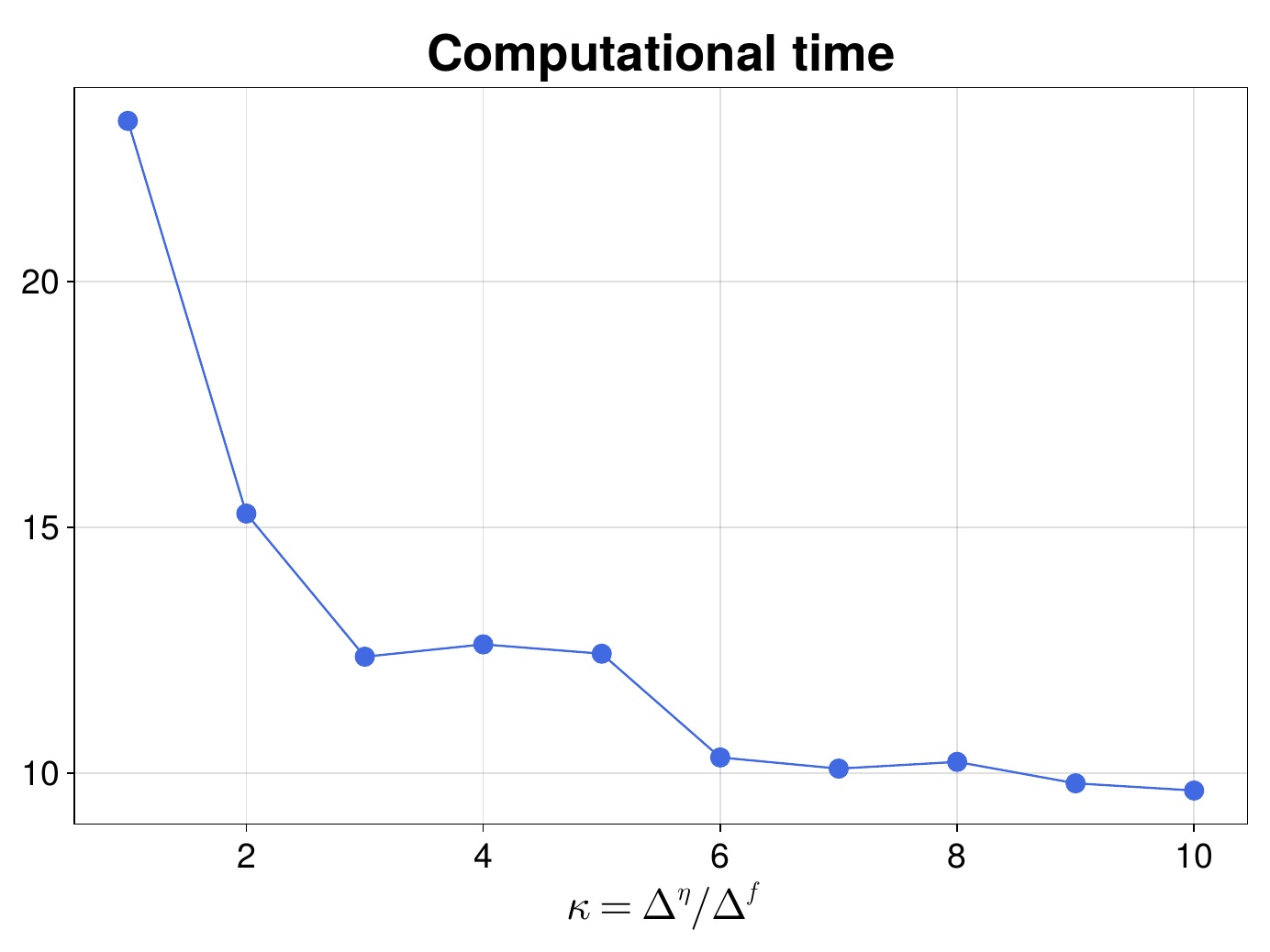}%
  \includegraphics[width=0.5\linewidth]{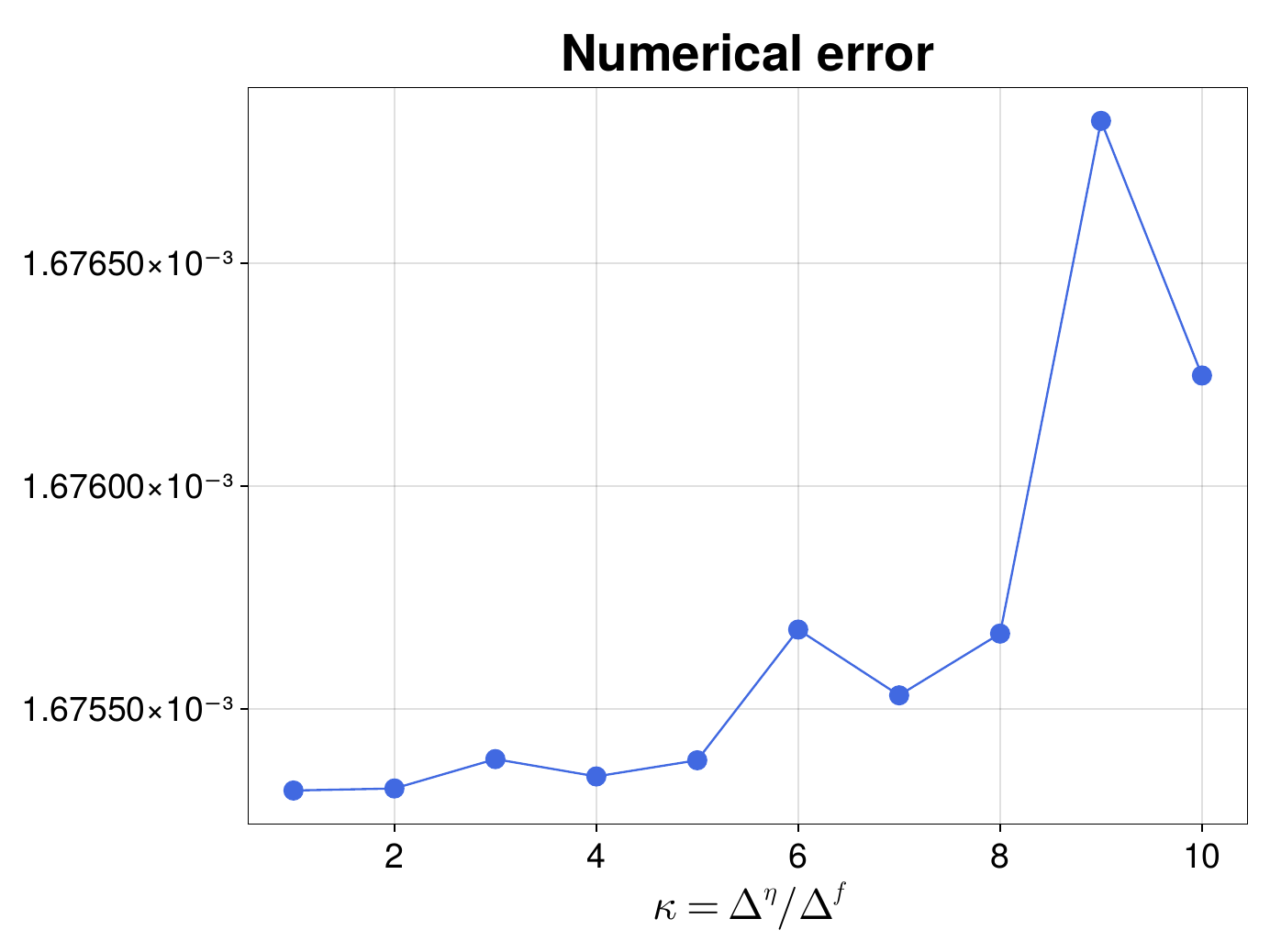}%
  \caption{Graphs related to the integration
    of~\eqref{eq:example-1d-2} with meshes as in~\eqref{eq:4-2}. Left,
    the median computational time measured in seconds, and right, the
    numerical error, both as a function of $\kappa$.  Remark that from
    $\kappa=1$ to $\kappa=9$ the runtime decreases by $\approx 58 \%$,
    while the maximal error increase is
    $\approx 9 \cdot 10^{-2} \%$.}\label{fig:example-1d-2}
\end{figure}

We now present an example where the flux function is quadratic in
$\rho$ and, with the data considered, the solution displays
discontinuities. We consider the sedimentation model~\cite{MR2772627}:
\begin{equation}
  \label{eq:example-1d-2}
  \!\!\left\{
    \begin{array}{@{}l@{}}
      \partial_t \rho +
      \partial_x \left( \rho \, (1- \rho) \, v (\eta*\rho) \right) = 0
      \\
      \rho(0,x) = \left\{
      \begin{array}{@{}ll@{}}
        0.5,
        & x \in [0.1, 0.5\mathclose[,
        \\
        0.8,
        & x \in [0.5, 0.9\mathclose[,
        \\
        0.4,
        & x \in [0.9, 1.4\mathclose[,
        \\
        0,
        & \mbox{otherwise}
      \end{array}\right.
    \end{array}
  \right.
  \mbox{ where }
  \begin{array}{rcl}
    v (w)
    & =
    & (1 - w)^4
    \\
    \eta (x)
    & =
    & \frac{3}{8 r} \mleft(1 - \mleft( \frac{x}{2r} \mright)^2\mright)^3 \, \caratt{[-2, 2]} (\frac{x}{r})
    \\
    r
    & =
    & 0.2.
  \end{array}
\end{equation}
Again, this model fits into~\eqref{eq:1} with $d=1$ and $m=1$ and the
conditions~\ref{item:1}, thanks to Remark~\ref{rem:compact},
\ref{item:2} and~\ref{item:3} are fulfilled. The numerical domain is
$[-0.5, 4]$, whereas the time interval is $[0,1]$. Again, $\alpha=1$
and
$\norma{v}_{\L\infty (\reali_+ \times \reali^d \times \reali^h;
  \reali^{m \times d})} = 1$, i.e. $\dt = \df/2$. As in
Section~\ref{sec:example-1d-case-smooth}, the reference solution is
computed on a mesh with $N^f=100800$, while the solutions for
different values of $\kappa$ are computed on a mesh with $N^f=12600$:
\begin{equation}
  \label{eq:4-2}
  \df \approx 3.571 \times 10^{-4}
  \quad \mbox{ and } \quad
  \deta = \kappa \, \df
  \quad \mbox{ with } \quad
  \kappa \in
  \left\{
    1, 2, 3, 4, 5, 6, 7, 8, 9, 10
  \right\}.
\end{equation}
The initial data and the reference solution are shown in
Figure~\ref{fig:init2}, whereas the computational time, as median of
200 samples, and the numerical error depending on the coarsening
factor $\kappa$ are presented in Figure~\ref{fig:example-1d-2}.

The computational time essentially decreases as a function of
$\kappa$, see Figure~\ref{fig:example-1d-2}, left, ensuring the
effectiveness of the multigrid method. Differently from what happened
in the previous example, the numerical error is not monotonically
increasing with $\kappa$, see in particular the cases
$\kappa \in \{3,6,9\}$ in Figure~\ref{fig:example-1d-2}, right.
A careful examination of the grid change explains this fact. Indeed,
the solution displays a discontinuity at $x=0.5$ and a very high
(negative) gradient at $x=0.9$, see Figure~\ref{fig:init2}. In the
numerical domain $[-0.5,4]$, the choice $\df = 4.5/12600$ puts both
these points exactly at cell interfaces for the grid
$\mathcal{G}^f$. Remarkably, both these points are at cell interfaces
also for the grid $\mathcal{G}^\eta$ in the cases
$\kappa \in \{1,2,4,5,7,8,10\}$, but not when $\kappa \in
\{3,6,9\}$. Clearly, this results in a worse approximation of the
convolution integrals on $\mathcal{G}^\eta$ when
$\kappa \in \{3,6,9\}$.

This may explain the lack of monotonicity in
Figure~\ref{fig:example-1d-2}, right. However, from a quantitative
point of view, the multigrid method appears quite efficient for all
values of $\kappa$. Indeed, while increasing $\kappa$ the runtime
decreases by $\approx 58 \%$ and the error increases only marginally,
that is, by at most $9 \cdot 10^{-2} \%$. This suggests that passing
to a coarser grid to compute the convolution integrals is convenient
also when shocks --- not necessarily stationary -- appear in the
solution. It is reasonable to expect that an entirely analogous remark
applies to numerical integrations of~\eqref{eq:1} with a nonsmooth
kernel $\eta$.

\subsection{A $2d$ Case: Crowd Dynamics}
\label{sec:example-2d-case-crowd}

\begin{figure}[ht]
  \centering
  \includegraphics[width=0.333\linewidth,trim=20 20 20 20]{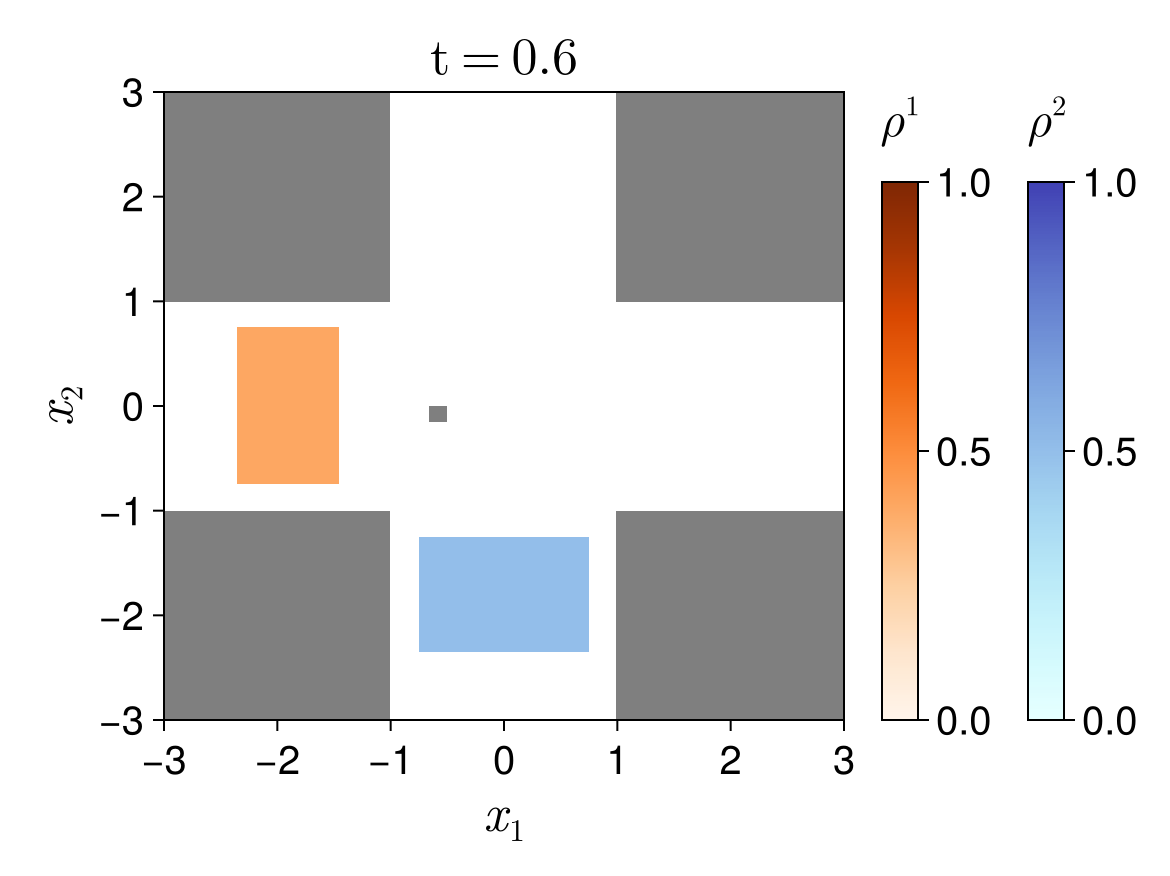}%
  \includegraphics[width=0.333\linewidth,trim=20 20 20 20]{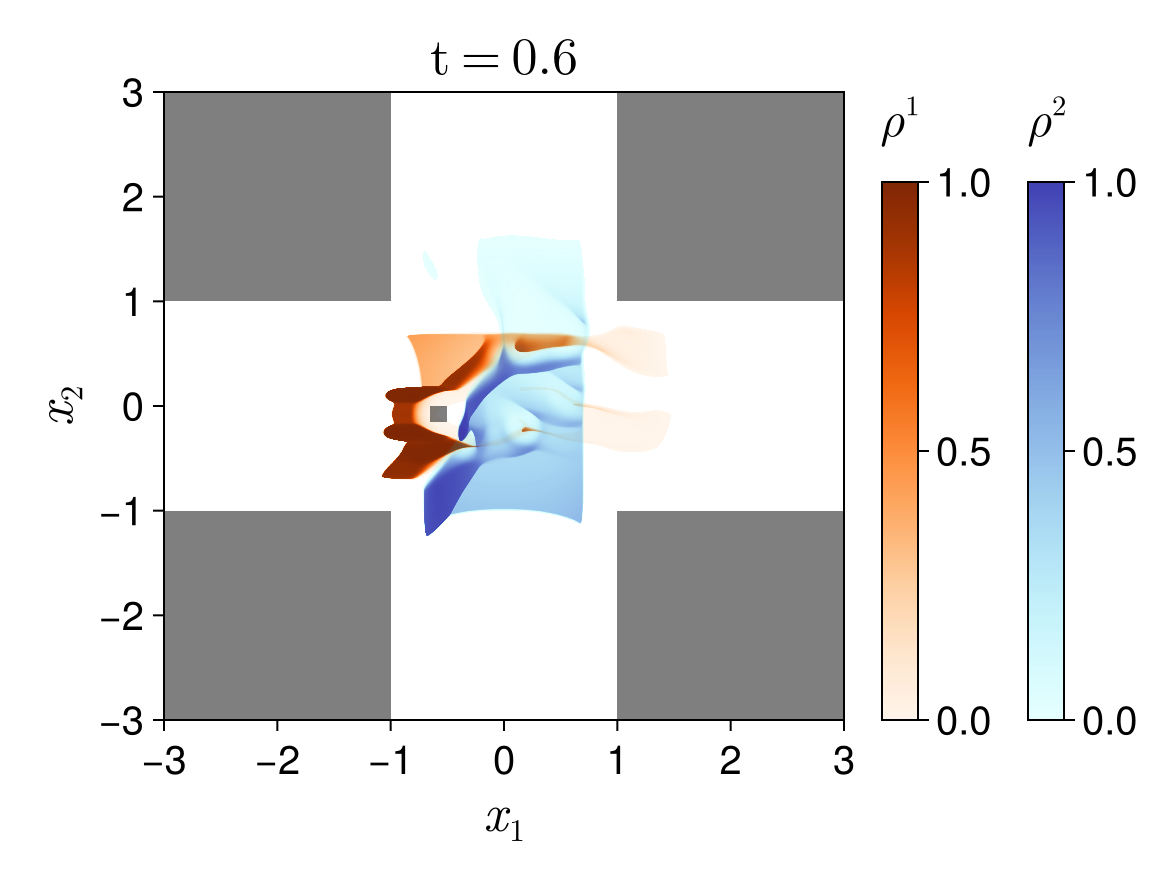}%
  \includegraphics[width=0.333\linewidth,trim=20 20 20 20]{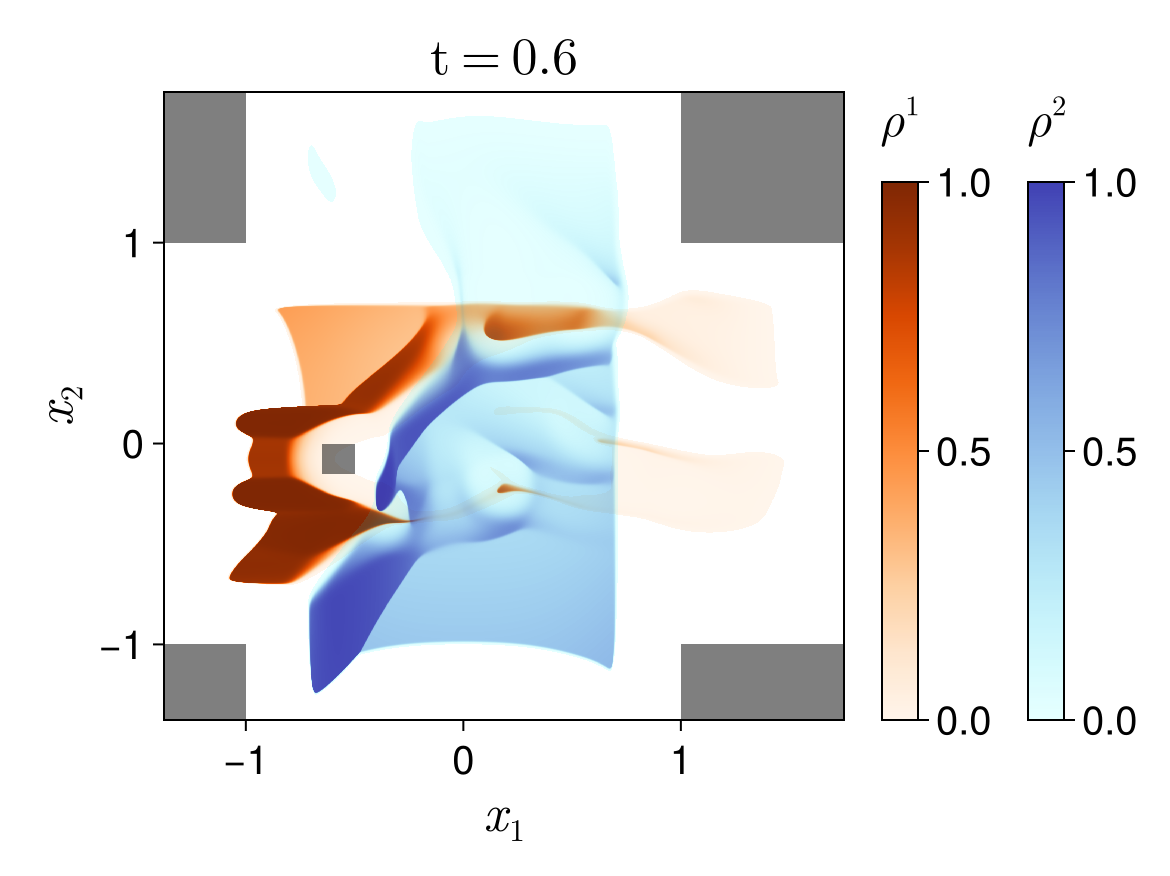}%
  \caption{Initial datum (left), reference solution at $t=0.6$
    (middle), and a zoomed-in view of the reference solution
    (right). The gray regions indicate the points outside the physical
    domain where the prescribed density is $R_c = 3$.}
  \label{fig:corridor}
\end{figure}

We consider the dynamics of two pedestrian populations, denoted by
$\rho^1$ and $\rho^2$, a situation often considered in the literature,
see for instance~\cite{ACG15, beckers2026, BGIV20,
  goatin2025pedestrians, GR24, CGL12}. Here, we specifically adopt the
setting in~\cite[\S~5.2]{beckers2026}, namely
\begin{gather}
  \label{eq:pedmodel}
  \begin{cases*}
    \partial_t \rho^1
    +
    \div \Bigl[ \rho^1 \, c_{\max} \; (1-\rho^1)  \mleft( V^1(x) - \beta \frac{  \nabla \tilde \eta * (\rho^2 + \rho^3) }{\sqrt{1+ ||\nabla \tilde \eta * (\rho^2 + \rho^3) ||^2}} \mright) \Bigr] = 0,
    \\
    \partial_t \rho^2
    +
    \div \Bigl[ \rho^2 \, c_{\max} \; (1-\rho^2) \mleft( V^2(x) - \beta \frac{  \nabla \tilde \eta * (\rho^1 + \rho^3) }{\sqrt{1+ ||\nabla \tilde \eta * (\rho^1 + \rho^3) ||^2}} \mright) \Bigr] = 0,
    \\
    \rho^1(0,x) = 0.4 \, \caratt{]-2.35,-1.45[\times ]-0.75,0.75[}(x),
    \\
    \rho^2(0,x) = 0.5 \, \caratt{]-0.75,0.75[\times ]-2.35,-1.25[}(x),
  \end{cases*}
  \\
  \label{eq:31}
  \beta = 0.7, \qquad
  c_{\max}=4.5 ,\qquad
  \tilde{\eta}(x) = \frac{315}{128 \pi \ell^{18}} (\ell^4 - ||x||_2^4)^4 \caratt{[0,\ell]} ( \left\lVert x \right\rVert _2 ) \text{ with } \ell=0.2.
\end{gather}
Refer to~\cite[\S~5.2]{beckers2026} to verify
that~\eqref{eq:pedmodel}-\eqref{eq:31} fits into~\eqref{eq:1}. In view
of Remark~\ref{rem:compact}, \ref{item:1} is satisfied, as well
as~\ref{item:2} and~\ref{item:3}. As in~\cite{beckers2026, BGIV20,
  GR24}, $\rho^3 = R_c \caratt{\reali^2 \setminus \Omega}$ is a
(fictitious) additional stationary density, with $R_c>0$ sufficiently
large, that allows the dynamics to take place in a given (analytical) domain
$\Omega \subset \reali^2$, as soon as the initial datum is supported
in $\Omega$.  In the present case, we choose $R_c = 3$ and
$\Omega = \left( \left( \reali\times \mathopen]-1,1\mathclose[ \right)
  \cup \left(\mathopen]-1,1\mathclose[ \times \reali \right)
\right) \big\backslash \Omega^c$ with
\mbox{$\Omega^c = [-0.65, -0.5]\times [-0.15,0]$} corresponding to two
intersecting corridors with the obstacle $\Omega^c$, see
Figure~\ref{fig:corridor}, left. The two exits from the corridor are
$\Gamma_1 = \{3\} \times [-1,1]$ and $\Gamma_2 = [-1,1] \times
\{3\}$. The population $\rho^k$ follows the target direction $V^k$ to
exit through $\Gamma_k$. For further details, in particular on the
vector fields $V^k$, $k=1,2$, refer to~\cite{beckers2026}.

The numerical integrations of~\eqref{eq:pedmodel} are obtained in the
numerical domain $[-3,3]^2$ with the multigrid
method~\eqref{eq:19-2}--\eqref{eq:35}. First, we use the standard
Lax-Friedrichs flux~\eqref{eq:7} and, second, the modified
one~\eqref{eq:32}. In both cases, the reference solutions are computed
with the two schemes setting $\df = 1.25 \cdot 10^{-3}$ and
$\kappa=1$.  The time step is chosen such that~\ref{item:CFL} holds
with equality, taking
$L_{\rho_L}=L_{\rho_R} = \norma{\nabla_\rho
  g}_{\L\infty(\reali^m;\reali^m)}
\norma{v}_{\L\infty(\reali_+\times\reali^d\times\reali^h;\reali^{m\times
    d})} = c_{\max}(1+\beta).$ The parameter $\alpha$ is set to
$c_{\max}(1+\beta)$ for the numerical flux~\eqref{eq:7} and to
$c_{\max}$ for~\eqref{eq:32}.  The initial datum
in~\eqref{eq:pedmodel} and the corresponding reference solution at
time $t=0.6$ are shown in Figure~\ref{fig:corridor}.

\begin{figure}[!h]
  \centering
  \includegraphics[width=0.5\linewidth]{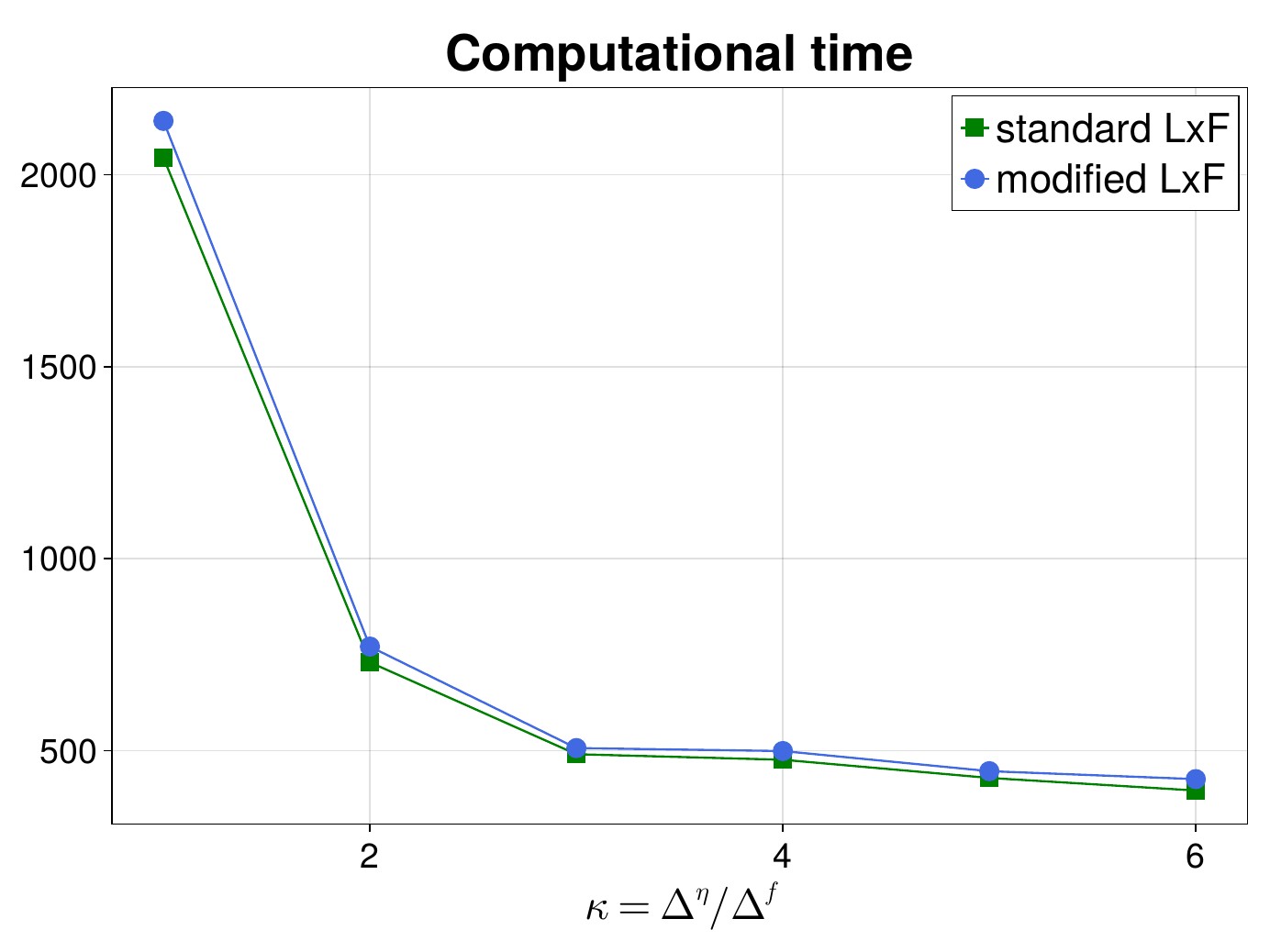}%
  \includegraphics[width=0.5\linewidth]{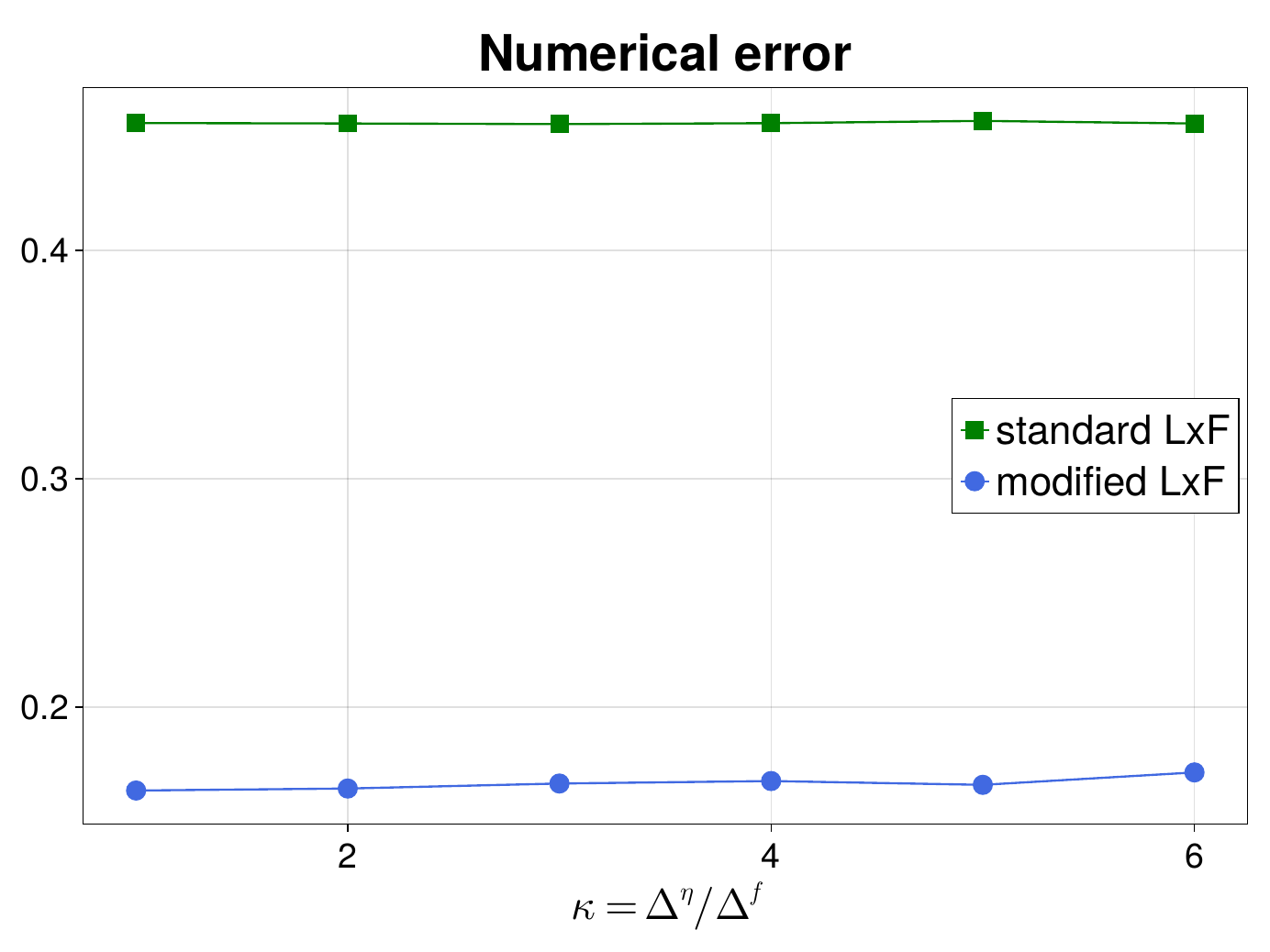}%
  \caption{ Integration of~\eqref{eq:pedmodel} with meshes as
    in~\eqref{eq:4-3} using, in each direction, the standard
    Lax-Friedrichs method~\eqref{eq:7} or the modified
    one~\eqref{eq:32}. Left, the median computational time, in
    seconds, as a function of $\kappa$. The relative decrease in the
    computational time is $\approx 80 \%$ with both fluxes. Right, the
    numerical error computed as the $\L1$ distance from the reference
    solution as a function of $\kappa$. The relative distance between
    the highest and lowest values is $\approx 0.21\%$ with the first
    flux and $\approx 4.8\%$ with the second
    one.}\label{fig:corridor2}
\end{figure}

To test the effects of the proposed multigrid method, for both
numerical fluxes, we consider
\begin{equation}\label{eq:4-3}
  \df = 5\cdot 10^{-3}
  \quad \mbox{ and } \quad
  \deta = \kappa \, \df
  \quad \mbox{ with } \quad
  \kappa \in
  \left\{
    1, 2, 3, 4, 5, 6
  \right\} \,.
\end{equation}
The corresponding median computational time of $50$ samples and the
$\L1$ errors are recorded in Figure~\ref{fig:corridor2}.
The computational time is significantly reduced, more than in the
one-dimensional examples. Indeed, the reduction is of about $80\%$
with both numerical fluxes, see Figure~\ref{fig:corridor2}, left. The
counterpart to it is a very limited increase in the $\L1$ error: about
$0.21\%$ with the first flux and about $4.8\%$ with the second one.

\section{Analytical Proofs}
\label{sec:analytical-proofs}

\begin{lemma}
  \label{lem:wdiff}
  Set $d = 2$ and $\kappa \in \naturali \setminus
  \{0\}$. Let~\ref{item:1},\ref{item:2} and~\ref{item:3} hold. Then, the values
  determined by~\ref{item:11}, \ref{item:12} and~\ref{item:13} satisfy
  the following estimates, where $(p,q) \in \interi^2$ and $\rho^o$ is
  as in~\eqref{eq:34}:
  \begin{align}
    \label{eq:36}
    \norma{w_{p+\frac{1}{2},q} - w_{p-\frac{1}{2},q}}
    & \leq
      \df \,
      \norma{\partial_{x_1} \eta}_{\L\infty (\reali^d; \reali^{h\times m})} \,
      \norma{\rho^o}_{\L1 (\reali^d; \reali^m)}
    \\
    \label{eq:37}
    \norma{w_{p+\frac{1}{2},q+1} - w_{p+\frac{1}{2},q}}
    & \leq
      \df \,
      \norma{\partial_{x_2} \eta}_{\L\infty (\reali^d; \reali^{h\times m})} \,
      \norma{\rho^o}_{\L1 (\reali^d; \reali^m)}
    \\
    \label{eq:38}
    \norma{w_{p+\frac{3}{2},q}- 2 w_{p+\frac{1}{2},q} + w_{p-\frac{1}{2},q}}
    & \leq
      2 \kappa (\df)^2 \,
      \norma{\partial^2_{x_1 x_1} \eta}_{\L\infty (\reali^d; \reali^{h\times m})} \,
      \norma{\rho^o}_{\L1 (\reali^d; \reali^m)}
    \\
    \label{eq:39}
    \norma{w_{p+\frac{1}{2},q}
    {-} w_{p+\frac{1}{2},q+1}
    {-} w_{p-\frac{1}{2},q}
    {+} w_{p-\frac{1}{2},q+1}}
    & \leq
      (\df)^2
      \norma{\partial^2_{x_1 x_2} \eta}_{\L\infty (\reali^d; \reali^{h\times m})} \,
      \norma{\rho^o}_{\L1 (\reali^d; \reali^m)}.
  \end{align}
  Entirely analogous estimates hold at cell interfaces in the $x_2$
  direction.
\end{lemma}

\begin{proofof}{Lemma~\ref{lem:wdiff}}
  Estimates on differences between values attained by the approximated
  convolution terms $\widecheck w$ on the grid $\mathcal{G}^\eta$ can
  be obtained exactly as in~\cite[Lemma~A.2]{ACG15}. For instance, for
  $(i,j) \in \interi^2$, we have
  \begin{equation}
    \label{eq:28}
    \norma{
      \widecheck w_{i+\frac{1}{2},j} - \widecheck w_{i-\frac{1}{2},j}}
    \leq
    \deta \,
    \norma{\partial_{x_1} \eta}_{\L\infty (\reali^d; \reali^{h\times m})} \,
    \norma{\rho^o}_{\L1 (\reali^d; \reali^m)} \,.
  \end{equation}
  Estimates on differences between values of $w$ on the grid
  $\mathcal{G}^f$ are obtained through suitably weighted sums of
  estimates on differences of values of $\widecheck w$ on
  $\mathcal{G}^\eta$. For instance, consider a shift in the
  $x_1$-direction and let $\nu_1, \nu_2 \in \{0,\ldots,\kappa-1\}$.
  According to~\ref{item:13}, which now takes the form~\eqref{eq:20-2}
  \begin{eqnarray}
    \nonumber
    &
    &\norma{w_{p+\frac{1}{2},q} - w_{p-\frac{1}{2},q}}
    \\
    \nonumber
    & =
    & \norma{w_{\kappa i + (\nu_1+1) - \frac12, \kappa j + \left\lfloor \frac{\kappa}{2} \right\rfloor + \nu_2}
      -
      w_{\kappa i + \nu_1 - \frac12, \kappa j + \left\lfloor \frac{\kappa}{2} \right\rfloor + \nu_2}
      }
    \\
    \label{eq:70}
    & \leq
    & \frac{1}{\kappa}
      \mleft( 1- \frac{\widetilde \nu_2}{\kappa} \mright)
      \norma{\widecheck w_{i + \frac12,j }
      -
      \widecheck w_{i - \frac12, j}
      }
      +
      \frac{1}{\kappa} \, \frac{\widetilde \nu_2}{\kappa}
      \norma{\widecheck w_{i + \frac12,j+1 }
      -
      \widecheck w_{i - \frac12, j+1}
      } \, .
  \end{eqnarray}
  Note that in~\eqref{eq:20-2} we have
  $(\nu_1+1)\in \{0,\ldots,\kappa-1\}$ to ensure a well given
  definition. Nevertheless, \eqref{eq:20-2} is meaningful also for
  $\nu_1+1 = \kappa$ and yields a value
  satisfying~\eqref{eq:70}. Based on~\eqref{eq:28} we
  prove~\eqref{eq:36}, using $\frac{\deta}{\kappa} = \df$:
  \begin{equation}
    \label{eq:29}
    \norma{w_{p+\frac{1}{2},q} - w_{p-\frac{1}{2},q}}
    \leq
    \df \,
    \norma{\partial_{x_1} \eta}_{\L\infty (\reali^d; \reali^{h\times m})} \,
    \norma{\rho^o}_{\L1 (\reali^d; \reali^m)} \,.
  \end{equation}

  Next, we consider~\eqref{eq:37}, which we obtain distinguishing two
  cases. First, if $\kappa$ is even and $\nu_2 = \kappa-1$, we have
  \begin{align*}
    & w_{\kappa i + \nu_1 - \frac12, \kappa (j+1) + \left\lfloor \frac{\kappa}{2} \right\rfloor}
      -
      w_{\kappa i + \nu_1 - \frac12, \kappa j + \left\lfloor \frac{\kappa}{2} \right\rfloor + \kappa-1}
    \\
    & =
      \mleft( 1 - \frac{\nu_1}{\kappa} \mright)
      \frac{1}{2 \kappa} \widecheck w_{i-\frac{1}{2},j+2}
      +
      \frac{\nu_1}{\kappa}
      \frac{1}{2 \kappa} \widecheck w_{i+\frac{1}{2},j+2}
      +
      \mleft( 1 - \frac{\nu_1}{\kappa} \mright)
      \mleft( \!\!\mleft( 1-\frac{1}{2 \kappa} \mright)
      {-} \mleft( \frac{\kappa-1+\frac12}{\kappa} \mright) \!\! \mright)
      \widecheck w_{i-\frac{1}{2},j+1}
    \\
    & \quad +
      \frac{\nu_1}{\kappa}
      \mleft(\!\!
      \mleft( 1-\frac{1}{2 \kappa} \mright)
      {-}
      \mleft( \frac{\kappa-1+\frac12}{\kappa} \mright) \!\!
      \mright)
      \widecheck w_{i+\frac{1}{2},j+1}
      -
      \mleft( 1 - \frac{\nu_1}{\kappa} \mright)
      \frac{1}{2 \kappa} \widecheck w_{i-\frac{1}{2},j}
      -
      \frac{\nu_1}{\kappa}
      \frac{1}{2 \kappa} \widecheck w_{i+\frac{1}{2},j}
    \\
    & =
      \mleft( 1 - \frac{\nu_1}{\kappa} \mright)
      \frac{1}{2 \kappa}
      \mleft( \widecheck w_{i-\frac{1}{2},j+2}
      - \widecheck w_{i-\frac{1}{2},j+1}
      + \widecheck w_{i-\frac{1}{2},j+1}
      - \widecheck w_{i-\frac{1}{2},j} \mright)
    \\
    & \quad +
      \frac{\nu_1}{\kappa}
      \frac{1}{2 \kappa}
      \mleft( \widecheck w_{i+\frac{1}{2},j+2}
      - \widecheck w_{i+\frac{1}{2},j+1}
      + \widecheck w_{i+\frac{1}{2},j+1}
      - \widecheck w_{i+\frac{1}{2},j} \mright).
  \end{align*}
  Using
  $\norma{\widecheck w_{p+\frac{1}{2},q+1} - \widecheck
    w_{p+\frac{1}{2},q}} \leq \deta \, \norma{\partial_{x_2}
    \eta}_{\L\infty (\reali^d; \reali^{h\times m})} \,
  \norma{\rho_\Delta^n}_{\L1 (\reali^d; \reali^m)}$ for
  $p,q \in \interi$ we obtain
  \begin{align*}
    \norma{w_{\kappa i + \nu_1 - \frac12, \kappa (j+1) + \left\lfloor \frac{\kappa}{2} \right\rfloor}
    -
    w_{\kappa i + \nu_1 - \frac12, \kappa j + \left\lfloor \frac{\kappa}{2} \right\rfloor + \kappa-1}}
    \leq &
    \frac{2 \deta}{2\kappa}
    \norma{\partial_{x_2}\eta}_{\L\infty (\reali^d; \reali^{h\times m})} \,
      \norma{\rho^o}_{\L1 (\reali^d; \reali^m)}\\
    = &
    \df \norma{\partial_{x_2}\eta}_{\L\infty (\reali^d; \reali^{h\times m})} \,
      \norma{\rho^o}_{\L1 (\reali^d; \reali^m)}.
  \end{align*}
  Second,
  $w_{\kappa i + \nu_1 - \frac12, \kappa j + \left\lfloor
      \frac{\kappa}{2} \right\rfloor + \nu_2 + 1}$ and
  $w_{\kappa i + \nu_1 - \frac12, \kappa j + \left\lfloor
      \frac{\kappa}{2} \right\rfloor + \nu_2}$ can be expressed using
  the same four interpolation values so that we can proceed as in the
  bound~\eqref{eq:29}, obtaining the estimate~\eqref{eq:37}. The
  estimates~\eqref{eq:38} and~\eqref{eq:39} are entirely analogous.
\end{proofof}

\begin{proofof}{Theorem~\ref{thm:convergence2d} (Outline)}
  This proof consists in repeating the arguments
  in~\cite[Section~3.1]{beckers2026} replacing the estimates on the
  convolution terms therein with those provided by
  Lemma~\ref{lem:wdiff}.

  The key steps are the bounds uniform in time with respect to the
  $\L1 (\reali^d; \reali^m)$ norm,
  see~\cite[Corollary~3.1]{beckers2026}, the
  $\L\infty(\reali^d; \reali^m)$ norm,
  see~\cite[Lemma~3.11]{beckers2026}, and in
  $\BV(\reali^d; \reali^m)$, see~\cite[Theorem~3.9]{beckers2026},
  together with the $\L1$ continuity in time of $\rho_\Delta$,
  see~\cite[Proposition~3.10]{beckers2026}. The grid change between
  $\mathcal{G}^f$ and $\mathcal{G}^\eta$ influences mainly the $\BV$
  and $\L\infty$ bounds. However, the bounds in Lemma~\ref{lem:wdiff}
  are structurally identical to those without grid change, compare for
  instance with~\cite[Lemma~A.2]{ACG15}.  Thus, the same procedure
  used in~\cite[\S~3.1]{beckers2026} or also~\cite[Appendix]{ACG15} is
  effective also in presence of the grid change.

  Once these steps are accomplished, the Kolmogorov - Riesz
  compactness theorem~\cite[Lemma~3.1]{MR679435} ensures
  relative compactness of the sequence of approximate solutions. Since
  any subsequence of approximate solutions converges to a solution
  to~\eqref{eq:1} with initial datum $\rho_o$, by the uniqueness
  proved in~\cite[Theorem~4.2]{beckers2026}, all converging
  subsequences share the same limit so that the full sequence
  converges.

  The final implications about the positivity and boundedness of the
  solution and of the approximate solutions are standard.
\end{proofof}

\begin{proofof}{Proposition~\ref{prop:LxFF5}}
  It is immediate to see that~\ref{item:4}, \ref{item:6}
  and~\ref{item:5} are satisfied. A proof that~\ref{item:10} holds is
  in~\cite[Appendix]{beckers2026}.  Consider now~\ref{F5}: First,
  prove that the standard Lax-Friedrichs flux~\eqref{eq:7}
  satisfies~\ref{F5}. Setting $\delta_L:=\widetilde w_L-w_L$ and
  $\delta_R:=\widetilde w_R-w_R$, we have
  \begin{align}
    \nonumber
    &F(t,x_L,\rho_L,\rho_M,\widetilde w_L)
      -F(t,x_L,\rho_L,\rho_M,w_L)
      -F(t,x_R,\rho_M,\rho_R,\widetilde w_R)
      +F(t,x_R,\rho_M,\rho_R,w_R)
    \\
    \label{eq:57}
    =&
       \frac12
       \bigl(
       f(t,x_L,\rho_L,w_L+\delta_L)
       {-}f(t,x_L,\rho_L,w_L)
       {-}f(t,x_R,\rho_M,w_R+\delta_R)
       {+}f(t,x_R,\rho_M,w_R)
       \bigr)
    \\
    \label{eq:58}
    &\!\!+
      \frac12
      \bigl(\!
      f(t,x_L,\rho_M,w_L{+}\delta_L)
      {-}f(t,x_L,\rho_M,w_L)
      {-}f(t,x_R,\rho_R,w_R{+}\delta_R)
      {+}f(t,x_R,\rho_R,w_R)\!
      \bigr)
  \end{align}
  since the dissipation terms cancel out.  We concentrate on
~\eqref{eq:57}, add a zero and then use
  the fundamental theorem of calculus:
  \begin{align*}
    \norma{\eqref{eq:57}} \!
    & \leq
      \frac12
      \norma{f(t,x_L,\rho_L,w_L{+}\delta_L)
      - f(t,x_L,\rho_L,w_L{+}\delta_R)}
    \\
    & \quad + \frac12 \norma{f(t,x_L,\rho_L,w_L{+}\delta_R)
      {-}f(t,x_L,\rho_L,w_L)
      {-}f(t,x_R,\rho_M,w_R{+}\delta_R)
      {+}f(t,x_R,\rho_M,w_R)}
    \\
    & \leq
      \frac12
      \norma{D_w f}_{\L\infty} \norma{\delta_L - \delta_R}\\
    & \quad + \frac12
      \int_0^1
      \norma{ D_wf(t,x_L,\rho_L,w_L {+}s\delta_R)\,
      {-}
      D_wf(t,x_R,\rho_M,w_R{+}s\delta_R)}\,\norma{\delta_R}
      \,\mathrm \d{s}.
  \end{align*}
  Applying the mean value theorem on the latter difference leads us to
  \begin{align*}
    \norma{\eqref{eq:57}}
    \leq
    &\frac12
      \norma{D_w f}_{\L\infty} \norma{\delta_L - \delta_R}
    \\
    & +\frac{1}{2} \norma{\delta_R}
      \mleft(
      \norma{D^2_{x,w}f}_{\L\infty}
      \norma{x_L {-}x_R}
      {+}
      \norma{D^2_{\rho,w}f}_{\L\infty}
      \norma{\rho_L {-} \rho_M}
      {+}
      \norma{D^2_{w,w}f}_{\L\infty}
      \norma{w_L {-} w_R}
      \mright).
  \end{align*}
  Proceeding analogously for~\eqref{eq:58} gives us the desired bound
  in~\ref{F5} for the standard Lax-Friedrichs flux.

  For the modified Lax-Friedrichs flux~\eqref{eq:32} the central flux
  terms of the numerical flux are equal to~\eqref{eq:57} and~\eqref{eq:58}.
  Hence, we only deal with the dissipative terms. Estimating the left hand
  side of~\ref{F5} gives us for those terms for
  $\ell \in \{1, \ldots, d\}$, $k \in \{1, \ldots, m\}$
  \begin{align*}
    \Big\|
    &\frac{\alpha}{2}
      \mleft( \rho_M - \rho_L \mright)
      \mleft( \modulo{v_\ell^k(t,x_L,\widetilde w_L)}
      - \modulo{v_\ell^k(t,x_L,w_L)} \mright)
    \\
    & \qquad\qquad\qquad\qquad -
      \frac{\alpha}{2}
      \mleft( \rho_R - \rho_M \mright)
      \mleft( \modulo{v_\ell^k(t,x_R,\widetilde w_R)}
      - \modulo{v_\ell^k(t,x_R,w_R)} \mright) \Big\|
    \\
    \leq
    \frac{\alpha}{2}
    &
      \modulo{\rho_M - \rho_L}
      \norma{D_w v_\ell^k}_{\L\infty}
      \norma{\widetilde w_L - w_L}
      +
      \frac{\alpha}{2}
      \modulo{\rho_R - \rho_M}
      \norma{D_w v_\ell^k}_{\L\infty}
      \norma{\widetilde w_R - w_R}
  \end{align*}
  which --- together with the bound for the central flux terms --- can
  be estimated by the right hand side of~\ref{F5} for a suitable
  constant $L_{\text{F}5}$.
\end{proofof}

\begin{lemma}
  \label{lem:errorestimate}
  Impose the same assumptions as in Theorem~\ref{thm:errormult} with
  $d=1$. Call $\widetilde{\rho}_{\Delta}$ the numerical solution
  computed with $\kappa=1$ as denoted in~\eqref{eq:55}
  and~\eqref{eq:14} and $\rho_{\Delta}$ the numerical solution for
  fixed $\kappa \in \naturali \setminus \{0\}$. The differences of the
  convolution terms can be estimated, uniformly for $t^n\in[0,T]$, by
  \begin{align}
    \df
    \sum_{i\in\interi}
    \norma{\widetilde w_{i-\frac12}-w_{i-\frac12}}
    &\leq
      C_w \, \delta_\kappa
      \left(
      \norma{\widetilde{\rho}^n_\Delta
      {-}
      \rho^n_\Delta}_{\L1(\reali;\reali^m)} + (\kappa^2-1) \df
      \right),
      \label{eq:wdiffl1}
    \\
    \sum_{i\in\interi}
    \norma{\big(\!
    \widetilde w_{i-\frac12}-w_{i-\frac12}
    \!\big)
    {-}
    \big(\!
    \widetilde w_{i+\frac12}-w_{i+\frac12}
    \!\big)}
    &\leq
      C_w \, \delta_\kappa
      \left(
      \norma{\widetilde{\rho}^n_\Delta
      {-}
      \rho^n_\Delta}_{\L1(\reali;\reali^m)} +(\kappa^2-1) \df
      \right),
      \label{eq:wdiff4}
    \\
    \sup_{i\in\interi}
    \norma{\widetilde w_{i-\frac12}-w_{i-\frac12}}
    &\leq
      C_w \, \delta_\kappa
      \left(
      \norma{\widetilde{\rho}^n_\Delta
      {-}
      \rho^n_\Delta}_{\L1(\reali;\reali^m)} + (\kappa^2-1) \df
      \right),
      \label{eq:wdiffinfty}
  \end{align}
  with $\delta_\kappa = 1+ \kappa^2 ( \df + (\df)^2 ) $.  Moreover,
  the uniform BV estimates for the numerical solution and the
  estimates for the convolution imply
  \begin{align}
    \sum_{i\in\interi}
    \norma{\rho^n_{i+1}-\rho^n_i}
    &\leq C_T,
      \label{eq:BV-rho}
    \\
    \sum_{i\in\interi}
    \norma{w_{i+\frac12}-w_{i-\frac12}}
    &\leq C_T.
      \label{eq:BV-w}
  \end{align}
  The constants $C_w$ and $C_T$ may depend on $T$, $\rho^o$ and
  $\eta$, but not on $\df$, $\deta$ or $\kappa$.
\end{lemma}

\begin{proofof}{Lemma~\ref{lem:errorestimate}}
  We first establish~\eqref{eq:wdiffl1}, where
  \begin{flalign}
    \nonumber
    & \sum_{i \in \interi}
      \norma{\widetilde{w}_{i-\frac12} - w_{i-\frac12}}
    \\
    \nonumber
    & =
      \sum_{p \in \interi} \sum_{\nu=0}^{\kappa-1}
      \norma{\widetilde{w}_{\kappa\,p+\nu-\frac12}
      -
      w_{\kappa\,p+\nu-\frac12}}
    & [\mbox{Set }i = \kappa\,p+\nu]
    \\
    \label{eq:26}
    & =
      \sum_{p \in \interi} \sum_{\nu=0}^{\kappa-1}
      \norma{
      \widetilde{w}_{\kappa\,p+\nu-\frac12}
      -
      \left( 1-\frac{\nu}{\kappa} \right) \widecheck{w}_{p-\frac12}
      -
      \frac{\nu}{\kappa} \, \widecheck{w}_{p+\frac12}} \,.
    &[\mbox{By~\eqref{eq:20}}]
  \end{flalign}
  To estimate this, we add some zeros to obtain the following
  differences accounting for the quadrature errors, the projection
  error and the linear interpolation error. We estimate these
  contributions separately.
  \begin{flalign}
    & \widetilde{w}_{\kappa\,p+\nu-\frac12}
      -
      \left( 1-\frac{\nu}{\kappa} \right) \widecheck{w}_{p-\frac12}
      -
      \frac{\nu}{\kappa} \, \widecheck{w}_{p+\frac12}
      \nonumber\\[2pt]
    & =
      \left( 1-\tfrac{\nu}{\kappa} \right)
      \mleft( \widetilde{w}_{\kappa\,p+\nu-\frac12}
      -
      \eta * \widetilde{\rho}_\Delta^n (x_{\kappa p + \nu -\frac12})
      -
      \mleft( \widetilde w_{\kappa p-\frac12}
      -
      \eta * {\widetilde \rho}_\Delta^n (x_{\kappa p -\frac12})
      \mright)
      \mright)
      \label{eq:50}\\[5pt]
    & \quad +
      \tfrac{\nu}{\kappa}
      \mleft(
      \widetilde{w}_{\kappa\,p+\nu-\frac12}
      -
      \eta * \widetilde{\rho}_\Delta^n (x_{\kappa p + \nu -\frac12})
      -
      \mleft(
      {\widetilde w}_{\kappa (p+1) -\frac12}
      -
      \eta * {\widetilde \rho}_\Delta^n (x_{\kappa (p+1) -\frac12})
      \mright)
      \mright)
      \label{eq:63}\\[5pt]
    & \quad +
      \left( 1-\tfrac{\nu}{\kappa} \right)
      \mleft(
      \widetilde w_{\kappa p-\frac12}
      -
      \eta * {\widetilde \rho}_\Delta^n (x_{\kappa p -\frac12})
      -
      \widecheck{\widetilde w}_{p-\frac12}
      +
      \eta * \widecheck{\widetilde \rho}^{\raisen}_\Delta (x_{\kappa p -\frac12})
      \mright)
      \label{eq:60}\\[5pt]
    & \quad + \tfrac{\nu}{\kappa}
      \mleft(
      {\widetilde w}_{\kappa (p+1) -\frac12}
      -
      \eta * {\widetilde \rho}_\Delta^n (x_{\kappa (p+1) -\frac12})
      -\widecheck{\widetilde w}_{p+\frac12}
      +
      \eta * \widecheck{\widetilde \rho}^{\raisen}_\Delta (x_{\kappa (p+1) -\frac12})
      \mright)
      \label{eq:61}\\[5pt]
    & \quad +
      \left( 1-\tfrac{\nu}{\kappa} \right)
      \mleft(
      \widecheck{\widetilde w}_{p-\frac12}
      -
      \eta * \widecheck{\widetilde \rho}^{\raisen}_\Delta (x_{\kappa p -\frac12})  - \widecheck{w}_{p-\frac12}
      +
      \eta * \widecheck{\rho}_\Delta^n (x_{\kappa p - \frac12 })\mright)
      \label{eq:59} \\[2pt]
    & \quad +
      \tfrac{\nu}{\kappa} \,
      \mleft(
      \widecheck{\widetilde w}_{p+\frac12}
      -
      \eta * \widecheck{\widetilde \rho}^{\raisen}_\Delta (x_{\kappa (p+1) -\frac12})
      - \widecheck{w}_{p+\frac12}
      +
      \eta * \widecheck{\rho}_\Delta^n
      (x_{\kappa \mleft( p +1 \mright) - \frac12}) \mright)
      \label{eq:53}\\[5pt]
    & \quad +
      \eta * \widetilde{\rho}_\Delta^n (x_{\kappa p + \nu -\frac12})
      -
      \eta * \widecheck{\rho}_\Delta^n (x_{\kappa p + \nu -\frac12})
      \label{eq:51}\\[2pt]
    & \quad + \eta * \widecheck{\rho}_\Delta^n (x_{\kappa p + \nu -\frac12})
      -
      \left( 1-\tfrac{\nu}{\kappa} \right)
      \eta * \widecheck{\rho}_\Delta^n (x_{\kappa p - \frac12})
      -
      \tfrac{\nu}{\kappa} \,
      \eta * \widecheck{\rho}_\Delta^n
      (x_{\kappa \mleft( p +1 \mright) - \frac12}).
      \label{eq:48}
  \end{flalign}
  Here, $\widecheck{\widetilde \rho}^{\raisen}_\Delta$ denotes the
  projection of ${\widetilde \rho}_\Delta^n$ to $\mathcal{G}^\eta$ and
  $\widecheck{\widetilde w}$ is computed from
  ${\widetilde \rho}_\Delta^n$ by~\eqref{eq:9}.  Throughout the proof,
  we repeatedly use that for a uniform partition of $\reali$ into
  intervals $I_i$ of length $h>0$ and $u\in \BV(\reali)$, it follows
  from $\norma{u(y)} \leq \norma{u(x)} + \norma{u(y) - u(x)}$ that
  \begin{align}
    \nonumber
    h \norma{u(y)}
    & \leq
      \int_{I_i}\norma{u(x)}\,dx
      + h\tv(u;I),
      \quad \forall y \in I_i\\
    \label{eq:69}
    \implies
    h \sum_{i\in\interi}\text{ess sup}_{x\in I_i}\norma{u(x)}
    & \leq \norma{u}_{L^1(\reali)}
      +h\tv(u;\reali).
  \end{align}
  We begin with~\eqref{eq:48}. Since
  $(\eta * \widecheck{\rho}_\Delta^n)\in \C2$ by~\ref{item:2}, this
  term is the error of a linear interpolation on the coarse-grid cell
  $C_{p}^\eta \coloneqq \left[( \kappa p - \tfrac{1}{2}) \, \df,(
    \kappa (p+1) - \tfrac{1}{2}) \, \df \right[$. Thus, see for
  instance~\cite[Theorem~2.2.1]{VVVV23}, we get
  \begin{align}
    \label{eq:49}
    \sum_{p \in \interi} \sum_{\nu=0}^{\kappa-1} \norma{\eqref{eq:48}}
    \leq
    \sum_{p \in \interi} \sum_{\nu=0}^{\kappa-1}
    \frac12 \bigl( 1-\frac{\nu}{\kappa} \bigr) \frac{\nu}{\kappa} \, (\deta)^2
    \sup_{\xi \in C_{p}^\eta}
    \norma{\eta'' * \widecheck{\rho}_\Delta^n (\xi)}
  \end{align}
  using
  $\partial_{xx}^2 (\eta * \widecheck{\rho}_\Delta^n) (x) = \eta'' *
  \widecheck{\rho}_\Delta^n (x)$.  Since
  $\modulo{C_{p}^\eta} = \deta$, it follows by~\eqref{eq:69} that
  \begin{equation}
    \begin{aligned}
      \label{eq:56}
      \deta \sum_{p \in \interi} \sup_{\xi \in C_{p}^\eta}
      \int_\reali \norma{\eta''(z)}
      \norma{\widecheck{\rho}_\Delta^n (\xi-z)} \, \d{z}
      & \leq
        \int_\reali \norma{\eta''(z)}
        \sum_{p \in \interi} \sup_{\xi \in C_{p}^\eta}
        \norma{\widecheck{\rho}_\Delta^n (\xi-z)} \deta \, \d{z}
      \\
      & \leq
        \norma{\eta''}_{\L1(\reali; \reali^{h \times m})}
        \mleft( \norma{\rho^o}_{\L1} + \deta \tv(\widecheck{\rho}_\Delta^n) \mright).
    \end{aligned}
  \end{equation}
  Moreover,
  $\sum_{\nu=0}^{\kappa-1} \left( 1-\frac{\nu}{\kappa} \right)
  \frac{\nu}{\kappa} = \frac{\kappa^2 - 1}{6 \kappa}$, such that
  using~\eqref{eq:49} with~\eqref{eq:56} gives us
  \begin{align*}
    \sum_{p \in \interi} \sum_{\nu=0}^{\kappa-1} \norma{\eqref{eq:48}}
    \leq
    \deta \frac{\kappa^2 - 1}{12 \kappa}
    \norma{\eta''}_{\L1(\reali; \reali^{h \times m})}
    \mleft( \norma{\rho^o}_{\L1} + \deta \, \tv(\widecheck{\rho}_\Delta^n) \mright).
  \end{align*}
  We proceed with~\eqref{eq:51}, where
  \begin{align}
    \label{eq:52}
    \sum_{p \in \interi} \sum_{\nu=0}^{\kappa-1}
    \norma{\eqref{eq:51}}
    \leq
    \int_{\reali}
    \Bigl(
    \norma{\eta(y)}
    \sum_{p \in \interi} \sum_{\nu=0}^{\kappa-1}
    \norma{\widetilde{\rho}_\Delta^n(x_{\kappa p + \nu -\frac12} - y)
    -
    \widecheck{\rho}_\Delta^n(x_{\kappa p + \nu -\frac12} - y)}
    \Bigr)
    \, \d{y}.
  \end{align}
  The latter factor corresponds to a shift of the following
  \begin{equation}
    \begin{aligned}
      \label{eq:54}
      & \sum_{p \in \interi} \sum_{\nu=0}^{\kappa-1}
        \norma{\widetilde{\rho}_\Delta^n(x_{\kappa p + \nu })
        -
        \widecheck{\rho}_\Delta^n(x_{\kappa p + \nu})}
        =
        \sum_{p \in \interi} \sum_{\nu=0}^{\kappa-1}
        \norma{\widetilde{\rho}^n_{\kappa p + \nu }
        -
        \frac{1}{\kappa} \sum_{\mu = 0}^{\kappa - 1} \rho^n_{\kappa p + \mu}} \\
      &\leq
        \sum_{p \in \interi} \sum_{\nu=0}^{\kappa-1}
        \norma{\widetilde{\rho}^n_{\kappa p + \nu }
        -
        \rho^n_{\kappa p + \nu }}
        + \sum_{p \in \interi} \sum_{\nu=0}^{\kappa-1}
        \frac{1}{\kappa} \sum_{\mu = 0, \mu\neq \nu}^{\kappa - 1}
        \norma{\rho^n_{\kappa p + \nu } - \rho^n_{\kappa p + \mu }}\\
      & \leq
        \frac{1}{\df}
        \norma{\widetilde{\rho}^n_\Delta
        -
        \rho^n_\Delta}_{\L1(\reali;\reali^m)}
        +
        (\kappa-1) \tv(\rho_\Delta^n)
    \end{aligned}
  \end{equation}
  such that substituting this into~\eqref{eq:52} yields
  \begin{align*}
    \sum_{p \in \interi} \sum_{\nu=0}^{\kappa-1}
    \norma{\eqref{eq:51}}
    \leq
    \mleft( \frac{1}{\df} \,
    \norma{\widetilde{\rho}^n_\Delta
    -
    \rho^n_\Delta}_{\L1(\reali;\reali^m)}
    +
    (\kappa-1) \tv(\rho_\Delta^n) \mright)
    \norma{\eta}_{\L1(\reali;\reali^{h \times m})}.
  \end{align*}
  We now turn to the coarse-grid quadrature errors~\eqref{eq:53}. To
  this end, we recall Remark~\ref{rem:locGeta} concerning the
  positions of the coarse-grid cell centers. Thus, for~\eqref{eq:53}
  we obtain
  \begin{align*}
    & \widecheck{\widetilde w}_{p+\frac12}
      -
      \eta * \widecheck{\widetilde \rho}^{\raisen}_\Delta (x_{\kappa (p+1) -\frac12})
      - \widecheck{w}_{p+\frac12}
      +
      \eta * \widecheck{\rho}_\Delta^n
      (x_{\kappa \mleft( p +1 \mright) - \frac12})
    \\
    & =
    \sum_{j \in \interi} \!
    \int_{-\frac{\deta}{2}}^{\frac{\deta}{2}}\!
      \eta\mleft( \tfrac{\deta}{2} + x_{\kappa j} \mright)
      {-}
      \eta\mleft( \tfrac{\deta}{2} + x_{\kappa j} + y \mright)
    \d{y}
    \mleft( \!
       \widecheck{\widetilde \rho}^{\raisen}_\Delta\!\mleft( x_{\kappa (p+\frac{1}{2})-\frac{1}{2}} - x_{\kappa j} \mright)
       \!- \!
       \widecheck{\rho}_\Delta^n\!\mleft( x_{\kappa (p+\frac{1}{2})-\frac{1}{2}} - x_{\kappa j} \mright) \!\!
    \mright)\!
\end{align*}
We define
$r_j(z) \coloneqq \eta\mleft( \tfrac{\deta}{2} + x_{\kappa j}+ z
\mright)$.  The Peano kernel representation, see
e.g.~\cite[Eq.~(5.12)]{vu17275}, together with the cancellation of the
first-order Taylor term, gives the following bound:
\begin{align*}
  & \norma{\int_{-\frac{\deta}{2}}^{\frac{\deta}{2}}
    \mleft(
    \eta\mleft( \tfrac{\deta}{2} + x_{\kappa j} \mright)
    -
    \eta\mleft( \tfrac{\deta}{2} + x_{\kappa j} + y \mright)
    \mright)
    \, \d{y}}
  =
    \norma{\int_{-\frac{\deta}{2}}^{\frac{\deta}{2}}  r_j(0) - r_j(y) + y \, r'_j(0) \, \d{y}}
    \\
    & =
    \frac{1}{2} \norma{\int_{-\frac{\deta}{2}}^{\frac{\deta}{2}}
    r''_j(s) \mleft( \tfrac{\deta}{2} - \modulo{s} \mright)^2
    \d{s}}
    \leq
    \frac{(\deta)^2}{8} \int_{-\frac{\deta}{2}}^{\frac{\deta}{2}}
    \norma{r''_j(s)}
    \d{s}.
\end{align*}
Hence,
\begin{align*}
  &\sum_{p \in \interi} \sum_{\nu=0}^{\kappa-1} \norma{\eqref{eq:53}}
  \\
  & \leq
    \sum_{\nu=0}^{\kappa-1}  \frac{\nu}{\kappa}
    \sum_{j \in \interi}
    \sum_{p \in \interi}
    \norma{
    \widecheck{\widetilde \rho}^{\raisen}_\Delta \mleft( x_{\kappa (p+\frac{1}{2})-\frac{1}{2}} {-} x_{\kappa j} \mright)
    {-}
    \widecheck{\rho}_\Delta^n\mleft( x_{\kappa (p+\frac{1}{2})-\frac{1}{2}} {-} x_{\kappa j} \mright)
    }
    \frac{(\deta)^2}{8} \! \!
    \int_{x_{\kappa j}-\frac{\deta}{2}}^{x_{\kappa j}+\frac{\deta}{2}} \!
    \norma{\eta''(\tfrac{\deta}{2}+ s)}
    \d{s}
  \\
  & \leq
    \sum_{\nu=0}^{\kappa-1}  \frac{\nu}{\kappa}
    \norma{\widecheck{\widetilde \rho}^{\raisen}_\Delta  - \widecheck{\rho}_\Delta^n }_{\L1(\reali;\reali^m)}
    \frac{\deta}{8}
    \int_{\reali}
    \norma{r''_j(s)} \,
    \d{s}\\
  & \leq
    \sum_{\nu=0}^{\kappa-1}  \frac{\nu}{\kappa}
    \norma{{\widetilde \rho}_\Delta^n  - \rho_\Delta^n }_{\L1(\reali;\reali^m)}
    \frac{\deta}{8}
    \norma{\eta''}_{\L1(\reali;\reali^{h \times m})}.
\end{align*}
The term in~\eqref{eq:59} can be treated analogously, yielding
\begin{align*}
  \sum_{p \in \interi} \sum_{\nu=0}^{\kappa-1} \norma{\eqref{eq:59}} + \norma{\eqref{eq:53}}
  &\leq
  \sum_{\nu=0}^{\kappa-1}
  \mleft( 1 - \tfrac{\nu}{\kappa} + \tfrac{\nu}{\kappa} \mright)
  \frac{\deta}{8}
  \norma{{\widetilde \rho}_\Delta^n  - \rho_\Delta^n }_{\L1(\reali;\reali^m)}
  \norma{\eta''}_{\L1(\reali;\reali^{h \times m})}\\
  &=
  \frac{\deta}{8} \kappa
  \norma{{\widetilde \rho}_\Delta^n  - \rho_\Delta^n }_{\L1(\reali;\reali^m)}
  \norma{\eta''}_{\L1(\reali;\reali^{h \times m})}.
\end{align*}
Regarding the term in~\eqref{eq:61}, we obtain
\begin{align*}
    & {\widetilde w}_{\kappa (p+1) -\frac12}
    -
    \eta * {\widetilde \rho}_\Delta^n (x_{\kappa (p+1) -\frac12})
    -\widecheck{\widetilde w}_{p+\frac12}
    +
      \eta * \widecheck{\widetilde \rho}_\Delta^n (x_{\kappa (p+1) -\frac12})
  \\
    & =
    \sum_{i \in \interi}
    \Bigl(
    \eta\mleft( \tfrac{\df}{2} + x_{i} \mright)
    \df
    -
    \int_{-\frac{\df}{2}}^{\frac{\df}{2}}
    \eta\mleft( \tfrac{\df}{2} + x_{i} + y \mright)
    \, \d{y}
    \Bigr)
    {\widetilde \rho^n}_{\kappa (p+1)-1 -i}
    \\
    & \quad - \sum_{j \in \interi}
    \Bigl(
    \eta\mleft( \tfrac{\deta}{2} + x_{\kappa j} \mright)
    \deta
    -
    \int_{-\frac{\deta}{2}}^{\frac{\deta}{2}}
    \eta\mleft( \tfrac{\deta}{2} + x_{\kappa j} + y \mright)
    \, \d{y}
    \Bigr)
    \widecheck{\widetilde \rho}^{\raisen}_{p-j}
    \\
    & =
    \sum_{j \in \interi} \sum_{\mu=0}^{\kappa-1}
    \Bigl(
    \eta\mleft( \tfrac{\df}{2} {+} x_{\kappa j + \mu} \mright)
    \df
    -
    \int_{-\frac{\df}{2}}^{\frac{\df}{2}}
    \eta\mleft( \tfrac{\df}{2} {+} x_{\kappa j {+} \mu} {+} y \mright)
    \, \d{y}
    \Bigr)
    {\widetilde \rho}^n_{\kappa (p-j+1)-1 - \mu}
    \quad \;\, [i=\kappa j + \mu]
    \\
    & \quad {-} \sum_{j \in \interi}
    \Bigl(
    \eta\mleft( \tfrac{\deta}{2} {+} x_{\kappa j} \mright)
    \deta
    {-}\!
    \int_{-\frac{\deta}{2}}^{\frac{\deta}{2}}
    \eta\mleft( \tfrac{\deta}{2} {+} x_{\kappa j} {+} y \mright)
    \, \d{y}
    \Bigr)
    \frac{1}{\kappa}
    \sum_{\mu=0}^{\kappa-1}
    {\widetilde \rho}^n_{\kappa (p-j+1)-1-\mu}
    \quad \left[{\eqref{eq:19} \text{ with }\atop  \nu\!=\!\kappa{-}1{-}\mu} \right]
    \\
    & =
    \sum_{j \in \interi} \sum_{\mu=0}^{\kappa-1}
    \Bigl[
    \mleft(
    \eta\mleft( \tfrac{\df}{2} + x_{\kappa j + \mu} \mright)
    \df
    -
    \frac{1}{\kappa}
    \eta\mleft( \tfrac{\deta}{2} + x_{\kappa j} \mright)
    \deta
    \mright)\\
    &\hspace*{2cm}+
    \frac{1}{\kappa}
    \int_{-\frac{\deta}{2}}^{\frac{\deta}{2}}
    \eta\mleft( \tfrac{\deta}{2} + x_{\kappa j} + y \mright)
    \, \d{y}
    -
    \int_{-\frac{\df}{2}}^{\frac{\df}{2}}
    \eta\mleft( \tfrac{\df}{2} + x_{\kappa j + \mu} + y \mright)
    \, \d{y}
    \Bigr]
    {\widetilde \rho}^n_{\kappa (p-j+1)-1 - \mu}
\end{align*}
Thus, we consider
\begin{align}
  \nonumber
  &\norma{
    \frac{1}{\kappa}
    \int_{-\frac{\deta}{2}}^{\frac{\deta}{2}}
    \eta\mleft( \tfrac{\deta}{2} + x_{\kappa j} + y \mright)
    \, \d{y}
    -
    \int_{-\frac{\df}{2}}^{\frac{\df}{2}}
    \eta\mleft( \tfrac{\df}{2} + x_{\kappa j + \mu} + y \mright)
    \, \d{y}
  }
  \\
  \nonumber
  =
  &\norma{
    \df
    \int_{-\frac{1}{2}}^{\frac{1}{2}}
    \eta\mleft( \tfrac{\deta}{2} + x_{\kappa j} + \deta s \mright)
    -
    \eta\mleft( \tfrac{\df}{2} + x_{\kappa j + \mu} + \df s \mright)
    \, \d{s}
  }
  \\
  \nonumber
  &\leq
  \df \sup_{[j \deta, (j+1) \deta]}
  \norma{\eta'}
  \int_{-\frac{1}{2}}^{\frac{1}{2}}
  \norma{ \mleft( \frac{\kappa-1}{2} - \mu \mright) \df + s (\kappa-1)\df \, \d{s}}\\
  \label{eq:64}
  & \leq
  (\df)^2 \sup_{[j \deta, (j+1) \deta]}
  \norma{\eta'} \mleft( \frac{\kappa-1}{2} + \frac{\kappa-1}{4}\mright)
  \end{align}
  since $\int_{-\frac{1}{2}}^{\frac{1}{2}} \modulo{s} \, \d{s} = \frac{1}{4}$ and $\modulo{\frac{\kappa-1}{2} - \mu} \leq \frac{\kappa-1}{2}$. Analogously,
  \begin{equation}
  \begin{aligned}
    \label{eq:62}
    & \norma{
      \eta\mleft( \tfrac{\df}{2} + x_{\kappa j + \mu} \mright)
      \df
      -
      \frac{1}{\kappa}
      \eta\mleft( \tfrac{\deta}{2} + x_{\kappa j} \mright)
      \deta
    }
     \leq
    (\df)^2
    \sup_{[j \deta, (j+1) \deta]}
    \norma{\eta'}
    \frac{\kappa-1}{2}.
  \end{aligned}
\end{equation}
Inserting these estimates, we get for~\eqref{eq:61}
\begin{align*}
  &\sum_{p \in \interi} \sum_{\nu=0}^{\kappa-1}
  \norma{\eqref{eq:61}}\\
  &\leq
   \sum_{\nu=0}^{\kappa-1}
  \frac{\nu}{\kappa}
  \sum_{j \in \interi}
  \sup_{[j \deta, (j+1) \deta]}
    \norma{\eta'}
  \sum_{p \in \interi}
  \sum_{\mu=0}^{\kappa-1}
  \norma{{\widetilde \rho^n}_{\kappa (p-j+1)-1 - \mu}}
  \frac{5}{4}
  (\kappa-1)(\df)^2
    \\
  &\leq
  \sum_{\nu=0}^{\kappa-1}
  \frac{\nu}{\kappa}
    \mleft( \norma{\eta'}_{\L1(\reali;\reali^{h \times m})} + \deta \tv(\eta') \mright)
    \norma{\rho^o}_{\L1(\reali;\reali^m)}
    \frac{5}{4}
     \frac{\kappa-1}{\kappa}
     \qquad \qquad [\text{using } \eqref{eq:69}]
\end{align*}
and hence
\begin{align*}
  \sum_{p \in \interi} \sum_{\nu=0}^{\kappa-1}
  \norma{\eqref{eq:60}}
  {+}
  \norma{\eqref{eq:61}}
  \leq
  \norma{\rho^o}_{\L1(\reali;\reali^m)}
    \mleft( \norma{\eta'}_{\L1(\reali;\reali^{h \times m})} + \deta \tv(\eta') \mright)\frac{5}{4}
    (\kappa-1).
\end{align*}
We are left with the term~\eqref{eq:63}. For this, we consider
\begin{align*}
  & \norma{
  \widetilde{w}_{\kappa\,p+\nu-\frac12}
    -
    \eta * \widetilde{\rho}_\Delta^n (x_{\kappa p + \nu -\frac12})
    -
    \mleft(
        {\widetilde w}_{\kappa (p+1) -\frac12}
    -
    \eta * {\widetilde \rho}_\Delta^n (x_{\kappa (p+1) -\frac12})
    \mright)
  }\\
  & \leq
  \sum_{j \in \interi}
    \norma{
      {\widetilde \rho}^n_{\kappa \, p + \nu-j-1}
       -
       {\widetilde \rho}^n_{\kappa \, (p+1) -j-1}
    }
    \int_{-\frac{\df}{2}}^{\frac{\df}{2}}
    \norma{
      \eta\mleft( \tfrac{\df}{2} + x_{j} \mright)
      -
      \eta\mleft( \tfrac{\df}{2} + x_{j} + y \mright)
    }
    \, \d{y}
  \\
  & \leq
  \sum_{j \in \interi}
    \norma{
      {\widetilde \rho}^n_{\kappa \, p + \nu-j-1}
       -
       {\widetilde \rho}^n_{\kappa \, (p+1) -j-1}
    }
    \sup_{[ j \, \df, (j+1) \, \df] }
    \norma{\eta'}
    \int_{-\frac{\df}{2}}^{\frac{\df}{2}}
      \modulo{y}
    \, \d{y}
  \\
  & =
  \sum_{j \in \interi}
    \norma{
      {\widetilde \rho}^n_{\kappa \, p + \nu-j-1}
       -
       {\widetilde \rho}^n_{\kappa \, (p+1) -j-1}
    }
    \sup_{[ j \, \df, (j+1) \, \df] }
    \norma{\eta'} \,
    \frac{(\df)^2}{4}.
\end{align*}
This leads us with the analogous estimate for~\eqref{eq:50} to
\begin{equation}
\begin{aligned}
  \label{eq:66}
  & \sum_{p \in \interi} \sum_{\nu=0}^{\kappa-1} \norma{\eqref{eq:50}} + \norma{\eqref{eq:63}}\\
  & \leq
  \sum_{j \in \interi}
  \Bigl[ \sup_{[ j \, \df, (j+1) \, \df] }
  \norma{\eta'}
  \frac{(\df)^2}{4}\\
  & \qquad
  \sum_{p \in \interi} \sum_{\nu=0}^{\kappa-1}
  \Bigl(
    \frac{\nu}{\kappa}
    \norma{
      {\widetilde \rho}^n_{\kappa \, p + \nu-j-1}
       -
       {\widetilde \rho}^n_{\kappa \, (p+1) -j-1}
    }
    +
    \bigl( 1 \!-  \! \frac{\nu}{\kappa} \bigr)
    \norma{
      {\widetilde \rho}^n_{\kappa \, p + \nu-j-1}
       -
       {\widetilde \rho}^n_{\kappa \,p -j-1}
    }
  \Bigr) \Bigr]\\
  & \leq
  \sum_{j \in \interi}
  \Bigl[ \sup_{[ j \, \df, (j+1) \, \df] }
  \norma{\eta'}
  \frac{(\df)^2}{4}\\
  & \qquad
  \sum_{p \in \interi} \sum_{\nu=0}^{\kappa-1}
  \Bigl(
    \frac{\nu}{\kappa}
    \sum_{s=\nu}^{\kappa-1}
    \norma{
      {\widetilde \rho}^n_{\kappa \, p + s-j}
       -
       {\widetilde \rho}^n_{\kappa \, p+s -j-1}
    }
    +
    \bigl( 1  \!- \!  \frac{\nu}{\kappa} \bigr)
    \sum_{s=0}^{\nu-1}
    \norma{
      {\widetilde \rho}^n_{\kappa \, p + s-j}
       -
       {\widetilde \rho}^n_{\kappa \,p +s-j-1}
    }
  \Bigr) \Bigr]\!.
\end{aligned}
\end{equation}
In the last line,  using
\begin{align}
  \label{eq:71}
  \sum_{\nu=0}^{s}
    \frac{\nu}{\kappa}
    +
    \sum_{\nu=s+1}^{\kappa-1}
    \mleft( 1 -  \frac{\nu}{\kappa} \mright)
    =
    \frac{\kappa -1}{2} - \frac{s(\kappa -1-s)}{\kappa} \leq \frac{\kappa -1}{2}
\end{align}
we obtain that
\begin{align*}
  &\sum_{p \in \interi}
  \Biggl(
    \sum_{s=0}^{\kappa-1}
    \sum_{\nu=0}^{s}
    \frac{\nu}{\kappa}
    \norma{
      {\widetilde \rho}^n_{\kappa \, p + s-j}
       -
       {\widetilde \rho}^n_{\kappa \, p+s -j-1}
    }
    +
    \sum_{s=0}^{\kappa -2}
    \sum_{\nu=s+1}^{\kappa-1}
    \mleft( 1 -  \frac{\nu}{\kappa} \mright)
    \norma{
      {\widetilde \rho}^n_{\kappa \, p + s-j}
       -
       {\widetilde \rho}^n_{\kappa \,p +s-j-1}
    }
  \Biggr)\\
  &\leq
  \sum_{p \in \interi}
    \sum_{s=0}^{\kappa-1}
    \Biggl( \sum_{\nu=0}^{s}
    \frac{\nu}{\kappa}
    +
    \sum_{\nu=s+1}^{\kappa-1}
    \mleft( 1 -  \frac{\nu}{\kappa} \mright)
     \Biggr)
    \norma{
      {\widetilde \rho}^n_{\kappa \, p + s-j}
       -
       {\widetilde \rho}^n_{\kappa \, p+s -j-1}
    }
  \\
  & \leq
  \frac{\kappa -1}{2}
  \sum_{p \in \interi}
    \sum_{s=0}^{\kappa-1}
    \norma{
      {\widetilde \rho}^n_{\kappa \, p + s-j}
       -
       {\widetilde \rho}^n_{\kappa \, p+s -j-1}
    }
  \\
  &\leq
  \frac{\kappa -1}{2}
  \tv(\widetilde \rho^n_\Delta).
\end{align*}
Returning to~\eqref{eq:66}, it follows with~\eqref{eq:69}
\begin{align*}
  \sum_{p \in \interi} \sum_{\nu=0}^{\kappa-1} \norma{\eqref{eq:50}} + \norma{\eqref{eq:63}}
  &\leq
    \frac{\kappa -1}{2} \,
    \tv(\widetilde \rho^n_\Delta)
    \sum_{j \in \interi}
    \sup_{[ j \, \df, (j+1) \, \df] }
    \norma{\eta'}
    \frac{(\df)^2}{4}
  \\
  &\leq
    \frac{\kappa -1}{8} \,
    \tv(\widetilde \rho^n_\Delta)
    \mleft( \norma{\eta'}_{\L1(\reali;\reali^{h \times m})} + \deta \tv(\eta') \mright)
    \df.
\end{align*}
Combine the above estimates for the sums over $p$ and $\nu$
of~\eqref{eq:50}--\eqref{eq:48} and use
\mbox{$\kappa{+}1 > \kappa \geq 1$} to get~\eqref{eq:wdiffl1}:
\begin{align*}
  \df
  \sum_{i\in\interi}
  \norma{\widetilde w_{i-\frac12}-w_{i-\frac12}}
  \leq &
    \frac{\kappa -1}{8}
    \tv(\widetilde \rho^n_\Delta)
    \mleft(
    \norma{\eta'}_{\L1(\reali;\reali^{h \times m})} + \deta \tv(\eta')
    \mright)
    (\df)^2
  \\
  & +
    \frac{5}{4}
    \norma{\rho^o}_{\L1(\reali;\reali^m)}
    \mleft( \norma{\eta'}_{\L1(\reali;\reali^{h \times m})} + \deta \tv(\eta') \mright)
    (\kappa-1)\df
  \\
  & +
    \frac{\deta}{8} \kappa
    \norma{{\widetilde \rho}_\Delta^n  - \rho_\Delta^n }_{\L1(\reali;\reali^m)}
    \tv(\eta')\df
  \\
  & +
    \mleft(
    \frac{1}{\df}
    \norma{\widetilde{\rho}^n_\Delta -\rho^n_\Delta}_{\L1(\reali;\reali^m)}
    +
    (\kappa-1) \tv(\rho_\Delta^n) \mright)
    \norma{\eta}_{\L1(\reali;\reali^{h \times m})} \df
  \\
  & +
    \df \frac{\kappa^2 - 1}{12 }
    \norma{\eta''}_{\L1(\reali; \reali^{h \times m})}
    \mleft( \norma{\rho^o}_{\L1} + \deta \tv(\widecheck{\rho}_\Delta^n) \mright) \df
  \\
  \leq &
    \frac{1}{8}
    \tv(\widetilde \rho^n_\Delta)
    \mleft(
    \norma{\eta'}_{\L1(\reali;\reali^{h \times m})} + \tv(\eta')\df
    \mright)
    (\kappa^2 -1)
    (\df)^2
  \\
  & +\frac{5}{4}
    \norma{\rho^o}_{\L1(\reali;\reali^m)}
    \mleft( \norma{\eta'}_{\L1(\reali;\reali^{h \times m})} +  \tv(\eta')\df \mright)
    (\kappa^2-1)\df
  \\
  & +
    \frac{1}{8}
    \tv(\eta')
    \norma{{\widetilde \rho}_\Delta^n  - \rho_\Delta^n }_{\L1(\reali;\reali^m)}
    \kappa^2(\df)^2
  \\
  & +
    \mleft(
    \norma{\widetilde{\rho}^n_\Delta -\rho^n_\Delta}_{\L1(\reali;\reali^m)}
    +
     \tv(\rho_\Delta^n) (\kappa^2-1)\df\mright)
    \norma{\eta}_{\L1(\reali;\reali^{h \times m})}
  \\
  & +
    \frac{1}{12}
    \norma{\eta''}_{\L1(\reali; \reali^{h \times m})}
    \mleft( \norma{\rho^o}_{\L1} + \kappa\, \df \tv(\widecheck{\rho}_\Delta^n) \mright)
    (\kappa^2 - 1) (\df)^2
  \\
  \leq &
    C_w \, \delta_\kappa
    \left(
    \norma{\widetilde{\rho}^n_\Delta-\rho^n_\Delta}_{\L1(\reali;\reali^m)}
    + (\kappa^2-1) \df
    \right)
\end{align*}
for $\delta_\kappa = 1 + \kappa^2 ( \df + (\df)^2)$, and
a positive constant $C_w$.
In the following, we prove the estimate in~\eqref{eq:wdiff4}. To this
end, we again use the bounds for~\eqref{eq:50},
\eqref{eq:63}, \eqref{eq:59}, \eqref{eq:53} and~\eqref{eq:48} after applying
the triangle inequality.
Only the terms in~\eqref{eq:60},\eqref{eq:61} and~\eqref{eq:51} would
not provide us with the desired bound. Instead, for~\eqref{eq:51} it yields
\begin{align*}
  & \sum_{p \in \interi} \sum_{\nu=0}^{\kappa-1}
  \norma{
  \mleft( \eta * \widetilde{\rho}_\Delta^n (x_{\kappa p + \nu -\frac12})
    -
    \eta * \widecheck{\rho}_\Delta^n (x_{\kappa p + \nu -\frac12}) \mright)
    - \mleft( \eta * \widetilde{\rho}_\Delta^n (x_{\kappa p + \nu +\frac12})
    -
    \eta * \widecheck{\rho}_\Delta^n (x_{\kappa p + \nu +\frac12}) \mright) }\\
    & =
    \sum_{p \in \interi} \sum_{\nu=0}^{\kappa-1}
    \norma{
      \int_{\reali}
      \mleft( \eta(x_{\kappa p + \nu -\frac12} - y)
      -
       \eta(x_{\kappa p + \nu +\frac12} - y) \mright)
      \mleft( \widetilde\rho^n_\Delta(y)
      -
      \widecheck\rho^n_\Delta(y) \mright)
    } \, \d{y}\\
    & \leq \tv(\eta)  \int_{\reali} \norma{\widetilde\rho^n_\Delta(y)
      -
      \widecheck\rho^n_\Delta(y)} \, \d{y} \\
    &\leq
    \tv(\eta)
    \mleft(
      \norma{\widetilde{\rho}^n_\Delta
      -
      \rho^n_\Delta}_{\L1(\reali;\reali^m)}
      +
      (\kappa-1) \df \tv(\rho_\Delta^n)
    \mright),
\end{align*}
where the last inequality is obtained as in~\eqref{eq:54}. Next, we define
\begin{align*}
    D_p \coloneq \widetilde w_{\kappa p-\frac12}
    -
    \eta * {\widetilde \rho}_\Delta^n (x_{\kappa p -\frac12})
    -
     \widecheck{\widetilde w}_{p-\frac12}
    +
    \eta * \widecheck{\widetilde \rho}^{\raisen}_\Delta (x_{\kappa p -\frac12})
\end{align*}
and consider
$\eqref{eq:60} + \eqref{eq:61} = \mleft( 1 - \frac{\nu}{\kappa} \mright) D_p + \frac{\nu}{\kappa} D_{p+1}$
together. Considering the difference at two consecutive fine-grid
interfaces, we obtain
\begin{align*}
    & \sum_{p \in \interi}
    \sum_{\nu=0}^{\kappa-1}
    \norma{
       \mleft( 1 - \frac{\nu}{\kappa} \mright) D_p + \frac{\nu}{\kappa} D_{p+1}
       -  \mleft( 1 - \frac{\nu+1}{\kappa} \mright) D_p - \frac{\nu+1}{\kappa} D_{p+1}
    }\\
    & =
    \sum_{p \in \interi}
    \sum_{\nu=0}^{\kappa-1}
    \frac{1}{\kappa}
    \norma{
      D_{p+1} - D_{p}
    }
    =
    \sum_{p \in \interi}
    \norma{
      D_{p+1} - D_{p}
    }.
\end{align*}
Proceeding as in the above estimate of~\eqref{eq:61},
using~\eqref{eq:64},\eqref{eq:62}, we get
\begin{align*}
  \sum_{p\in\interi}
  \norma{D_{p+1}-D_p}
  &\leq
    \frac{5(\kappa{-}1)}{4}(\df)^2
    \sum_{j\in\interi}
    \sup_{[j\deta,(j+1)\deta]}
    \norma{\eta'}
    \sum_{\mu=0}^{\kappa-1}\sum_{p\in\interi}
    \norma{\widetilde\rho^n_{\kappa(p-j+1)-1-\mu}
    {-}\widetilde\rho^n_{\kappa(p-j)-1-\mu}}
  \\
  &\le \frac{5}{4}(\kappa-1)\df
    \tv(\widetilde\rho_\Delta^n)
    \left(
    \norma{\eta'}_{\L1(\reali;\reali^{h\times m})}
    +\deta\tv(\eta')
    \right),
\end{align*}
where the last inequality follows from~\eqref{eq:69}.
Collecting these bounds establishes~\eqref{eq:wdiff4}
\begin{align*}
  &
  \sum_{i\in\interi}
  \Big\|
  \big(
  \widetilde w_{i-\frac12}-w_{i-\frac12}
  \big)
  -
  \big(
  \widetilde w_{i+\frac12}-w_{i+\frac12}
  \big)
  \Big\|
  \\
  \leq &
         \frac{\tv(\widetilde \rho^n_\Delta)}{4}
         \mleft(
         \norma{\eta'}_{\L1(\reali;\reali^{h \times m})} + \tv(\eta')\df
         \mright)
         (\kappa^2 -1)
         \df\\
       & +
         \tv(\widetilde \rho^n_\Delta)
         \mleft( \norma{\eta'}_{\L1(\reali;\reali^{h \times m})} + \deta \tv(\eta') \mright)
         \frac{5}{2}(\kappa-1)\df\\
       & +
         \frac{\tv(\eta')}{4}
         \norma{{\widetilde \rho}_\Delta^n  - \rho_\Delta^n }_{\L1(\reali;\reali^m)}
         \kappa^2\df\\
       & +
         \tv(\eta)
         \mleft(
         \norma{\widetilde{\rho}^n_\Delta
         -
         \rho^n_\Delta}_{\L1(\reali;\reali^m)}
         +
         (\kappa-1) \df \tv(\rho_\Delta^n)
         \mright)\\
       & +
         \frac{1}{6}
         \norma{\eta''}_{\L1(\reali; \reali^{h \times m})}
         \mleft( \norma{\rho^o}_{\L1} + \kappa\, \df \tv(\widecheck{\rho}_\Delta^n) \mright)
         (\kappa^2 - 1) \df\\
  \leq & \frac{\tv(\widetilde \rho^n_\Delta)}{4}
         \mleft(
         \norma{\eta'}_{\L1(\reali;\reali^{h \times m})} + \tv(\eta')\df
         \mright)
         (\kappa^2 -1)
         \df\\
       & +\frac{5}{2}
         \tv(\widetilde \rho^n_\Delta)
         \mleft( \norma{\eta'}_{\L1(\reali;\reali^{h \times m})} +  \tv(\eta')\df \mright)
         (\kappa^2-1)\df\\
       & +
         \frac{\tv(\eta')}{4}
         \norma{{\widetilde \rho}_\Delta^n  - \rho_\Delta^n }_{\L1(\reali;\reali^m)}
         \kappa^2\df\\
       & +
         \tv(\eta)
         \mleft(
         \norma{\widetilde{\rho}^n_\Delta
         -
         \rho^n_\Delta}_{\L1(\reali;\reali^m)}
         +
         (\kappa^2-1) \df \tv(\rho_\Delta^n)
         \mright)\\
       & +
         \frac{1}{6}
         \norma{\eta''}_{\L1(\reali; \reali^{h \times m})}
         \mleft( \norma{\rho^o}_{\L1} + \kappa\, \df \tv(\widecheck{\rho}_\Delta^n) \mright)
         (\kappa^2 - 1) \df\\
  \leq &
         C_w \, \delta_\kappa
         \left(
         \norma{\widetilde{\rho}^n_\Delta
         -
         \rho^n_\Delta}_{\L1(\reali;\reali^m)}
         +(\kappa^2-1)\df
         \right).
\end{align*}
We employ the previous estimates again to show the bound in
\eqref{eq:wdiffinfty}. Hence, we consider~\eqref{eq:50}--\eqref{eq:48}
successively:
\begin{align*}
  &\norma{\eqref{eq:50} +\eqref{eq:63}}
  \\
  & {\leq}
    \norma{\eta'}_{\L\infty(\reali;\reali^{h {\times} m})}
    \frac{(\df)^2}{4} \!
    \sum_{j \in \interi}
    \mleft[ \!
    \frac{\nu}{\kappa} \!
    \sum_{s=\nu}^{\kappa-1}
    \norma{
    {\widetilde \rho}^n_{\kappa \, p + s-j}
    {-}
    {\widetilde \rho}^n_{\kappa \, p+s -j-1}
    }
    {+}
    \bigl( 1 {-} \frac{\nu}{\kappa} \bigr)
    \sum_{s=0}^{\nu-1}
    \norma{
    {\widetilde \rho}^n_{\kappa p + s-j}
    {-}
    {\widetilde \rho}^n_{\kappa p +s-j-1}
    } \!
    \mright]
  \\
  &\leq
    \norma{\eta'}_{\L\infty(\reali;\reali^{h \times m})}
    \frac{(\df)^2}{4}
    \tv({\widetilde \rho}^n_\Delta)
    \mleft(
    \sum_{s=\nu}^{\kappa-1}
    \frac{\nu}{\kappa}
    +
    \sum_{s=0}^{\nu-1}
    \bigl( 1  \!- \!  \frac{\nu}{\kappa} \bigr)
    \mright) \\
  &\leq
    \norma{\eta'}_{\L\infty(\reali;\reali^{h \times m})}
    \frac{(\df)^2}{8}
    \tv({\widetilde \rho}^n_\Delta)
    (\kappa -1)\\
  &\leq
    \norma{\eta'}_{\L\infty(\reali;\reali^{h \times m})}
    \frac{\tv({\widetilde \rho}^n_\Delta)}{8}
    (\kappa^2 -1)(\df)^2,
\end{align*}
\begin{align*}
  & \norma{\eqref{eq:60} + \eqref{eq:61}}
  \\
  & \leq
    \frac{5\norma{\eta'}_{\L\infty(\reali;\reali^{h \times m})}}{4}
    \sum_{\mu=0}^{\kappa-1}\sum_{j \in \interi}
    \mleft(\!\! \mleft( 1{-}\tfrac{\nu}{\kappa} \mright)
    \norma{\widetilde{\rho}^n_{\kappa(p-j)-1-\mu}}
    {+}
    \tfrac{\nu}{\kappa}
    \norma{\widetilde{\rho}^n_{\kappa(p-j+1)-1-\mu}}
    \mright)
    (\kappa{-}1)(\Delta^f)^2
  \\
  &\leq
    \frac{5}{4}
    \norma{\rho^o}_{\L1(\reali;\reali^m)}
    \norma{\eta'}_{\L\infty(\reali;\reali^{h \times m})}
    (\kappa-1)\Delta^f
  \\
  &\leq
    \frac{5}{4}
    \norma{\rho^o}_{\L1(\reali;\reali^m)}
    \norma{\eta'}_{\L\infty(\reali;\reali^{h \times m})}
    (\kappa^2-1)\Delta^f,
  \\[10pt]
  & \norma{\eqref{eq:59} + \eqref{eq:53}}
  \\
  & \leq
    \frac{(\Delta^\eta)^3}{8}
    \norma{\eta''}_{\L\infty(\reali;\reali^{h \times m})}
    \sum_{j\in\interi}
    \norma{
    \widecheck{\widetilde{\rho}}^{\raisen}_{\Delta}
    \left(x_{\kappa(p+\frac12)-\frac12}{-}x_{\kappa j}\right)
    {-}
    \widecheck\rho_{\Delta}^{n}
    \left(x_{\kappa(p+\frac12)-\frac12}{-}x_{\kappa j}\right)
    }\\
  & \leq
    \frac{1}{8}
    (\Delta^\eta)^2
    \norma{\eta''}_{\L\infty(\reali;\reali^{h \times m})}
    \norma{
    \widetilde{\rho}^n_{\Delta}
    -\rho^n_{\Delta}
    }_{\L1(\reali;\reali^m)}
  \\
  & \leq
    \frac{1}{8}
    \norma{\eta''}_{\L\infty(\reali;\reali^{h \times m})}
    \norma{
    \widetilde{\rho}^n_{\Delta}
    -\rho^n_{\Delta}
    }_{\L1(\reali;\reali^m)}\kappa^2 (\df)^2,
  \\[10pt]
  \norma{\eqref{eq:51}}
  & \leq
    \int_{\reali}
    \norma{\eta(y)}
    \norma{
    \widetilde{\rho}_\Delta^n\mleft( x_{\kappa p + \nu -\frac{1}{2}} - y \mright)
    -
    \widecheck{\rho}_\Delta^n\mleft( x_{\kappa p + \nu -\frac{1}{2}} - y \mright)
    }
    \, \d{y}\\
  & \leq
    \norma{\eta}_{\L\infty}
    \norma{\widetilde{\rho}_\Delta^n - \widecheck{\rho}_\Delta^n}_{\L1(\reali;\reali^m)}\\
  & \leq
    \norma{\eta}_{\L\infty}
    \mleft(
    \norma{\widetilde{\rho}^n_\Delta
    -
    \rho^n_\Delta}_{\L1(\reali;\reali^m)}
    +
    (\kappa-1) \df \tv(\rho_\Delta^n)
    \mright)
    \qquad \qquad \quad [\text{using }\eqref{eq:54}]\\
  & \leq
    \norma{\eta}_{\L\infty}
    \mleft(
    \norma{\widetilde{\rho}^n_\Delta
    -
    \rho^n_\Delta}_{\L1(\reali;\reali^m)}
    +
    (\kappa^2-1) \df \tv(\rho_\Delta^n)
    \mright).
\end{align*}
Since~\eqref{eq:48} vanishes for $\nu=0$, we restrict the considerations to $\nu \in \{1,\ldots,\kappa-1\}$, i.e.\ $\left( 1-\frac{\nu}{\kappa} \right) \frac{\nu}{\kappa} \leq ( \frac{\kappa-1}{\kappa})^2$.
Then, we use the estimate in~\eqref{eq:49} to obtain
\begin{align*}
  \norma{\eqref{eq:48}}
  & \leq
  \frac12 \left( 1-\frac{\nu}{\kappa} \right) \frac{\nu}{\kappa} \, (\deta)^2
  \sup_{\xi \in C_{p}^\eta}
         \norma{\eta'' * \widecheck{\rho}_\Delta^n (\xi)}
  \\
  & \leq
  \frac{1}{2} (\kappa-1)^2 \, (\df)^2 \,
  \norma{\eta''}_{\L\infty(\reali;\reali^{h \times m})}
  \norma{\rho^o}_{\L1(\reali;\reali^m)}.\\
  & \leq
  \frac{1}{2} \,
  \norma{\eta''}_{\L\infty(\reali;\reali^{h \times m})}
  \norma{\rho^o}_{\L1(\reali;\reali^m)} (\kappa^2-1) \, (\df)^2.
\end{align*}
Combining the above estimates, we obtain the bound in~\eqref{eq:wdiffinfty}.

The uniform total variation bound~\eqref{eq:BV-rho}
is obtained analogously to the standard case $\kappa=1$ by
exploiting estimates analogous to these in Lemma~\ref{lem:wdiff}
for the case $d=1$, see also the proof of
Theorem~\ref{thm:convergence2d}. Only the usage of \eqref{eq:38}
would introduce a dependence on $\kappa$. In the proof of
\eqref{eq:BV-rho} the following sum is to be bounded.
Thus, after establishing an $\L\infty$ estimate on
$\rho_\Delta^n$, we have
\begin{equation}
\begin{aligned}
  \label{eq:72}
  & \sum_{i \in \interi} \sum_{\nu=0}^{\kappa-1} \norma{\rho_{\kappa i+\nu}^n}
  \norma{w_{\kappa i+\nu+\frac{3}{2}}
  {-}2 w_{\kappa i+\nu+\frac{1}{2}}
  {+} w_{\kappa i+\nu-\frac{1}{2}}}\\
  & \quad \leq
  \norma{\rho_\Delta^n}_{\L\infty(\reali;\reali^m)}
  \sum_{i \in \interi}
  \frac{1}{\kappa}
  \norma{-\widecheck w_{i + \frac32}
  {+}2\,\widecheck w_{i + \frac12}
  {-}\widecheck w_{i - \frac12}
  }.
\end{aligned}
\end{equation}
Here, we used the fact that the latter difference vanishes for all $\nu\in\{0,\ldots,\kappa-2\}$.
Moreover,
\begin{align}
  \label{eq:73}
  \eta(x+\deta)-2\eta(x)+\eta(x-\deta)
  =\int_{0}^{\deta}\!\!\!\int_{-s}^s\eta''(x+s)\,\d{s}
  =\int_{-\deta}^{\deta}(\deta-|s|)\eta''(x+s)\,\d{s}.
\end{align}
Since the weights of the two overlapping integration intervals sum to $\deta$, we obtain
\begin{align}
  \label{eq:74}
  \sum_{i\in\interi}\int_{-\deta}^{\deta}
  (\deta-|s|)
  \norma{
    \eta''\bigl(\bigl(i+\tfrac12\bigr)\deta+s\bigr)
  }\,\d{s}
  =\deta \norma{\eta''}_{\L1(\reali;\reali^{h\times m})}.
\end{align}
Thus, with \eqref{eq:73} and \eqref{eq:74} it follows
\begin{align}
  \sum_{i \in \interi}
  \frac{1}{\kappa}
  \norma{-\widecheck w_{i + \frac32}
  {+}2\,\widecheck w_{i + \frac12}
  {-}\widecheck w_{i - \frac12}
  }
  \leq
  \df
  \norma{\eta''}_{\L1(\reali;\reali^{h\times m})}
  \norma{\rho^o}_{\L1(\reali;\reali^m)}.
\end{align}
This provides us with \eqref{eq:BV-rho} with a constant $C_T$ that is independent of $\kappa$.

Finally, to prove~\eqref{eq:BV-w} we use the one-dimensional counterparts of~\eqref{eq:70} to obtain
\begin{align*}
  \sum_{j \in \interi} \sum_{\nu=0}^{\kappa-1}
  \norma{ w_{\kappa j+ \nu + \frac{1}{2}} - w_{\kappa j + \nu -\frac{1}{2}}}
  &\leq
  \sum_{\nu=0}^{\kappa-1}
  \sum_{j \in \interi}
  \frac{1}{\kappa}
  \norma{\widecheck w_{j+\frac{1}{2}} - \widecheck w_{j-\frac{1}{2}}}\\
  &\leq
  \sum_{j \in \interi}
  \sum_{q \in \interi}
  \norma{\eta\mleft(\mleft( q+\tfrac{1}{2} \mright) \deta \mright) -  \eta\mleft(\mleft( q-\tfrac{1}{2} \mright) \deta \mright)}
  \norma{\widecheck \rho^n_{j-q}} \deta \\
  & \leq \tv(\eta) \norma{\rho^o}_{\L1(\reali;\reali^m)}.
\end{align*}
The proof is concluded.
\end{proofof}

\begin{lemma}
  \label{lem:2d_errorestimate}
  Impose the same assumptions as in Theorem~\ref{thm:errormult} with
  $d=2$. Call $\widetilde{\rho}_{\Delta}$ the numerical solution
  computed with $\kappa=1$ as denoted in~\eqref{eq:55}
  and~\eqref{eq:14} and $\rho_{\Delta}$ the numerical solution for
  fixed $\kappa \in \naturali \setminus \{0\}.$ The differences of the
  convolution terms can be estimated, uniformly for $t^n\in[0,T]$, by
  \begin{align}
    \label{eq:2d_wdiffl1}
    (\df)^2
    \sum_{i_1, i_2\in\interi}
    \norma{\widetilde w_{i_1-\frac12, i_2}-w_{i_1-\frac12, i_2}}
    &\leq
      C_w \, \delta_\kappa
      \left(
      \norma{\widetilde{\rho}^n_\Delta
      {-}
      \rho^n_\Delta}_{\L1(\reali^2;\reali^m)} + (\kappa^2-1) \df
      \right).
  \end{align}
  with $\delta_\kappa = 1+ \kappa^2 ( \df + (\df)^2 )$. Moreover,
  similarly to Lemma~\ref{lem:errorestimate},
  \begin{align}
    \nonumber
    &
      \df
      \sum_{i_1, i_2\in\interi}
      \norma{\big(\!
      \widetilde w_{i_1-\frac12,i_2}-w_{i_1-\frac12,i_2}
      \!\big)
      {-}
      \big(\!
      \widetilde w_{i_1+\frac12,i_2}-w_{i_1+\frac12,i_2}
      \!\big)}
      +
      \sup_{i_1, i_2\in\interi}
      \norma{\widetilde w_{i_1-\frac12, i_2}-w_{i_1-\frac12, i_2}}
    \\
    \nonumber
    & \leq
      C_w \, \delta_\kappa
      \left(
      \norma{\widetilde{\rho}^n_\Delta
      {-}
      \rho^n_\Delta}_{\L1(\reali;\reali^m)} +(\kappa^2-1) \df
      \right)\,,
    \\
    \label{eq:2d_BV-rho}
    &
      \df \sum_{i_1,i_2\in\interi}
      \norma{\rho^n_{i_1+1,i_2}-\rho^n_{i_1,i_2}}
      +
      \df \sum_{i_1,i_2\in\interi}
      \norma{w_{i_1+\frac12,i_2}-w_{i_1-\frac12,i_2}}
      \leq C_T.
  \end{align}
  The constants $C_w$ and $C_T$ may depend on $T$, $\rho^o$ and
  $\eta$, but not on $\df$, $\deta$ or $\kappa$.
\end{lemma}

\begin{proofof}{Lemma~\ref{lem:2d_errorestimate}}
  We describe the main modifications necessary to extend the proof of
  Lemma~\ref{lem:errorestimate} to the present case $d=2$, focusing
  on~\eqref{eq:2d_wdiffl1}.

  The bilinear interpolation \eqref{eq:20-2} replaces each pair
  in~\eqref{eq:50}--\eqref{eq:53} by four contributions. The terms
  corresponding to~\eqref{eq:59}, \eqref{eq:53} and~\eqref{eq:51} are
  estimated analogously as in the $d=1$ case. For the terms similar
  to~\eqref{eq:48}, we provide an alternative to~\eqref{eq:69}, since
  it does not hold for $d=2$. We use cell supremum estimates in
  both coordinate directions. For the kernel derivatives, these
  estimates require the additional assumption
  $\eta\in \W31(\mathbb R^2;\mathbb R^{h\times m})$.

  In the 2d case the coarse-grid convolution points do not necessarily
  coincide with fine-grid convolution points, see
  Remark~\ref{rem:locGeta}, and as alternative to~\eqref{eq:61} we
  obtain
  \begin{align*}
    \tfrac{\nu_1}{\kappa}(1-\tfrac{\widetilde{\nu}_2}{\kappa})
    \bigl(
    & \widetilde w_{\kappa(p_1+1)-\frac12,\,\kappa p_2+\lfloor\frac{\kappa}{2}\rfloor}
      -\eta*\widetilde\rho_\Delta^n\mleft(x_{\kappa(p_1+1)-\frac12,\,\kappa p_2+\lfloor\frac{\kappa}{2}\rfloor}\mright)
    \\
    & -\widecheck{\widetilde w}_{p_1+\frac12,p_2}
      +\eta*\widecheck{\widetilde\rho}^{\raisen}_\Delta\mleft(x_{\kappa(p_1+1)-\frac12,\,\kappa p_2+\frac{\kappa-1}{2}}\mright) \bigr).
  \end{align*}
  The new difficulty due to the possible difference in the second
  space dimension is solved, after suitable reindexing, using the mean
  value theorem to bound the kernel differences by a constant multiple
  of $(\kappa-1)\df$ as in~\eqref{eq:64} and~\eqref{eq:62}.

  For the terms corresponding to \eqref{eq:50}, we split each density
  difference into a horizontal and a vertical difference, then proceed
  as in~\eqref{eq:66}. Particular care is needed to account for the
  endpoint differences in each coordinate direction. In addition
  to~\eqref{eq:71}, we obtain
  $\sum_{\nu_2=0}^{s}\tfrac{\widetilde{\nu}_2}{\kappa}
  +\sum_{\nu_2=s+1}^{\kappa-1}(1-\tfrac{\widetilde{\nu}_2}{\kappa})
  \leq \kappa - 1$ for both $\kappa$ even and odd, leading
  to~\eqref{eq:2d_wdiffl1}, since the remaining estimates are
  similar to the $d=1$ case.
\end{proofof}

\begin{proofof}{Theorem~\ref{thm:errormult}}
  Throughout this proof, we assume that $t^n$ and $t^{n+1}$ are in
  $[0,T]$. We first restrict ourselves to $d=1$ and introduce
  another auxiliary approximation by
  \begin{align}
    \label{eq:44}
    \widehat{\rho}^{\,n+1}_i
    \coloneqq
    &\;
      \rho^n_i
      -\frac{\dt}{\df}
      \left(
      F\left(
      t^n,x_{i+\frac12},
      \rho^n_i,\rho^n_{i+1},
      \widetilde w_{i+\frac12}
      \right)
      -
      F\left(
      t^n,x_{i-\frac12},
      \rho^n_{i-1},\rho^n_i,
      \widetilde w_{i-\frac12}
      \right)
      \right)
  \end{align}
  to obtain
  \begin{equation}
    \label{eq:43}
    \sum_{i\in\interi}
    \norma{\widetilde\rho^{\,n+1}_i-\rho^{n+1}_i}
    \df
    \leq
    \sum_{i\in\interi}
    \norma{\widetilde\rho^{\,n+1}_i-\widehat\rho^{\,n+1}_i}
    \df
    +
    \sum_{i\in\interi}
    \norma{\widehat\rho^{\,n+1}_i-\rho^{n+1}_i}
    \df \,.
  \end{equation}
  We consider the first term on the right hand side and rewrite the
  update {formul\ae} by defining
  \begin{align*}
    a^{n,k}_{i+\frac12}
    \coloneqq
    \begin{cases}
      \displaystyle
      \frac{\dt}{\df}
      \frac{
      F^k\left(
      t^n,x_{i+\frac12},
      \widetilde\rho^n_i,\widetilde\rho^n_{i+1},
      \widetilde w_{i+\frac12}
      \right)
      -
      F^k\left(
      t^n,x_{i+\frac12},
      \rho^n_i,\widetilde\rho^n_{i+1},
      \widetilde w_{i+\frac12}
      \right)}
      {\widetilde\rho^{n,k}_i-\rho^{n,k}_i},
      &
        \text{if }\widetilde\rho^{n,k}_i\neq\rho^{n,k}_i,
      \\
      0,
      &
        \text{else}
    \end{cases}
  \end{align*}
  and
  \begin{align*}
    b^{n,k}_{i+\frac12}
    \coloneqq
    \begin{cases}
      \displaystyle
      \frac{\dt}{\df}
      \frac{
      F^k\left(
      t^n,x_{i+\frac12},
      \rho^n_i,\rho^n_{i+1},
      \widetilde w_{i+\frac12}
      \right)
      -
      F^k\left(
      t^n,x_{i+\frac12},
      \rho^n_i,\widetilde\rho^n_{i+1},
      \widetilde w_{i+\frac12}
      \right)}
      {\widetilde\rho^{n,k}_{i+1}-\rho^{n,k}_{i+1}},
      &
        \text{if }\widetilde\rho^{n,k}_{i+1}\neq\rho^{n,k}_{i+1},
      \\
      0,
      &
        \text{else}.
    \end{cases}
  \end{align*}
  Thus, we obtain for $k \in \{1,\ldots,m\}$
  \begin{align*}
    \widetilde\rho^{\,n+1,k}_i
    {-}
    \widehat\rho^{\,n+1,k}_i
    {=}
    \mleft( 1-a^{n,k}_{i+\frac12}-b^{n,k}_{i-\frac12} \mright)
    \mleft( \widetilde\rho^{n,k}_i-\rho^{n,k}_i \mright)
    +
    a^{n,k}_{i-\frac12}
    \mleft( \widetilde\rho^{n,k}_{i-1}-\rho^{n,k}_{i-1} \mright)
    +
    b^{n,k}_{i+\frac12}
    \mleft( \widetilde\rho^{n,k}_{i+1}-\rho^{n,k}_{i+1} \mright).
  \end{align*}
  The terms
  $\bigl( 1 - a_{i+\frac{1}{2}}^{n,k} - b_{i-\frac{1}{2}}^{n,k}
  \bigr)$, $a_{i-\frac{1}{2}}^{n,k}$ and $b_{i+\frac{1}{2}}^{n,k}$ are
  non-negative due to the Lipschitz condition~\ref{item:6}, the
  monotonicity~\ref{item:5} and the~\ref{item:CFL}
  condition. Therefore, we obtain
  \begin{equation}
    \label{eq:45}
    \sum_{i\in\interi}
    \norma{\widetilde\rho^{\,n+1}_i-\widehat\rho^{\,n+1}_i} \df
    \leq
    \sum_{i\in\interi}
    \norma{\widetilde\rho^n_i-\rho^n_i}\df \,.
  \end{equation}
  Next, we consider the second term in~\eqref{eq:43}. By the
  definitions in~\eqref{eq:44} and~\eqref{eq:13} we have
  \begin{align*}
    \widehat\rho^{\,n+1}_i-\rho^{n+1}_i
    ={}
    -\frac{\dt}{\df}
    \Big[
    & F\left(
      t^n,x_{i+\frac12},
      \rho^n_i,\rho^n_{i+1},
      \widetilde w_{i+\frac12}
      \right)
      -
      F\left(
      t^n,x_{i+\frac12},
      \rho^n_i,\rho^n_{i+1},
      w_{i+\frac12}
      \right)
    \\
    &
      -
      F\left(
      t^n,x_{i-\frac12},
      \rho^n_{i-1},\rho^n_i,
      \widetilde w_{i-\frac12}
      \right)
      +
      F\left(
      t^n,x_{i-\frac12},
      \rho^n_{i-1},\rho^n_i,
      w_{i-\frac12}
      \right)
      \Big].
  \end{align*}
  Hence, we can apply~\ref{F5} to get
  \begin{align}
    &\sum_{i\in\interi}
      \norma{\widehat\rho^{\,n+1}_i-\rho^{n+1}_i}
      \df
      \nonumber\\
    &\leq
      \dt
      \sum_{i\in\interi}
      \Big\|
      F\mleft(
      t^n,x_{i-\frac12},
      \rho^n_{i-1},\rho^n_i,
      \widetilde w_{i-\frac12}
      \mright)
      -
      F\mleft(
      t^n,x_{i-\frac12},
      \rho^n_{i-1},\rho^n_i,
      w_{i-\frac12}
      \mright)
      \nonumber\\
    &\hspace{23mm}
      -
      F\mleft(
      t^n,x_{i+\frac12},
      \rho^n_i,\rho^n_{i+1},
      \widetilde w_{i+\frac12}
      \mright)
      +
      F\mleft(
      t^n,x_{i+\frac12},
      \rho^n_i,\rho^n_{i+1},
      w_{i+\frac12}
      \mright)
      \Big\|
      \nonumber\\
    &\leq
      L_{\text{F}5}\,\Delta t
      \sum_{i\in\interi}
      \Big[
      \norma{\widetilde w_{i-\frac12}-w_{i-\frac12} - \widetilde w_{i+\frac12} + w_{i+\frac12}}
      \nonumber\\
    & \quad \!\!
      + \!
      \mleft(\!
      \df
      {+} \norma{\rho^n_i{-}\rho^n_{i-1}}
      {+} \norma{\rho^n_{i+1}{-}\rho^n_i}
      {+} \norma{w_{i+\frac12}{-}w_{i-\frac12}}\!
      \mright)\!
      \mleft(\!
      \norma{\widetilde w_{i-\frac12}{-}w_{i-\frac12}}
      {+}
      \norma{\widetilde w_{i+\frac12}{-}w_{i+\frac12}}
      \!\mright)
      \!\Big]
      \label{eq:F5applied}
  \end{align}
  Consequently, using \eqref{eq:wdiffl1}--\eqref{eq:BV-w}
  in~\eqref{eq:F5applied}, we obtain
  \begin{equation}
    \label{eq:46}
    \sum_{i\in\interi}
    \norma{\widehat\rho^{\,n+1}_i-\rho^{n+1}_i}
    \df\leq
    L_{\text{F}5}\, \dt \,
    \mleft( 3 + 6 \, C_T \mright) \,
    C_w \delta_\kappa
    \bigl(
    \sum_{i\in\interi}
    \norma{\widetilde\rho^n_i-\rho^n_i}
    \df
    +(\kappa^2-1)\df
    \bigr) \,.
  \end{equation}
  Combining~\eqref{eq:43}, \eqref{eq:45} and \eqref{eq:46} with
  $C \coloneq L_{\text{F}5} \mleft( 3 + 6\,C_T \mright) C_w$, we are
  left with
  \begin{align*}
    \sum_{i\in\interi}
    \norma{\widetilde\rho^{\,n+1}_i-\rho^{n+1}_i}
    \df
    \leq
    (1+C\, \delta_\kappa \dt)
    \sum_{i\in\interi}
    \norma{\widetilde\rho^n_i-\rho^n_i}
    \df
    +
    C \, \delta_\kappa(\kappa^2-1) \dt\,\df.
  \end{align*}
  Since the two schemes use the same initial data, it holds
  $\sum_{i\in\interi} \norma{\widetilde\rho^o_i-\rho^o_i} \df=0.$
  Hence, for all $t^{n+1}\in[0,T]$, the error estimate
  \begin{align*}
    \norma{\widetilde\rho^{n+1}_\Delta-\rho^{n+1}_\Delta}_{\L1(\reali;\reali^m)}
    \leq
    \bigl( \exp ( C \, \delta_\kappa t^{n+1}) - 1 \bigr)
    (\kappa^2-1) \df
  \end{align*}
  in the $d=1$ case is established.

  For $d=2$ the procedure is applied in both spatial directions.
  Accordingly, the terms in~\eqref{eq:43}, \eqref{eq:45}, and
  \eqref{eq:F5applied} are multiplied by an additional factor $\df$.
  Applying Lemma~\ref{lem:2d_errorestimate} then yields the desired
  estimate, with an additional factor $2$ accounting for the two
  spatial directions in the recursive argument.
\end{proofof}

\begin{proofof}{Corollary~\ref{thm:1}}
  To estimate the left hand side in~\eqref{eq:8}, we decompose the
  error into a discretization error and a perturbation error
  \begin{eqnarray*}
    \norma{\rho(t) - \rho_\Delta(t)}_{\L1 (\reali^d; \reali^m)}
    \leq
    \norma{\rho(t)
    -
    \widetilde\rho_\Delta(t)}_{\L1 (\reali^d; \reali^m)}
    +
    \norma{\widetilde\rho_\Delta(t)
    -
    \rho_\Delta(t)}_{\L1 (\reali^d; \reali^m)}.
  \end{eqnarray*}
  For the perturbation error, the second term on the right hand side,
  we apply Theorem~\ref{thm:errormult}.  The discretization error can
  be estimated as in~\cite[Lemma~4.4]{beckers2026} or for $d=1$ as
  a generalization of~\cite{aggarwal2024well,aggarwal2025error}. Thus,
  \begin{displaymath}
    \norma{\rho(t)
      -
      \widetilde\rho_\Delta(t)}_{\L1 (\reali^d; \reali^m)}
    \leq
    A \, \sqrt{\df}\,,
  \end{displaymath}
  which proves the claim.
\end{proofof}

\medskip

\section{Conclusion}
\label{sec:conclusion}

We present a multigrid method for nonlocal conservation laws.  This
method resolves the computational bottleneck caused by the convolution
terms by computing them on a grid that is coarser by a factor $\kappa$
than the grid used for the convective step.

Rigorous estimates on the numerical error induced by the mesh
coarsening show that there is no increase in the leading-order term of
the total error. At the same time, we evaluate that the multigrid
method reduces the computational time by a factor $\O (\kappa^d)$, for
sufficiently fine meshes. As a result, careful choices of the grids
allow to reduce both the computational time and of the numerical
error.

These theoretical results are validated with numerical experiments.
In each of them, for fixed $\df$, we observe that as $\kappa$
increases the runtime decreases significantly (up to more than $80\%$
in $d=2$ space dimensions) while the numerical error only increases
marginally. Coherently with the analytical results, careful choices of
$\df$ and $\kappa$ in these numerical experiments allow to reduce both
the computational time and the numerical error.

In this work, the coarsening factor $\kappa$ is constant over
time. However, it could be adaptively redefined in each time step, for
instance depending on the solution's properties.  Furthermore,
different values of $\kappa$ may be chosen to compute different
convolutions possibly present in the flux, for instance adapting it to
the different kernel functions. Moreover, in a further possible
development, the present multigrid method can be extended to
higher-order finite volume methods for nonlocal conservation laws.

As a minor remark, we note that nonlocal terms need not be defined
exclusively through convolution integrals. Nevertheless, the present
multigrid methods clearly applies to all nonlocal terms defined
through integrals in $\reali^d$.

\bigskip

\noindent\textbf{Acknowledgment:}
Both authors thank Jan Friedrich and Mauro Garavello for valuable
discussions.  A.B. is supported by the German Research Foundation
(DFG) through SPP 2410 `Hyperbolic Balance Laws in Fluid Mechanics:
Complexity, Scales, Randomness' under grant FR 4850/1-1, and by the
DFG project 320021702/GRK2326 ’Energy, Entropy, and Dissipative
Dynamics (EDDy)’.  R.M.C. acknowledges supported by the INdAM-GNAMPA
2025 project \emph{``Modelli di traffico, di biologia e di dinamica
  dei gas basati su sistemi di equazioni iperboliche''} and by the
PRIN~2022 project \emph{Modeling, Control and Games through Partial
  Differential Equations} (D53D23005620006), funded by the European
Union - Next Generation EU.

\medskip

\paragraph{Data Availability Statement.} No data sets were generated
or analyzed during this study.

\paragraph{Conflict of Interest Statement.} The authors have no
competing interests to declare that are relevant to the content of
this article.

{

  \small

  \bibliography{multigrid}

  \bibliographystyle{abbrv}

}

\end{document}